\documentclass[11pt,letterpaper]{amsart}
    \usepackage[utf8]{inputenc}
    \usepackage{indentfirst}
    \usepackage{amsmath,amssymb,amsthm,mathtools,mathrsfs}
    \usepackage{booktabs,array}
    \usepackage{xcolor}
    \usepackage{tikz}
    \usepackage[shortlabels]{enumitem}
    \usetikzlibrary{arrows.meta,positioning,calc,decorations.pathreplacing}
    \usepackage[margin=1in]{geometry}
    \usepackage[colorlinks=true,
            linkcolor=black,
            urlcolor=black,
            citecolor=blue,
            hypertexnames=false]{hyperref}
    \usepackage[capitalize,noabbrev,nameinlink,nosort]{cleveref}
    \hypersetup{pdftitle={Quantum cluster realizations of Uq(slN) with Belavin-Drinfeld twists},pdfauthor={Zixuan Wang, Yourong Zang}}

    \allowdisplaybreaks[2]
    \numberwithin{equation}{section}

    \newtheorem{theorem}{Theorem}[section]
    \newtheorem{proposition}[theorem]{Proposition}
    \newtheorem{lemma}[theorem]{Lemma}
    \newtheorem{corollary}[theorem]{Corollary}
    \newtheorem{maintheorem}{Theorem}
    
    \newtheorem{doubletheorem}{Theorem}
    
    \theoremstyle{definition}
    \newtheorem{definition}[theorem]{Definition}
    \newtheorem{example}[theorem]{Example}

    \AddToHook{env/proposition/begin}{\crefalias{theorem}{proposition}}
    \AddToHook{env/lemma/begin}{\crefalias{theorem}{lemma}}
    \AddToHook{env/corollary/begin}{\crefalias{theorem}{corollary}}
    \AddToHook{env/definition/begin}{\crefalias{theorem}{definition}}
    \AddToHook{env/example/begin}{\crefalias{theorem}{example}}
    \crefname{maintheorem}{Theorem}{Theorems}
    \crefname{doubletheorem}{Theorem}{Theorems}

    \newcommand{\Gam}{\mathbf{\Gamma}}
    \newcommand{\F}{\mathbb{F}}
    \newcommand{\Q}{\mathbb{Q}}
    \newcommand{\Z}{\mathbb{Z}}
    \newcommand{\C}{\mathbb{C}}
    \newcommand{\Rr}{\mathbb{R}}
    \newcommand{\ii}{\sqrt{-1}}
    \newcommand{\T}{^{\mathsf T}}
    \newcommand{\Ad}{\operatorname{Ad}}
    \newcommand{\diag}{\operatorname{diag}}
    \newcommand{\Frac}{\operatorname{Frac}}
    \newcommand{\End}{\operatorname{End}}
    \newcommand{\id}{\mathrm{id}}
    \newcommand{\sll}{\mathfrak{sl}}
    \newcommand{\fh}{\mathfrak{h}}
    \newcommand{\fl}{\mathfrak{l}}
    \newcommand{\R}{\mathcal{R}}
    \newcommand{\RG}{\mathcal{R}^{\Gam}}
    \newcommand{\JG}{J_{\Gam}}
    \newcommand{\Uq}{\mathbf{U}}
    \newcommand{\Tor}{\mathcal{T}}
    \newcommand{\kmap}{\mathsf{k}}      
    \newcommand{\eps}{\varepsilon}
    \newcommand{\bfm}{\mathsf{m}}
    \newcommand{\bfw}{\mathsf{w}}
    \newcommand{\first}{\mathrm{f}}
    \newcommand{\last}{\mathrm{l}}
    \newcommand{\Dom}{\operatorname{Dom}}
    \newcommand{\one}[1]{\mathbf{1}_{\{#1\}}}
    \newcommand{\ee}{\mathsf{E}}
    \newcommand{\GL}{\mathrm{GL}}
    \newcommand{\mm}{\prec_{-}}
    \newcommand{\mw}{\prec_{+}}
    \newcommand{\MN}{\mathbb{K}}
    \newcommand{\supp}{\operatorname{supp}}
    \newcommand{\Nov}{\mathcal{N}}
    \newcommand{\Lphys}{\widetilde{\Lambda}_Z}
    \newcommand{\Ldisk}{\widetilde{\Lambda}_D}
    \newcommand{\Dgl}{\mathcal{D}_n(\Gam)}
    \newcommand{\Zgl}{\mathcal{Z}_n(\Gam)}
    \newcommand{\Hq}{\mathcal{H}_{\Gam}}
    \newcommand{\Up}{\mathcal{U}_q}
    \newcommand{\hgt}{\operatorname{ht}}
    \newcommand{\Gc}{\mathsf{G}}
    \newcommand{\Hc}{\mathsf{H}}
    \newcommand{\wtL}{\operatorname{wt}_1}
    \newcommand{\wtR}{\operatorname{wt}_2}
    \newcommand{\Bcart}{B_c}
    \newcommand{\Lop}{\mathcal{L}_{\Gam}}
    \newcommand{\Ufin}{\Uq_{\mathrm{fin}}^{\Gam}}
    \newcommand{\LK}{\Lambda_K}
    \newcommand{\Lzero}{\Lambda_0}
    \newcommand{\Linv}{\Lambda_{\fl}}
    \newcommand{\Cbr}{C_{\mathrm{br}}}
    \newcommand{\musq}{\boldsymbol{\mu}}
    \newcommand{\Dfr}{\mathfrak{D}_n}
    \newcommand{\Dext}{\mathbf{D}}
    \newcommand{\Dt}{\widetilde{\Delta}}
    \newcommand{\Hdouble}{\mathcal{H}_{\Gam}^{\mathrm{D}}}
    \newcommand{\Dfin}{\Dext_{\mathrm{fin}}}
    \newcommand{\Dmat}{\mathcal{L}_{\Gam}^{\mathrm{D}}}
    \newcommand{\Sh}{\mathsf{T}}
    \newcommand{\str}{\mathcal{C}}      
\begin{document}
    \title[Quantum cluster realizations of $U_q(\mathfrak{sl}_N)$ with Belavin-Drinfeld twists]{Quantum cluster realizations of $U_q(\mathfrak{sl}_N)$ with Belavin-Drinfeld twists}
    \author{Zixuan Wang}
    \address{Mathematics Department, University of Wisconsin–Madison, 480 Lincoln Dr, Madison, WI 53706, USA}
    \email{touko11514@gmail.com}
    \author{Yourong Zang}
    \address{Mathematics Department, University of Wisconsin–Madison, 480 Lincoln Dr, Madison, WI 53706, USA}
    \email{yzang27@wisc.edu}
    \date{}
    \begin{abstract}
        We study how Belavin-Drinfeld twists affect the quantum cluster realization of $U=U_q(\sll_N)$ ($N\geq 3$) due to Schrader and Shapiro. For every nonempty nilpotent triple and every rational admissible Cartan parameter, we prove that no pair of quantum torus embeddings of $U$ makes the twisted coproduct rational on all of $U$. For each nilpotent triple $\Gam$, we choose a distinguished rational admissible Cartan parameter, construct two quantum seeds from their disk quivers, and embed a rational Cartan extension of $U$ into a finite cover of the disk quantum torus. We classify the elements of this extension whose twisted coproduct lies in the algebraic tensor product. Among them, those whose images lie in the fraction field of the disk quantum torus form the largest twisted Hopf subalgebra $\Hq$ with this property. This algebra is generated by the entries of two normalized $L$-operators together with a group-like Cartan element and its inverse. We embed $\Hq$ and its image under the twisted coproduct into the upper quantum cluster algebras of the two seeds, and realize the twisted braiding on $\Frac(\Hq\otimes\Hq)$ by a quantum quasi-automorphism generalizing their half Dehn twist. For the full quantum group $U$, we realize the twisted coproduct and braiding in quantum tori completed along cones and determine the unique smallest support cones required for the coproduct, the braiding, and the three-strand braid relation. Finally, we lift these results to the unreduced Drinfeld double, where we construct the analogue of $\Hq$ in a Cartan extension and show that its intersection with the double need not be a Hopf algebra.
    \end{abstract}

    \maketitle

    \section{Introduction}\label{sec:intro}
    Schrader and Shapiro \cite{SS} extended Faddeev's quantum torus realization of $U_q(\sll_2)$ \cite{Fad} to type $A_n$. Let $\iota_{\mathrm{SS}}:\Dfr\hookrightarrow\mathbb D_n$ denote their embedding of the Drinfeld double $\Dfr$ of the quantum Borel subalgebra into the quantum torus $\mathbb D_n$ of the quiver $\mathcal D_n$ associated with a once-punctured disk. They proved that the image of $\iota_{\mathrm{SS}}$ is Laurent in every cluster chart. By imposing the relations $K_iK_i'=1$ in $\Dfr$ and $\iota_{\mathrm{SS}}(K_iK_i')=1$ in $\mathbb D_n$ for all $i$, one obtains an embedding of $U_q(\sll_{n+1})$. Using positive representations, Ip \cite{Ip} extended the quantum torus construction to every simple Lie algebra $\mathfrak g$.

    Write $\Delta$ for the standard coproduct, $\R$ for the universal $R$-matrix and $P$ for the tensor swap. Schrader and Shapiro \cite{SS} described both $\Delta$ and the braiding $P\circ\Ad(\R)$ on a twice-punctured disk. They obtained the quiver $\mathcal Z_n$ of this disk by amalgamating two copies of $\mathcal D_n$ along a column of frozen vertices. If $\mathbb Z_n$ denotes the quantum torus of $\mathcal Z_n$, then
    \[(\iota_{\mathrm{SS}}\otimes\iota_{\mathrm{SS}})\circ\Delta:\Dfr\hookrightarrow\mathbb Z_n\subseteq\mathbb D_n\otimes\mathbb D_n.\]
    The braiding corresponds to the half Dehn twist interchanging the two punctures. Schrader and Shapiro described this twist by a sequence of quiver mutations and a relabelling of the vertices. They identified the quantum dilogarithms arising from these mutations with the factors of the reduced $R$-matrix. Ip \cite{Ip} extended this description of the coproduct and the braiding to all finite types.

    On the classical side, Gekhtman, Shapiro and Vainshtein \cite{GSV1} conjectured that each Belavin-Drinfeld class of Poisson-Lie structures on a simple complex Lie group $G$ admits a compatible cluster structure on $\mathbb C[G]$. In their subsequent work on the Drinfeld double \cite{GSV2}, they constructed a generalized cluster structure on $\mathrm{GL}_N$ compatible with the Poisson bracket induced by the standard dual Poisson-Lie group. Gekhtman and Voloshyn \cite{GV} extended this construction to arbitrary Belavin-Drinfeld data for $\mathrm{SL}_N$. They further suggested a connection between these generalized cluster structures and quantum $\mathcal A$-cluster realizations of $U_q(\mathfrak g)$.

    In this paper, we study how a Belavin-Drinfeld twist changes the quantum cluster realizations of the coproduct and the braiding given by Schrader and Shapiro. How the quantum seeds constructed here relate to the generalized cluster structures of Gekhtman and Voloshyn remains an open question.

    Let $\iota:U_q(\sll_{n+1})\hookrightarrow\Tor$ denote the embedding obtained above by imposing $K_iK_i'=1$. Since a Belavin-Drinfeld twist leaves the multiplication unchanged, one might try to keep $\iota$ and simply change the way the two disks are glued. For this to work, the image of the twisted coproduct under $\iota\otimes\iota$ would at least have to lie in $\Frac(\Tor\otimes\Tor)$. We will see that this condition already fails for $U_q(\sll_3)$.

    Fix $N=n+1\ge 3$ and let $U=U_q(\sll_N)$ with standard coproduct $\Delta$ and universal $R$-matrix $\R$. Index the simple roots of $\sll_N$ by $1,\dots,n$, let $A=(a_{ij})$ be the Cartan matrix, and set $\omega=A^{-1}$. A \textit{nilpotent Belavin-Drinfeld triple} $\Gam=(\Gamma_1,\Gamma_2,\gamma)$ \cite{BD} consists of subsets $\Gamma_1,\Gamma_2\subseteq\{1,\dots,n\}$ and a nilpotent bijection $\gamma:\Gamma_1\to\Gamma_2$ preserving $A$ ($a_{\gamma(i)\gamma(j)}=a_{ij}$ for $i,j\in\Gamma_1$), meaning $\Dom\gamma^m=\varnothing$ for sufficiently large $m$. Given a skew-symmetric matrix $s\in\mathrm{Mat}_n(\Q)$ satisfying the admissibility condition in \cref{eq:admissible}, let $J_{\gamma,s}$ be the twist of \cite{ESS} for $(\Delta^{\mathrm{op}},\R^{-1})$, and set $\JG=J_{\gamma,s}^{21}$. The twisted coproduct and universal $R$-matrix are
    \[\Delta^\Gam(x)=\JG^{-1}\Delta(x)\JG,\quad \RG=(\JG^{21})^{-1}\R\JG .\]
    Write $q^c$ for the Cartan factor of $\JG$. Fix sufficiently divisible positive integers $d_0\mid d$, and set $\LK=d_0^{-1}\Z^n$ and $\F=\C(q^{1/d})$ so that all rational Cartan shifts and fractional powers of $q$ arising from the twist are defined over $\LK$ and $\F$. Let $e_1,\dots,e_n$ be the standard basis of $\Z^n$. The \textit{rational Cartan extension} $\Uq$ is the $\F$-algebra generated by $U$ and symbols $K^v$ ($v\in\LK$) subject to
    \[K^0=1,\quad K^{e_i}=K_i,\quad K^vK^w=K^{v+w},\quad K^vE_iK^{-v}=q^{v\T Ae_i}E_i,\quad K^vF_iK^{-v}=q^{-v\T Ae_i}F_i .\]
    The coproduct $\Delta$ extends to $\Uq$ by $\Delta(K^v)=K^v\otimes K^v$.

    Consider the triple $1\mapsto 2$ for $U_q(\sll_3)$, whose twist is $\JG=\Psi_q(X)^{-1}q^c$ with $X=-q^{-2}F_1K_1\otimes E_2K_2^{-1}$. Setting $Y=q^{-c}Xq^c$ and applying the functional equation $\Psi_q(q^2z)=(1+qz)\Psi_q(z)$ of the quantum dilogarithm reduces the shift from $q^3$ to $q$:
    \[\Delta^\Gam(K_1)=(K_1\otimes K_1)\frac{\Psi_q(q^3Y)}{\Psi_q(Y)}=(K_1\otimes K_1)(1+q^2Y)\frac{\Psi_q(qY)}{\Psi_q(Y)}.\]
    By \cref{lem:odd-torus-germ}, the remaining quotient $\Psi_q(qY)/\Psi_q(Y)$ is not rational in the disk coordinates even on a finite monomial cover, so $\Delta^\Gam(K_1)\notin U\otimes U$ and $(\iota\otimes\iota)\Delta^\Gam(K_1)\notin\Frac(\Tor\otimes\Tor)$.

    The obstruction persists for every nonempty nilpotent triple, every pair of quantum torus embeddings, and every rational admissible parameter $s$. Given $\F$-algebra embeddings $\iota_1,\iota_2: U\hookrightarrow\Tor_1,\Tor_2$ into quantum tori, we view the twisted coproduct as a formal series graded by the negative height of the first tensor weight (see \cref{ssec:chevalley-obstruction}).
    \begin{maintheorem}\label{main:rational}
        Let $\Gam$ be a nilpotent triple with $\Gamma_1\ne\varnothing$, and let $s$ be any rational admissible Cartan parameter.
        \begin{enumerate}[\normalfont(a)]
            \item {\raggedright For any $\F$-algebra embeddings $\iota_j: U\hookrightarrow\Tor_j$ into quantum tori, there exists \mbox{$x\in\{K_i,E_i\mid 1\le i\le n\}$} such that $(\iota_1\otimes\iota_2)\Delta^\Gam(x)\notin\Frac(\Tor_1\otimes\Tor_2).$\par}
            \item If $|\Gamma_1|=1$, the division ring generated by $U\otimes 1$, $1\otimes U$, and $\Delta^\Gam(U)$ admits no $\F$-algebra embedding into the fraction field of any finite-rank quantum torus with commutation parameters in $q^\Q$.
            \item For each $a\in\Gamma_1$, the algebra generated by $(K_a\otimes 1)^{\pm1}$ and $\Delta^\Gam(K_a)^{\pm1}$ admits no embedding into a quantum torus over a field. Consequently, no faithful joint realization makes $U\otimes 1$ and $\Delta^\Gam(U)$ Laurent in a common seed.
        \end{enumerate}
    \end{maintheorem}
    For the rest of the introduction we fix the Cartan parameter of \cref{lem:cartan}. We extend the construction of Schrader and Shapiro in two ways. In \cref{main:matrix} we determine the largest twisted Hopf subalgebra of $\Uq$ whose elements and twisted coproducts are Laurent in every cluster chart of the disk and the double, respectively. In \cref{main:gluing} we still work with the whole quantum group $U$ and determine the smallest support cones needed to realize the twisted coproduct and braiding in completed quantum tori. Both constructions use the same pair of quantum seeds and the same mutation sequence.

    We begin by constructing the underlying quivers. Let $l_i$ and $b_i$ be the start and end boundary vertices of the $i$-th path in $\mathcal D_n$ (see \cite{SS}). Construct $\Dgl$ from one disk and $\Zgl$ from two disks labelled $L$ and $R$ by the following identifications.
    \[\begin{aligned}
        \Dgl &\quad l_a\sim b_{\gamma(a)} &&\text{for all }a\in\Gamma_1,\\
        \Zgl &\quad b_i^L\sim l_i^R &&\text{for all }1\le i\le n,\\
        &\quad l_a^L\sim b_{\gamma(a)}^R &&\text{for all }a\in\Gamma_1.
    \end{aligned}\]
    Each identified pair gives a mutable vertex. For $\Gamma_1=\varnothing$ we recover the quivers $\mathcal D_n$ and $\mathcal Z_n$ of \cite{SS}, including their frozen vertices.

    We will associate two quantum seeds with these quivers: the disk seed $\Sigma_D$ provides coordinates for the quantum group, while the double seed $\Sigma_Z$ provides coordinates for its tensor square, in which we study the twisted coproduct and braiding. Our construction requires the exchange matrices of both seeds to be invertible. Following Schrader and Shapiro \cite{SS}, we achieve this by adjoining auxiliary frozen vertices. The mutable subquiver of $\Sigma_D$ coincides with that of $\Dgl$ (\cref{ssec:disk-seed}). On the double, we construct $\Sigma_Z$ from two copies of $\Sigma_D$. Its mutable subquiver becomes that of $\Zgl$ after a sequence of mutations determined by the twist. We describe the frozen vertices of both seeds in \cref{ssec:double-seed}. Write $\Tor_D,\Tor_Z$ for the quantum tori of $\Sigma_D,\Sigma_Z$ and $\Up(\Sigma_D),\Up(\Sigma_Z)$ for their upper quantum cluster algebras with frozen variables inverted.

    Given the above, we will be able to construct the twisted disk embedding and the twisted double embedding
    \[\iota_\Gam:\Uq\hookrightarrow\Tor'_D,\quad \iota_\Gam^{(2)}:\Uq\otimes\Uq\hookrightarrow\Tor'_Z,\]
    where $\Tor'_D$ and $\Tor'_Z$ are finite monomial covers of $\Tor_D$ and $\Tor_Z$, respectively. There is a monomial map $\Phi_{\Theta_0}$ (see \cref{eq:common-product-cover}) such that $\Phi_{\Theta_0}\circ\iota_\Gam^{(2)}=\iota_\Gam^{\otimes 2}$. We also construct an automorphism $\musq_\Gam^*$ of $\Frac\Tor_Z$ generalizing the half Dehn twist of \cite{SS}. It takes each mutable variable to a cluster variable up to a frozen monomial and sends frozen variables to invertible monomials in the frozen variables. In the terminology of \cite{CHL}, it is a quantum quasi-automorphism.

    The first main result is to classify the elements $x\in\Uq$ with finite twisted coproduct and determine which of them satisfy $\iota_\Gam(x)\in\Frac\Tor_D$. Write
    \[\Ufin=\{x\in\Uq\mid \Delta^\Gam(x)\in\Uq\otimes\Uq\}.\]
    For the Belavin-Drinfeld triple $\{1\mapsto 2\}$ in type $A_2$, $K_1K_2$ is group-like for $\Delta^\Gam$, yet its disk image lies outside $\Frac\Tor_D$ (\cref{ex:finite-not-rational}). Both $K_1^2$ and $K_1^{-2}$ have images in $\Tor_D$ (\cref{prop:integral}), but only $K_1^2$ has finite twisted coproduct. Indeed, with $Y$ as above,
    \[(K_1^{-a}\otimes K_1^{-a})\Delta^\Gam(K_1^a)=\frac{\Psi_q(q^{3a}Y)}{\Psi_q(Y)},\quad a\in\Z.\]
    For $a=2$ the quotient is a polynomial in $Y$. For $a=-2$ it is $((1+q^{-1}Y)(1+q^{-3}Y)(1+q^{-5}Y))^{-1}$, a rational function whose expansion has infinitely many nonzero terms.

    The elements in $\Ufin$ satisfying $\iota_\Gam(x)\in\Frac\Tor_D$ form a Hopf algebra $\Hq$ under the twisted operations (\cref{main:matrix}). To describe its generators, let $\pi:\Uq\to\End(\F^N)$ be the standard representation and consider the Faddeev-Reshetikhin-Takhtajan $L$-operators \cite{FRT}
    \[L^+=(\pi\otimes\id)(\RG),\quad L^-=(\pi\otimes\id)\left((\RG_{21})^{-1}\right).\]
    To remove the fractional powers of the frozen variables in the disk images of $L^+$ and $L^-$, we divide both matrices on the left by the group-like Cartan element $\kappa=K^t$ of \cref{eq:kappa}. Set $G=\kappa^{-1}L^+$ and $H^-=\kappa^{-1}L^-$, and define
    \[\Hq=\F\langle G_{ij},H^-_{ij},\kappa^{\pm N}\rangle,\quad \Lop=\F\langle L^+_{ij},L^-_{ij}\rangle,\quad 1\le i,j\le N.\]
    To characterize the elements with image in $\Frac\Tor_D$, put
    \[E_i^c=E_iK^{c\T Ae_i},\quad F_i^c=K^{-cAe_i}F_i,\quad Z_i=K^{2\omega e_i},\]
    and set $\Bcart=\F\langle E_i^c,F_i^c,Z_i^{\pm1}\mid 1\le i\le n\rangle$ and $\mathscr F_c=\Frac\Bcart\subseteq\Frac\Uq$. To describe $\Ufin$ in terms of $\Hq$, we use the two lattices
    \[\Lzero=2\omega\Z^n,\quad \Linv=\{v\in\LK\mid (Av)_a=(Av)_{\gamma(a)}\text{ for all }a\in\Gamma_1\}.\]

    We call $\beta=P\circ\Ad(\RG)$ the \textit{twisted braiding}, namely $\beta(x)=P\left(\RG x(\RG)^{-1}\right)$. We use $\iota_\Gam^{(2)}$ to compare $\beta$ with $\musq_\Gam^*$ in the coordinates of $\Sigma_Z$. For tha algebra constructed above, we have the following quantum cluster realization:
    \begin{maintheorem}\label{main:matrix}
        Fix a nilpotent Belavin-Drinfeld triple $\Gam$ and the Cartan parameter $s$ constructed by \cref{lem:cartan}.
        \begin{enumerate}[\normalfont(a)]
            \item Both $\Hq$ and $\Ufin$ are Hopf algebras under the twisted operations. For $X\in\{G,H^-\}$,
            \[\Delta^\Gam(X_{ij})=\sum_{k=1}^N X_{kj}\otimes X_{ik},\quad \epsilon(X)=I_N,\quad \Delta^\Gam(\kappa^{\pm N})=\kappa^{\pm N}\otimes\kappa^{\pm N}.\]
            Furthermore, we have $\Hq=\Ufin\cap\Bcart,$\quad $\Ufin=\bigoplus_{v\in\Linv/(\Linv\cap\Lzero)} K^v\Hq.$
            \item The skew field of fractions of $\Hq$ is $\mathscr F_c$, and $\Uq\cap\mathscr F_c=\Bcart=\{x\in\Uq\mid \iota_\Gam(x)\in\Frac\Tor_D\},$ so $\Hq$ is the largest twisted Hopf subalgebra of $\Uq$ whose image under $\iota_\Gam$ lies in $\Frac\Tor_D$. For $v\in\LK$, we have $K^v\in\mathscr F_c$ if and only if $Av\in 2\Z^n$. If $m$ is the order of $t$ modulo $\Lzero$, then $m\mid N$ and $\Lop=\bigoplus_{j=0}^{m-1}\kappa^j\Hq,$\quad $\iota_\Gam(\Hq)=\iota_\Gam(\Lop)\cap\Tor_D.$
            \item The maps $\iota_\Gam:\Hq\hookrightarrow\Up(\Sigma_D)$ and $\iota_\Gam^{(2)}\circ\Delta^\Gam:\Hq\hookrightarrow\Up(\Sigma_Z)$ are injective homomorphisms into the respective upper quantum cluster algebras.
            \item Put $\mathscr D_\Gam=\Frac\bigl(\iota_\Gam^{(2)}(\Hq\otimes\Hq)\bigr)\subseteq\Frac\Tor_Z$. Then $\musq_\Gam^*(\mathscr D_\Gam)=\mathscr D_\Gam$ and
                  \[\musq_\Gam^*\circ\iota_\Gam^{(2)}=\iota_\Gam^{(2)}\circ P\circ\Ad_{\RG}\quad\text{on }\Hq\otimes\Hq.\]
                  Here $\iota_\Gam^{(2)}$ is applied termwise on the right. Applying $\beta$ to adjacent tensor factors defines a braid group action on $\Frac(\Hq^{\otimes r})$ for every $r\ge 2$.
        \end{enumerate}
    \end{maintheorem}

    We now return to the twisted coproduct on the whole quantum group $U$. Recall that
    \[\Delta^\Gam(x)=\JG^{-1}\Delta(x)\JG.\]
    The key observation is that the non-Cartan part of $\JG^{-1}$ arises from a sequence of mutations of the double seed $\Sigma_Z$. We denote this sequence by $\musq_+$ (\cref{ssec:rows}). It is precisely the sequence that transforms the mutable subquiver of $\Sigma_Z$ into that of $\Zgl$ (\cref{prop:direct-return}).

    In the coordinates of the mutated seed $\musq_+(\Sigma_Z)$, the twisted coproducts of all $x\in U$ are Laurent on a single finite monomial cover. For $\Gamma_1\ne\varnothing$, pulling them back to the initial seed $\Sigma_Z$ can give nonrational series even on a finite monomial cover (\cref{cor:not-rational}). In \cref{main:gluing} we determine the smallest cones supporting these series and those of the twisted braiding.

    Let $\Lambda_D$ and $\Lambda_Z$ denote the exponent lattices of $\Tor_D$ and $\Tor_Z$. While the images of $E_i^c$ and $F_i^c$ have integral exponents, those of the original generators $E_i,F_i,K_i$ may have fractional exponents. We therefore enlarge $\Lambda_D$ and $\Lambda_Z$ to finite-index lattice extensions $\Ldisk$ and $\Lphys$ by adjoining the exponent vectors occurring in the images of these generators (see \cref{eq:physical-lattice}). Write $U_L$ and $U_R$ for the images of $U\otimes 1$ and $1\otimes U$, respectively, under $\iota_\Gam^{(2)}$. By \cref{main:rational}(c), for $\Gamma_1\ne\varnothing$ the elements of $U_L$ cannot all be Laurent on the same cover of $\musq_+(\Sigma_Z)$ as the twisted coproducts. Set $\delta_{\mathrm{SS}}=\iota_\Gam^{(2)}\circ\Delta$ for the realization of the standard coproduct and $\mathsf S_c=\Ad(q^{-c})$ for conjugation by $q^{-c}$.

    For a lattice $L$ with skew form and a pointed rational polyhedral cone $C\subset L\otimes\Rr$, define the following ring and its Ore skew field of fractions
    \[R_C(L)=\left\{\sum_{u\in L}a_uM(u)\middle| \begin{array}{l}
        a_u\in\F, \{u:a_u\ne 0\}\subseteq T+(C\cap L)\\
        \text{for some finite set }T\subset L
    \end{array}\right\},\quad \mathcal K_C(L)=\Frac R_C(L),\]
    where $M(u)$ is the based monomial of exponent $u$.

    Recall that a quantum cluster mutation factors into a monomial transformation followed by conjugation by a quantum dilogarithm or its inverse \cite{SS}. For monomials $X,Y$ with $XY=q^2YX$, the functional equation used in the $A_2$ example gives
    \[\Psi_q(X)Y\Psi_q(X)^{-1}=Y\Psi_q(q^2X)\Psi_q(X)^{-1}=Y+qYX,\]
    which produces the two terms in the quantum exchange relation. For a sequence of mutations, we call the composition of the monomial transformations its \textit{monomial part}. The full transformation consists of this monomial part followed by conjugation by an ordered product of quantum dilogarithms and their inverses whose arguments are monomials in the initial quantum torus (see \cref{lem:sequence}).

    To determine the smallest cones needed for these completions, we study the mutation sequence $\musq_\Gam$ underlying the automorphism $\musq_\Gam^*$. The sequence $\musq_\Gam$ begins with $\musq_+$, followed by a sequence $\musq_0$ generalizing the half Dehn twist of Schrader and Shapiro. Finally, we perform the mutations of $\musq_+$ in reverse order after relabelling the mutable vertices. On $\Zgl$ itself, $\musq_0$ preserves the full exchange matrix up to this relabelling (see \cref{prop:direct-return}(b)).

    Let $r_+$ and $l$ be the lengths of $\musq_+$ and $\musq_\Gam$, respectively. We take sign $+1$ on $\musq_+\musq_0$ and $-1$ on the reversed sequence. Write the resulting dilogarithm factors as $\Psi_q(M(y_j))^{\sigma_j}$, where $\sigma_j$ is the sign of the $j$-th mutation and $y_j\in\Lambda_Z$ is the exponent of its signed argument (see \cref{def:signed,lem:sequence}). Define the cones
    \[C_\Gam=\sum_{j=1}^{r_+}\Rr_{\ge 0}y_j,\quad \Cbr=\sum_{j=1}^l\Rr_{\ge 0}y_j.\]
    We apply $\iota_\Gam^{(2)}$ termwise to the series below. The ordered product of the first $r_+$ quantum dilogarithms is $\mathscr J=\iota_\Gam^{(2)}(\JG^{-1}q^c)$.

    To study coassociativity of the twisted coproduct and the braid relation, we use the embedding $\iota_\Gam^{\otimes 3}$ of $U^{\otimes 3}$ and write $L_3=\Ldisk^{\oplus 3}$ for the resulting lattice of exponents. Applying $\beta$ to the first two or the last two tensor factors gives the maps
    \[\mathcal B_1=P_{12}\circ\Ad(\RG_{12}),\quad \mathcal B_2=P_{23}\circ\Ad(\RG_{23}),\]
    where $P_{ij}$ interchanges the $i$-th and $j$-th tensor factors and $\RG_{ij}$ denotes $\RG$ placed in those two factors, with $1$ in the remaining factor. We use the words $121$ and $212$ to record the order in which we apply $\mathcal B_1$ and $\mathcal B_2$. For each word, we write the arguments of the quantum dilogarithms as monomials $M(u)$ with $u\in L_3$. Their exponent vectors generate the cones $C_{121}$ and $C_{212}$, respectively. In \cref{ssec:orders}, we construct a cone $C_3$ containing both cones and the exponents needed to expand the two iterated twisted coproducts.

    Write $\widehat\mu_{\musq_+}^*$ for the pullback along $\musq_+$ extended to the completed quantum tori, $\tau_+$ for its monomial part, and $W_{\mathcal A}$ for the exponent map of the monomial part of $\musq_\Gam^*$ (see \cref{eq:WA,thm:braidcluster,prop:cone-mutation}). The last result in this paper is the following cluster realization of the full $U_q(\sll_N)$.
    \begin{maintheorem}\label{main:gluing}
        Fix a nilpotent triple $\Gam$ of type $A_n$ and the Cartan datum of \cref{lem:cartan}.
        \begin{enumerate}[\normalfont(a)]
            \item The subalgebras $U_L,U_R$ and $\Frac\Tor_Z$ generate $\Frac\Tor(\Lphys)$ as a skew field. The twisted coproduct yields an injection
            \[\widehat\delta_\Gam=\iota_\Gam^{(2)}\circ\Delta^\Gam=\Ad(\mathscr J)\circ\mathsf S_c\circ\delta_{\mathrm{SS}}: U\hookrightarrow R_{C_\Gam}(\Lphys).\]
            For every $x\in U$, the element $(\widehat\mu_{\musq_+}^*)^{-1}\widehat\delta_\Gam(x)=\tau_+^{-1}\mathsf S_c(\delta_{\mathrm{SS}}(x))$ is a Laurent polynomial in the variables of $\musq_+(\Sigma_Z)$ with exponents in $\frac1m\Z$ for some positive integer $m$ independent of $x$.
            \item The twisted coproduct is coassociative in the completed quantum torus. For every $x\in U$, both iterated coproducts are well defined in the same cone series ring and satisfy
            \[\iota_\Gam^{\otimes 3}\left((\Delta^\Gam\otimes\id)\Delta^\Gam(x)\right)=\iota_\Gam^{\otimes 3}\left((\id\otimes\Delta^\Gam)\Delta^\Gam(x)\right)\in R_{C_3}(L_3).\]
            \item {\raggedright The automorphism $\musq_\Gam^*$ extends to an isomorphism
            \[\widehat{\musq}_\Gam^*:\mathcal K_{W_{\mathcal A}^{-1}\Cbr}(\Lphys)\xrightarrow{\sim}\mathcal K_{\Cbr}(\Lphys).\]
            It realizes the twisted braiding \mbox{$\beta=P\circ\Ad(\RG)$} on $U_L$ and $U_R$ with values in $R_{\Cbr}(\Lphys)$. Moreover, the braid relation \mbox{$\mathcal B=\mathcal B_1\mathcal B_2\mathcal B_1=\mathcal B_2\mathcal B_1\mathcal B_2$} holds on $U^{\otimes 3}$ with values in $R_{C_3}(L_3)$.\par}
            \item One has $C_{121}=C_{212}=C_3$. Furthermore, for any pointed rational polyhedral cone $C$ in the respective exponent space,
            \begin{align*}
                \widehat\delta_\Gam(U)\subseteq R_C(\Lphys) &\iff C_\Gam\subseteq C\\
                \widehat{\musq}_\Gam^*(U_L\cup U_R)\subseteq R_C(\Lphys) &\iff \Cbr\subseteq C\\
                \mathcal B(U^{\otimes 3})\subseteq R_C(L_3) &\iff C_3\subseteq C .
            \end{align*}
            The same equivalences hold with $\mathcal K_C$ in place of $R_C$ when the two skew fields are compared by their expansions in a common Novikov skew field $\Nov_w$, where $w$ is injective on the lattice and strictly positive away from zero on both cones.
        \end{enumerate}
    \end{maintheorem}

    For $\Gamma_1=\varnothing$, the sequence $\musq_+$ is empty and $\musq_\Gam$ reduces to $\musq_0$. The twist $\JG$ then consists only of its Cartan factor $q^c$, with $c=s$ for the parameter of \cref{lem:cartan}. Hence $\Delta^\Gam=\mathsf S_c\circ\Delta$ and $\beta=\mathsf S_c\circ(P\circ\Ad(\R))\circ\mathsf S_c^{-1}$. Removing this Cartan conjugation recovers the coproduct and braiding of \cite{SS}. In particular, the map $\delta^{\mathrm{gl}}$ of \cref{cor:direct-coproduct} reduces to $(\iota\otimes\iota)\circ\Delta$ for the embedding $\iota$ obtained by Cartan reduction in \cref{lem:reduced}.

    We prove \cref{main:rational} in \cref{sec:obstruction}. Constructing the seeds in \cref{sec:seeds} and the Hopf algebra $\Hq$ in \cref{sec:L-ops}, identifing the quantum dilogarithms arising from the mutations in \cref{sec:mutations}, we complete the proof of \cref{main:matrix} in \cref{sec:finish-B}. The final result \cref{main:gluing} will be proved in \cref{sec:completions,sec:least-cones}, where we first construct the completions and then establish their minimality. In \cref{app:double} we lift \cref{main:rational,main:matrix,main:gluing} to the unreduced Drinfeld double $\Dfr$. For the analogue of \cref{main:matrix}, we construct the lifted Hopf algebra in a Cartan extension of $\Dfr$, show that its intersection with $\Dfr$ need not be a Hopf algebra, and characterize the largest Hopf subalgebra contained in this intersection via the iterated coproduct (\cref{prop:double-core,prop:double-strict}).

    \subsection*{Acknowledgements}
    The authors are deeply grateful to Michael Gekhtman and Gus Schrader for many essential discussions and key insights. Their generous time and thoughtful remarks were invaluable in shaping this paper.

    \subsection*{Use of AI}
    The proof strategies in this paper are due to the authors. The authors used GPT Astra to explore formulations, proofs, and computations, and Gemini to substantively assist the writing and exposition. All arguments and computations were verified by the authors, who take full responsibility for the mathematical content of this paper.

    \section{Preliminaries}\label{sec:prelim}
    Quantum dilogarithms enter the problem twice. They occur in the formula for a quantum mutation and in the Belavin-Drinfeld twist. To compare the two formulas we shall use the embedding of Schrader and Shapiro \cite{SS}.

    \subsection{Quantum mutations}\label{ssec:basic-defs}
    Write $\theta(i)=N-i$, $[x]_+=\max(x,0)$, $\one{\mathcal S}$ for the indicator of $\mathcal S$, and $\ee_{ij}$ for the matrix units.

    \begin{definition}\label{def:torus}
        For a finite-rank lattice $\Lambda$ with skew form $\Omega:\Lambda\times\Lambda\to d^{-1}\Z$, the \textit{based quantum torus} $\Tor=\Tor(\Lambda,\Omega)$ has $\F$-basis $\{M(u)\mid u\in\Lambda\}$ and product $M(u)M(v)=q^{\Omega(u,v)}M(u+v)$. A \textit{finite monomial cover} is $\Tor(\Lambda',\Omega)$ for a finite-index extension $\Lambda\subseteq\Lambda'$, with $\Omega$ extended by linearity. Write $\Frac\Tor$ for the Ore skew field of fractions of $\Tor$.
    \end{definition}
    Recall that the quantum dilogarithm $\Psi_q(x)=\prod_{r\ge0}(1+q^{2r+1}x)^{-1}$ satisfies
    \begin{equation}\label{eq:dilog}
        \Psi_q(q^2x)=(1+qx)\Psi_q(x),\quad \Psi_q(u)\Psi_q(v)=\Psi_q(u+v),\quad uv=q^{-2}vu.
    \end{equation}
    For $Y=M(y)$ and $c=\Omega(y,u)$,
    \begin{equation}\label{eq:AdPsi}
        \Ad\Psi_q(Y)(M(u))=M(u)\frac{\Psi_q(q^{2c}Y)}{\Psi_q(Y)}.
    \end{equation}
    If $\Omega(y,\Lambda)\subseteq\Z$, this induces an automorphism of $\Frac\Tor$.

    \begin{definition}\label{def:graded-series}
        For a nonzero linear form $g:\Lambda\to\Q$, let $\Tor^g$ consist of formal sums $\sum_u a_u M(u)$ bounded below in $g$-degree and finite in each degree. Choose $\nu\in\Lambda$ with $g(\nu)$ the positive generator of $g(\Lambda)$. Let $\mathcal K^g$ be the skew field of Laurent series in $M(\nu)$ with coefficients in $\Frac\Tor(\ker g)$ on the left. It contains both $\Tor^g$ and $\Frac\Tor$.
    \end{definition}

    \begin{definition}\label{def:seed}
        We encode a \textit{quantum seed} $\Sigma$ by a nonsingular integral skew-symmetric matrix $Q$ of size $t$, with the $m$ mutable vertices first. Set
        \[\Tor_\Sigma=\Tor(\Z^t,Q^{-1}),\quad A_j=M(e_j),\quad X_k=M(Qe_k),\quad 1\le k\le m.\]
        For a mutation at $k$ with sign $\sigma=\pm1$, let $E=E_{k,\sigma}(Q)$ be the involution given by $Ee_k=-e_k$ and $Ee_j=e_j+[\sigma Q_{kj}]_+e_k$ for $j\ne k$. The mutated matrix is $E\T QE$. The \textit{monomial part} of $\mu_k^*$ is the torus isomorphism $\tau_{k,\sigma}:\Tor_{\mu_k\Sigma}\to\Tor_\Sigma$ given by $M'(u)\mapsto M(E\T u)$, where $M'(u)$ denotes the based monomial in the mutated seed.
    \end{definition}
    Let $B$ consist of the first $m$ rows of $Q$. In the conventions of \cite{BZ} at parameter $q^{1/d}$, the extended exchange matrix $\widetilde B=B\T$ and the skew commutation matrix $\Lambda_{\mathrm{BZ}}=2dQ^{-1}$ form a compatible pair since $\widetilde B\T\Lambda_{\mathrm{BZ}}=2d\left(\begin{smallmatrix}I_m&0\end{smallmatrix}\right)$.

    \begin{definition}\label{def:signed}
        For a signed mutation sequence $(k_j,\sigma_j)_{j=1}^r$, put $Q_0=Q$, $L_0=I$, $E_j=E_{k_j,\sigma_j}(Q_{j-1})$, $L_j=L_{j-1}E_j$ and $Q_j=L_j\T QL_j$. Its \textit{signed arguments} are $Y_j^{\sigma_j}$, where $Y_j=M(QL_{j-1}e_{k_j})$.
    \end{definition}
    \begin{lemma}\label{lem:sequence}
        For $\tau(M^{(r)}(u))=M(L_r^{-\mathsf T}u)$, one has
        \[\mu_{k_1}^*\circ\cdots\circ\mu_{k_r}^*=\left(\Ad\Psi_q(Y_1^{\sigma_1})\right)^{\sigma_1}\circ\cdots\circ\left(\Ad\Psi_q(Y_r^{\sigma_r})\right)^{\sigma_r}\circ\tau.\]
    \end{lemma}
    \begin{proof}
        Iterate $\mu_k^*=(\Ad\Psi_q(X_k^\sigma))^\sigma\circ\tau_{k,\sigma}$ \cite{SS}, using $L_{j-1}^{-\mathsf T}Q_{j-1}=QL_{j-1}$.
    \end{proof}
    We allow inverses of the frozen variables $A_{m+1},\dots,A_t$ in the upper quantum cluster algebra $\Up(\Sigma)$. By the quantum upper bound theorem \cite{BZ},
    \begin{equation}\label{eq:upperbound}
        \Up(\Sigma)=\Tor_\Sigma\cap\bigcap_{k\text{ mutable}}\mu_k^*(\Tor_{\mu_k\Sigma}).
    \end{equation}

    In \cref{sec:L-ops,sec:finish-B} we use the following criterion to test whether a Laurent polynomial remains Laurent after mutation at $k$. For each $u$, the auxiliary polynomial $P_u$ collects the terms with exponents in $u+\Z Qe_k$ so that their sum is $M(u)P_u(X_k)$.
    \begin{lemma}\label{lem:adjacent-laurent}
        Let $f=\sum_u c_uM(u)\in\Tor_\Sigma$ and let $k$ be mutable. For $u\in\Z^t$, put $m=-u_k$ and $P_u(x)=\sum_{j\in\Z}c_{u+jQe_k}q^{jm}x^j$. Then $f\in\mu_k^*(\Tor_{\mu_k\Sigma})$ if and only if, for every $u$ with $m>0$, $P_u(x)$ is divisible by $\prod_{r=1}^m(1+q^{2r-1}x)$ in $\F[x^{\pm1}]$. For $m=1$ the condition is $\sum_j(-1)^jc_{u+jQe_k}=0$.
    \end{lemma}
    \begin{proof}
        Group the terms of $f$ by their exponents modulo $\Z Qe_k$. The terms with exponents in $u+\Z Qe_k$ sum to $M(u)P_u(X_k)$ since $M(u)X_k^j=q^{-jm}M(u+jQe_k)$. Applying $(\Ad\Psi_q(X_k))^{-1}$ to this sum gives
        \[M(u)P_u(X_k)\frac{\Psi_q(X_k)}{\Psi_q(q^{2m}X_k)}.\]
        Clearing right denominators preserves each coset, so the criterion follows from \cref{eq:dilog,lem:sequence}.
    \end{proof}

    \subsection{The Belavin-Drinfeld twist}\label{ssec:twist-conventions}
    We use the simple root and coroot bases of $\fh^*$ and $\fh$, respectively. Thus $\alpha(H_j)=(A\alpha)_j$. The coroot eigenvalues of the standard representation are $\xi_k=(e_k-e_{k-1})\T$ for $1\le k\le N$, with $e_0=e_N=0$.

    \begin{definition}\label{def:cartan-extension}
        Let $\Uq$ be obtained from $U$ by adjoining the group-like elements $K_i^{\pm 1/d_0}$ for $1\le i\le n$. We use $E_i=(q-q^{-1})e_i$ and $F_i=(q-q^{-1})f_i$ in terms of the Chevalley generators, with coproduct
        \[\Delta(E_i)=E_i\otimes 1+K_i\otimes E_i,\quad \Delta(F_i)=F_i\otimes K_i^{-1}+1\otimes F_i,\quad \Delta(K^v)=K^v\otimes K^v.\]
    \end{definition}
    For $B\in\mathrm{Mat}_n(\Q)$ write $q^B=q^{\sum_{i,j}B_{ij}H_i\otimes H_j}$. In the conventions of \cite{SS}, with $K_i'=K_i^{-1}$ and the positive roots in a normal order,
    \begin{equation}\label{eq:R}
        \R=\bar\R q^{-\omega},\quad \bar\R=\prod_{\alpha>0}^{\to}\Psi_q(-E_\alpha\otimes F_\alpha).
    \end{equation}
    The standard representation $\pi:\Uq\to\End(\F^N)$ is given by
    \[\pi(E_i)=(q-q^{-1})\ee_{i,i+1},\quad \pi(F_i)=(q-q^{-1})\ee_{i+1,i},\quad \pi(K^v)=\diag(q^{\xi_1v},\dots,q^{\xi_Nv}).\]

    For a nilpotent Belavin-Drinfeld triple $\Gam$, write $\Gamma_1^{(m)}=\Dom\gamma^m$ and $h=\max(\{0\}\cup\{m\ge1\mid\Gamma_1^{(m)}\ne\varnothing\})$. The maximal chains of arrows $i\mapsto\gamma(i)$, including isolated roots, are the \textit{$\gamma$-strings} \cite{GV}. We order the $c_0=n-|\Gamma_1|$ strings by their initial roots. Put
    \[\fl=\{x\in\Q^n\mid (Ax)_i=(Ax)_{\gamma(i)}\text{ for }i\in\Gamma_1\}.\]
    Let $\Omega_\fl$ be its Casimir tensor and $\hat\gamma$ the unique $A$-isometry fixing $\fl$ pointwise and taking $e_i$ to $e_{\gamma(i)}$ for $i\in\Gamma_1$ \cite{ESS}. On the positive Borel with rational Cartan powers, set $\gamma(K^v)=K^{\hat\gamma v}$ and $\gamma(E_i)=E_{\gamma(i)}$ for $i\in\Gamma_1$, with $\gamma(E_i)=0$ otherwise.

    \begin{definition}\label{def:admissible}
        A skew-symmetric $s\in\mathrm{Mat}_n(\Q)$ is \textit{admissible} for $\Gam$ if
        \begin{equation}\label{eq:admissible}
            sA(e_{\gamma(i)}-e_i)=\tfrac12(e_i+e_{\gamma(i)}),\quad i\in\Gamma_1.
        \end{equation}
        Put $c=s-\tfrac12(\omega-\Omega_\fl)$. For $(\Delta^{\mathrm{op}},\R^{-1})$ the twist of \cite{ESS} is
        \begin{equation}\label{eq:ESS}
            J_{\gamma,s}=\left(\prod_{m=1}^h(\gamma^m\otimes\id)(\R^{-1})\right) q^{-s-\frac12(\omega-\Omega_\fl)-\sum_{m=1}^h\hat\gamma^m\omega}
        \end{equation}
        with the factors ordered by increasing $m$. For $\JG=J_{\gamma,s}^{21}$ set
        \begin{equation}\label{eq:JG}
            \Delta^\Gam(x)=\JG^{-1}\Delta(x)\JG,\quad \RG=(\JG^{21})^{-1}\R\JG .
        \end{equation}
    \end{definition}
    Let $\Phi_m^+$ be the set of positive roots supported in $\Gamma_1^{(m)}$. By \cref{eq:ESS},
    \[J_*=\JG^{-1}q^c=\prod_{m=h,\dots,1} \prod_{\alpha\in\Phi_m^+}^{\to}\Psi_q(Y_{m,\alpha}),\]
    with the roots ordered as in \cref{eq:R}. Moving the Cartan factors to the right conjugates $-F_\alpha\otimes\gamma^m(E_\alpha)$ to $Y_{m,\alpha}$ of weights $(-\alpha,\gamma^m(\alpha))$.

    Set $q=\exp(\hbar/2)$, $U_\hbar=U_\hbar(\sll_N)$ and $\mathcal V_r=U_\hbar^{\widehat\otimes r}[\hbar^{-1}]$. Let $\beta_\hbar:\Uq\to\mathcal V_1$ be given by $q^{1/d}\mapsto\exp(\hbar/2d)$, $K^v\mapsto\exp(\frac\hbar2v\T H)$, $E_i\mapsto(q-q^{-1})e_i$ and $F_i\mapsto(q-q^{-1})f_i$.
    \begin{lemma}\label{lem:hbar-series}
        Grade $\Uq^{\otimes r}$ by an integral linear form $g$ on tensor weights. Write $\beta_r=\beta_\hbar^{\otimes r}$ and $v=v_\hbar$.
        \begin{enumerate}[\normalfont(a)]
            \item The map $\beta_r:\Uq^{\otimes r}\to\mathcal V_r$ is injective.
            \item If $\deg_g x_k=k$, $v(\beta_r(x_k))\to\infty$ and $\sum_{k\ge k_0}\beta_r(x_k)=0$, then every $x_k=0$.
            \item Let $x_k$ be the component of degree $k$ in a finite product $\prod_t\Psi_q(Y_t)^{\pm1}$ with $Y_t$ homogeneous, $0<\deg_gY_t\le e$ and $v(\beta_r(Y_t))\ge2$. Then $x_k\in\Uq^{\otimes r}$, $v(\beta_r(x_k))\ge k/e$ and $\sum_k\beta_r(x_k)=\prod_t\Psi_q(\beta_r(Y_t))^{\pm1}$.
        \end{enumerate}
    \end{lemma}
    \begin{proof}
        Injectivity follows from PBW \cite{Lu} and linear independence of the Cartan exponentials, obtained by evaluating along a generic line in $\fh$ and applying a Vandermonde determinant. The projections onto fixed $g$-degrees are $\hbar$-adically continuous, giving (b). By \cref{eq:dilog}, the coefficient of $z^j$ in $\Psi_q(z)^{\pm1}$ has valuation $-j$. Each term of degree $k$ thus has valuation at least $\sum_t j_t\ge k/e$.
    \end{proof}
    Each dilogarithm argument in $\R$ and $\JG^{-1}q^c$ contains two root vectors of $\hbar$-adic order at least one \cite{SS}, so it satisfies the valuation bound in \cref{lem:hbar-series}(c).

    So far the Cartan parameter $s$ has been arbitrary. For the construction of $\Sigma_D$ we choose $s$ so that $p=\tfrac12 A-AsA$ is integral. We specify $p$ by its entries on pairs of initial roots. Let $H$ have columns $\omega\sum_{i\in\str}e_i$ indexed by the $\gamma$-strings $\str$.
    \begin{lemma}\label{lem:cartan}
        There is a unique $p\in\mathrm{Mat}_n(\Z)$ satisfying
        \begin{enumerate}[\normalfont(a)]
            \item $p+p\T=A$,
            \item $pe_{\gamma(i)}=pe_i-Ae_i$ for $i\in\Gamma_1$,
            \item $p_{ab}=0$ for initial roots $a<b$ of distinct $\gamma$-strings.
        \end{enumerate}
        This matrix defines a Cartan datum by
        \[s=\omega\left(\tfrac12 A-p\right)\omega,\quad \Omega_\fl=H(H\T AH)^{-1}H\T,\quad c=s-\tfrac12(\omega-\Omega_\fl).\]
        Then $s$ is admissible, $c-c\T=2s$, and for each $b=\gamma(a)$,
        \begin{equation}\label{eq:cident}
            sA(e_b-e_a)=\tfrac12(e_a+e_b),\quad cA(e_b-e_a)=e_a,\quad c\T A(e_b-e_a)=-e_b.
        \end{equation}
    \end{lemma}
    \begin{proof}
        Conditions (a) and (b) imply
        \begin{equation}\label{eq:pids}
            p_{x,\gamma(y)}=p_{xy}-a_{xy},\quad p_{\gamma(x),y}=p_{xy}+a_{\gamma(x),y},\quad p_{\gamma(x),\gamma(y)}=p_{xy}
        \end{equation}
        whenever defined. For strings $(a_0,a_1,\dots)$ and $(b_0,b_1,\dots)$ this forces
        \begin{equation}\label{eq:pformula}
            p_{a_u b_v}=p_{a_0 b_0}+\sum_{t=1}^u a_{a_t,b_0}-\sum_{t=0}^{v-1} a_{a_u,b_t}.
        \end{equation}
        On initial roots $p_{aa}=1$ and $p_{ab}=0$, $p_{ba}=a_{ab}$ for $a<b$. Conversely, \cref{eq:pformula} with these values satisfies \cref{eq:pids} by $a_{a_{u+1},b_{t+1}}=a_{a_u,b_t}$. Hence $p+p\T-A$ is invariant under $\gamma$ in either index and vanishes on pairs of initial roots.

        The columns of $H$ form a basis of $\fl$ with Gram matrix $H\T AH$. Now $s\T=-s$ by (a), and \cref{eq:cident} follows from (b) and $H\T A(e_b-e_a)=0$.
    \end{proof}
    \begin{corollary}\label{cor:segment}
        Let $i=i_0,i_1,\dots,i_m=j$ ($i_r=\gamma^r(i)$, $m\ge 0$) be a segment of a $\gamma$-string, and put $p_-=\sum_{r=0}^{m-1}e_{i_r}$, $p_+=\sum_{r=1}^m e_{i_r}$. Write $B_r=\hat\gamma^r\omega$ and $S_m=\sum_{r=1}^m B_r$ (with $S_0=0$). Then
        \[S_m\T Ae_j = p_- = cA(e_j-e_i),\quad S_m Ae_i = p_+ = -c\T A(e_j-e_i).\]
    \end{corollary}
    \begin{proof}
        Since $\hat\gamma$ is an $A$-isometry, $B_r\T Ae_j=\hat\gamma^{-r}e_j=e_{i_{m-r}}$ and $B_rAe_i=e_{i_r}$ for $1\le r\le m$. Summing over $r$ and applying \cref{eq:cident} to successive arrows gives the result.
    \end{proof}
    We use the Cartan datum of \cref{lem:cartan} throughout, except in \cref{sec:obstruction} and where we explicitly take $\Gamma_1=\varnothing$ and $s=0$. These two choices of $s$ for the empty triple are distinct, since $s=0$ gives $p=\tfrac12 A$, which is not integral for $n\ge 2$.

    \subsection{The Schrader-Shapiro embedding}\label{ssec:SS}
    Schrader and Shapiro \cite{SS} give their embedding for the Drinfeld double $\Dfr$. We recall their formulas and show how to pass to the quotient $K_iK_i'=1$ and then to the Cartan extension $\Uq$.

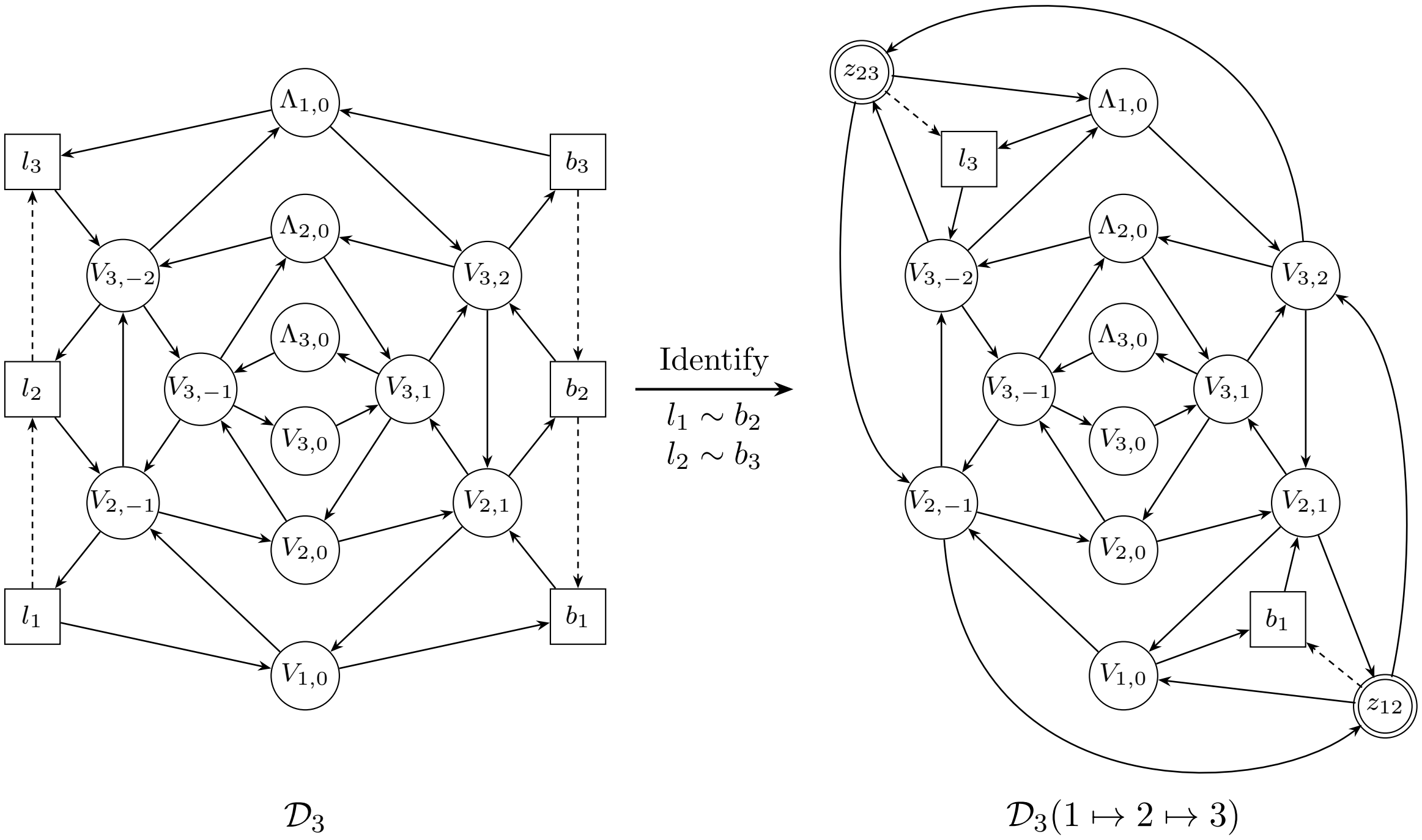
\begin{figure}[ht]
        \centering
        \begin{tikzpicture}[
            vertex/.style={draw,circle,inner sep=0pt,minimum size=21pt,font=\scriptsize},
            frozen/.style={vertex,rectangle,minimum size=17pt},
            glued/.style={vertex,double,double distance=1.1pt,minimum size=18pt},
            arr/.style={-{Stealth[length=4pt,width=3.1pt]},line width=0.5pt},
            half/.style={arr,dash pattern=on 2pt off 1.7pt}
        ]
            \node at (0,-4.63) {$\mathcal D_3$};
            \node at (8.85,-4.63) {$\mathcal D_3(1\mapsto 2\mapsto 3)$};
            \draw[-{Stealth[length=6pt]},thick] (3.57,0) -- node[above,font=\small]{Identify} node[below,align=center,font=\small]{$l_1\sim b_2$\\$l_2\sim b_3$} (5.28,0);
            \foreach \panel in {0,1}{
                \begin{scope}[xshift=\panel*8.85cm]
                    \node[vertex] (L10)  at (0,3.10)       {$\Lambda_{1,0}$};
                    \node[vertex] (L20)  at (0,1.74)       {$\Lambda_{2,0}$};
                    \node[vertex] (L30)  at (0,0.56)       {$\Lambda_{3,0}$};
                    \node[vertex] (V30)  at (0,-0.56)      {$V_{3,0}$};
                    \node[vertex] (V20)  at (0,-1.74)      {$V_{2,0}$};
                    \node[vertex] (V10)  at (0,-3.10)      {$V_{1,0}$};
                    \node[vertex] (V3m1) at (-1.13,0)      {$V_{3,-1}$};
                    \node[vertex] (V3p1) at (1.13,0)       {$V_{3,1}$};
                    \node[vertex] (V3m2) at (-1.97,1.23)   {$V_{3,-2}$};
                    \node[vertex] (V3p2) at (1.97,1.23)    {$V_{3,2}$};
                    \node[vertex] (V2m1) at (-1.97,-1.23)  {$V_{2,-1}$};
                    \node[vertex] (V2p1) at (1.97,-1.23)   {$V_{2,1}$};

                    \foreach \u/\v in {
                        V2m1/V20,V20/V2p1,V3m2/V3m1,V3m1/V30,V30/V3p1,V3p1/V3p2,
                        V3m1/V2m1,V2m1/V3m2,V3p2/V2p1,V2p1/V3p1,
                        V10/V2m1,V2p1/V10,V20/V3m1,V3p1/V20,
                        L10/V3p2,V3m2/L10,L20/V3m2,V3p2/L20,L20/V3p1,V3m1/L20,L30/V3m1,V3p1/L30}
                        \draw[arr] (\u) -- (\v);

                    \ifnum\panel=0
                        \node[frozen] (l3) at (-2.95,2.46)  {$l_3$};
                        \node[frozen] (l2) at (-2.95,0)     {$l_2$};
                        \node[frozen] (l1) at (-2.95,-2.46) {$l_1$};
                        \node[frozen] (b3) at (2.95,2.46)   {$b_3$};
                        \node[frozen] (b2) at (2.95,0)      {$b_2$};
                        \node[frozen] (b1) at (2.95,-2.46)  {$b_1$};
                        \foreach \u/\v in {l1/V10,V10/b1,l2/V2m1,V2p1/b2,l3/V3m2,V3p2/b3,V2m1/l1,V3m2/l2,b1/V2p1,b2/V3p2,L10/l3,b3/L10}
                            \draw[arr] (\u) -- (\v);
                        \foreach \u/\v in {l1/l2,l2/l3,b3/b2,b2/b1}
                            \draw[half] (\u) -- (\v);
                    \else
                        \node[frozen] (l3) at (-1.67,2.49) {$l_3$};
                        \node[frozen] (b1) at (1.67,-2.49) {$b_1$};
                        \node[glued] (Z23) at (-2.83,3.43) {$z_{23}$};
                        \node[glued] (Z12) at (2.83,-3.43) {$z_{12}$};
                        \foreach \u/\v in {Z12/V10,V10/b1,V2p1/Z12,l3/V3m2,V3m2/Z23,b1/V2p1,L10/l3,Z23/L10}
                            \draw[arr] (\u) -- (\v);
                        \draw[arr] (Z23) .. controls (-3.18,1.85) and (-3.16,-0.48) .. (V2m1);
                        \draw[arr] (Z12) .. controls (3.18,-1.85) and (3.16,0.48) .. (V3p2);
                        \draw[arr] (V3p2) .. controls (1.72,4.54) and (-1.52,4.47) .. (Z23);
                        \draw[arr] (V2m1) .. controls (-1.72,-4.54) and (1.52,-4.47) .. (Z12);
                        \draw[half] (Z23) -- (l3);
                        \draw[half] (Z12) -- (b1);
                    \fi
                \end{scope}
            }
        \end{tikzpicture}
        \caption{Boundary identifications for $1\mapsto 2\mapsto 3$ in $\mathcal D_3$. The right panel shows the arrows before doubling the frozen vectors $l_3,b_1$ as in \cref{def:glued}. Double circles mark identified vertices, squares mark frozen vertices, and dashed arrows have weight $\tfrac12$.}
        \label{fig:disk}
    \end{figure}

    Let $\mathcal D_n$ be their quiver for the once-punctured disk. Its arrows are listed in \cref{app:incidence} (see \cref{fig:disk} for $n=3$). Its vertex set $\mathcal V$ consists of $V_{i,r}$ ($1\le i\le n$, $-i\le r\le i$) and $\Lambda_{i,0}$ ($1\le i\le n$), of size $|\mathcal V|=n(n+3)=N^2+N-2$. The vertices $V_{i,\pm i}$ are \textit{frozen}. We call the $N^2-N$ mutable vertices of $\mathcal D_n$ \textit{interior vertices}. Let $\eps$ be the skew-symmetric form on $\Z^{\mathcal V}$ whose value $\eps(u,v)$ is the total weight of arrows $u\to v$ minus that of $v\to u$. All arrows have weight $1$ except the boundary arrows $V_{i,-i}\to V_{i+1,-i-1}$ and $V_{i+1,i+1}\to V_{i,i}$, which have weight $\frac12$.

    \begin{definition}\label{def:prefixes}
        Use the dual labels $V_{i,\pm r}=\Lambda_{\theta(r),\mp\theta(i)}$ for $1\le r\le i\le n$. Rotation by $180^\circ$ sends $V_{i,r}$ to $\Lambda_{i,r}$. For $v\in\mathcal V$, let $[v]\in\Z^{\mathcal V}$ be the standard basis vector at $v$. Put $l_i=[V_{i,-i}]$ and $b_i=[V_{i,i}]$. For the paths from $l_i$ to $b_i$ and from $b_i$ to $l_i$, respectively, set
        \[v_i^u=\sum_{r=-i}^u[V_{i,r}],\quad -i\le u\le i,\quad \ell_i^v=\sum_{r=-\theta(i)}^v[\Lambda_{\theta(i),r}],\quad -\theta(i)\le v\le\theta(i).\]
        The full path sums are $k_i=v_i^i$ and $k_i'=\ell_i^{\theta(i)}$. We call $v_i^u$ with $u<i$ and $\ell_i^v$ with $v<\theta(i)$ the \textit{prefixes}.
    \end{definition}
    For $x\in\Z^{\mathcal V}$, write $X(x)$ for the basis monomial $M(x)$ of $\mathbb D_n=\Tor(\Z^{\mathcal V},-\eps)$ and put $X_v=X([v])$. Thus $X(x)X(y)=q^{-\eps(x,y)}X(x+y)$.
    Schrader and Shapiro \cite{SS} prove that the assignment
    \begin{equation}\label{eq:SSembedding}
        E_i\mapsto\sum_{u=-i}^{i-1}\ii X(v_i^u),\quad
        F_i\mapsto\sum_{v=-\theta(i)}^{\theta(i)-1}\ii X(\ell_i^v),\quad
        K_i\mapsto X(k_i),\quad K_i'\mapsto X(k_i')
    \end{equation}
    embeds the Drinfeld double $\Dfr$ of the Borel subalgebra into $\mathbb D_n$, with image Laurent in every cluster chart.
    \begin{lemma}\label{lem:cartanpair}
        For all $i,j$ and all prefixes,
        \[\eps(k_i,v_j^u)=-\tfrac12 a_{ij},\quad \eps(k_i,\ell_j^v)=\tfrac12 a_{ij},\quad \eps(k_i',v_j^u)=\tfrac12 a_{ij},\quad \eps(k_i',\ell_j^v)=-\tfrac12 a_{ij}.\]
        Both $k_i$ and $k_i'$ pair to $0$ with every interior vertex, and $k_i+k_i'$ lies in $\ker\eps$.
    \end{lemma}
    \begin{proof}
        Compare the coefficients of the prefix monomials in the Cartan relations under \cref{eq:SSembedding}. The interior vertices are differences of consecutive prefixes, and the boundary vertices are initial prefixes.
    \end{proof}

    Set $\hat k_i=k_i+k_i'$, $R_c=\sum_i\Z\hat k_i$ and $L=\Z^{\mathcal V}/R_c$. Write $L_\Q=L\otimes\Q$. By \cref{lem:cartanpair}, $\eps$ descends to $L$. The coefficient of $V_{i,0}$ in $\hat k_j$ is $\delta_{ij}$. Hence the classes of the remaining vertices form a basis of $L$, which has rank $N^2-1$.
    \begin{lemma}\label{lem:reduced}
        For $v\in\Q^n$, put $\kmap(v)=\sum_i v_i(k_i+R_c)\in L_\Q$. The projection $X(x)\mapsto X(x+R_c)$ in \cref{eq:SSembedding} induces an embedding $U\hookrightarrow\Tor(L,-\eps)$. It extends to $\iota:\Uq\hookrightarrow\Tor(\frac1{d_0}L,-\eps)$ by $\iota(K^v)=X(\kmap(v))$ for $v\in\LK$.
    \end{lemma}
    \begin{proof}
        Give $l_i$ degree $e_i$ and all other vertices degree zero. Then \cref{eq:SSembedding} is homogeneous for $\deg E_i=\deg K_i=\deg K_i'=e_i$ and $\deg F_i=0$. Since $\deg\hat k_i=2e_i$, projection is injective in each degree and preserves degrees modulo $2\Z^n$. Modulo $K_iK_i'-1$, multiplication by powers of $K_iK_i'$ brings all terms of a given parity to the same degree. Thus the kernel is generated by the $K_iK_i'-1$.

        In this basis, the coefficient of $l_j$ in $k_i=-k_i'$ is $-\delta_{ij}$. Hence $\kmap(v)\in L$ exactly when $v\in\Z^n$, and distinct classes in $\LK/\Z^n$ give distinct cosets of $L$ in $\frac1{d_0}L$.
    \end{proof}
    Abusing notation, we denote the classes of $l_i,b_i,v_i^u,\ell_i^v$ in the quotient $L$ by the same symbols. Writing $I_{V_i}=\sum_{|r|<i}[V_{i,r}]$ and $I_{\Lambda_j}=\sum_{|r|<j}[\Lambda_{j,r}]$ for the interior path sums, the relation $k_i+k_i'=0$ in $L$ gives
    \begin{equation}\label{eq:K}
        \kmap(e_i)=l_i+b_i+I_{V_i}=-l_i-b_i-I_{\Lambda_{\theta(i)}},\quad 2\kmap(e_i)=I_{V_i}-I_{\Lambda_{\theta(i)}} .
    \end{equation}
    By \cref{lem:cartanpair}, for all $t\in\Q^n$,
    \begin{equation}\label{eq:kappapair}
        \eps(\kmap(t),v_j^u)=-\tfrac12 t\T Ae_j,\quad \eps(\kmap(t),\ell_j^v)=\tfrac12 t\T Ae_j,
    \end{equation}
    and $\kmap(t)$ pairs to $0$ with every interior vertex.

    \section{Obstructions to rationality}\label{sec:obstruction}
    In the example of $U_q(\sll_3)$ in the introduction, the obstruction came from a single quotient of quantum dilogarithms. We show that the same obstruction occurs for every nonempty $\Gamma_1$, even if we choose the two embeddings of $U$ independently. Throughout this section $s$ is any rational solution of \cref{eq:admissible} and $c=s-\tfrac12(\omega-\Omega_\fl)$.

    \subsection{Tensor product embeddings}\label{ssec:chevalley-obstruction}
    Fix $\F$-algebra embeddings $\iota_j:U\hookrightarrow\Tor_j$ into quantum tori for $j=1,2$. We show that $(\iota_1\otimes\iota_2)\Delta^\Gam(x)$ lies outside $\Frac(\Tor_1\otimes\Tor_2)$ for some Cartan generator $x=K_i$, except for the two triples $1\mapsto 3$ and $3\mapsto 1$ in type $A_3$, where we use $x=E_2$.

    Put $R_d(z)=\Psi_q(q^dz)/\Psi_q(z)$. By \cref{eq:dilog}, $R_d(z)$ is rational for $d\in 2\Z$.
    \begin{lemma}\label{lem:odd-torus-germ}
        Let $0\ne Y\in\Tor=\Tor(\Lambda,\Omega)$ be homogeneous of degree $1$ for a rational grading $g$. For $d\in\Q\setminus 2\Z$, adjoin $q^d$ to $\F$ if necessary. Then $R_d(Y)\in\Tor^g$ and $R_d(Y)\notin\Frac\Tor(\Lambda',\Omega)$ for every finite-index extension $\Lambda\subseteq\Lambda'$.
    \end{lemma}
    \begin{proof}
        By \cref{eq:dilog}, $R_d(q^2z)/R_d(z)=(1+q^{d+1}z)/(1+qz)$. If $R_d$ were rational, the divisor of the left-hand side would have degree zero on each $q^{2\Z}$-orbit in $\overline{\F}^\times$, whereas the zero and pole on the right lie in distinct orbits.

        Suppose $R_d(Y)B=P$ with $B,P\in\Tor(\Lambda',\Omega)$ and $B\ne0$. Choose a linear form $\ell$ with a unique minimum on $\supp Y$ at $v$ and replace $\ell$ by $\ell-\ell(v)g$. The lowest $\ell$-term of $Y$ is $cM(v)$ of degree zero. Taking lowest $\ell$-terms gives $R_d(cM(v))B_0=P_0$. On any coset of $\Z v$ meeting $\supp B_0$, this forces $R_d(cz)$ to be rational, a contradiction.
    \end{proof}
    Set $\Tor=\Tor_1\otimes\Tor_2$ and $I=\iota_1\otimes\iota_2$. Since $\iota_j(K_i)$ is a unit, write $\iota_j(K_i)=\lambda_{ji}M(u_{ji})$. Adjoin $d_0$-th roots of the $\lambda_{ji}$ and the required powers of $q$ to $\F$, and the vectors $u_{ji}/d_0$ to the exponent lattice of $\Tor$. In the resulting torus $\widetilde{\Tor}$ we extend $I$ to $\Uq\otimes\Uq$ by setting $\iota_j(K_i^{1/d_0})=\lambda_{ji}^{1/d_0}M(u_{ji}/d_0)$. Define the weights $\wtL(u),\wtR(u)$ of $M(u)\in\widetilde{\Tor}$ by
    \[\Ad_{I(K_i\otimes 1)}M(u)=q^{(A\wtL(u))_i}M(u),\quad \Ad_{I(1\otimes K_i)}M(u)=q^{(A\wtR(u))_i}M(u).\]
    For the grading $\hgt(u)=-\sum_{k=1}^n\wtL(u)_k$, let $\widetilde{\Tor}^{\hgt}$ and $\mathcal K^{\hgt}$ be the completion and the skew Laurent series field of \cref{def:graded-series}. For $\alpha=\sum_k n_k\alpha_k$, the image $I(Y_{m,\alpha})$ has degree $\sum_k n_k>0$. Thus $I(J_*)^{\pm1}\in\widetilde{\Tor}^{\hgt}$ and
    \[I(\Delta^\Gam(x))=I(J_*) I\left(q^{-c}\Delta(x)q^c\right) I(J_*)^{-1}\in\widetilde{\Tor}^{\hgt},\quad x\in U.\]
    \begin{theorem}\label{thm:chevalley-obstruction}
        Let $\Gamma_1\ne\varnothing$ and let $s$ be rational and admissible. There exists $x\in\{K_i,E_i\mid 1\le i\le n\}$ such that $I(\Delta^\Gam(x))\notin\Frac\Tor'$ for every finite monomial cover $\Tor'$ of $\Tor$. Specifically, one can take $x=K_i$ whenever $a_{ia}-a_{i\gamma(a)}$ is odd for some $a\in\Gamma_1$. Otherwise $\Gam$ is $\{1\mapsto 3\}$ or $\{3\mapsto 1\}$ in type $A_3$, and one can take $x=E_2$.
    \end{theorem}
    \begin{proof}
        We suppress $I$ and pass to a common cover so that $\widetilde{\Tor}\subseteq\Tor'$. We work in the skew Laurent series field of $\Tor'$ for the grading $\hgt$. Fix $a\in\Gamma_1$, $b=\gamma(a)$, and define an auxiliary grading
        \[w=-\sum_{k\ne a}(\wtL)_k+\sum_{k\ne b}(\wtR)_k .\]
        Each $Y_{m,\alpha}$ has weights $(-\alpha,\gamma^m(\alpha))$, so its $w$-degree is nonnegative, with equality if and only if $\alpha=\alpha_a$ and $\gamma^m(a)=b$ (hence $m=1$ by nilpotency of $\gamma$). Thus the $w$-degree $0$ part of $J_*$ is $\Psi_q(Y)$ with $Y=Y_{1,\alpha_a}$, which is nonzero of $\hgt$-degree $1$ by injectivity of $\iota_1,\iota_2$ and invertibility of Cartan factors.

        Put $M_i=K_i\otimes K_i$ and $d=a_{ia}-a_{ib}$. Since $M_iYM_i^{-1}=q^{-d}Y$, the lowest $w$-term of $M_i^{-1}\Delta^\Gam(K_i)$ is $R_d(Y)$. If $M_i^{-1}\Delta^\Gam(K_i)=PB^{-1}$ with $P,B\in\Tor'$, comparing lowest $w$-terms gives $R_d(Y)B_0=P_0$ with $B_0\ne0$, impossible for odd $d$ by \cref{lem:odd-torus-germ}. There is always an odd $d$ unless $a$ and $b$ have the same Dynkin neighbours. This occurs only for the endpoints of $A_3$, and nilpotency of $\gamma$ excludes the simultaneous occurrence of both arrows. In the two exceptional cases, \cref{eq:ESS} reduces to
        \begin{equation}\label{eq:single-arrow-twist}
            \JG=\Psi_q(X)^{-1}q^c,\quad X=-q^{-2}F_aK_a\otimes E_bK_b^{-1},\quad Y=q^{-c}Xq^c .
        \end{equation}
        Since $K_1K_2^2K_3$ commutes with $F_a$ ($a\in\{1,3\}$), the element $P=(K_1K_2^2K_3)\otimes 1$ commutes with $\JG$, scales $E_2\otimes 1$ by $q^2$, and fixes $K_2\otimes E_2$. Therefore
        \[S:=\JG^{-1}(E_2\otimes 1)\JG=\frac{P\Delta^\Gam(E_2)P^{-1}-\Delta^\Gam(E_2)}{q^2-1},\]
        so rationality of $\Delta^\Gam(E_2)$ would make $S$ rational. Because $[E_2,F_a]=0$ and $K_aE_2=q^{-1}E_2K_a$, we have $X(E_2\otimes 1)=q^{-1}(E_2\otimes 1)X$, whence $S=\left(q^{-c}(E_2\otimes 1)q^c\right) R_{-1}(Y)$. Cancelling the nonzero Laurent factor $q^{-c}(E_2\otimes 1)q^c$ would put $R_{-1}(Y)\in\Frac\Tor'$, contradicting \cref{lem:odd-torus-germ}.
    \end{proof}
    \begin{corollary}\label{cor:chevalley-tensor}
        For the witness $x$ of \cref{thm:chevalley-obstruction}, there are no $P,B\in U\otimes U$ with $B\ne 0$ and $\Delta^\Gam(x)B=P$. In particular, $\Delta^\Gam(x)\notin U\otimes U$.
    \end{corollary}
    \begin{proof}
        Apply \cref{thm:chevalley-obstruction} to $\iota_1=\iota_2$ from \cref{lem:reduced}.
    \end{proof}
    
    \subsection{Joint embeddings}\label{ssec:joint-laurent}
    We now allow an arbitrary embedding of the division ring generated by $U\otimes 1$, $1\otimes U$ and $\Delta^\Gam(U)$. When $|\Gamma_1|=1$, we show that this division ring cannot embed into the skew field of fractions of any finite-rank quantum torus with commutation parameters in $q^\Q$.

    Assume $|\Gamma_1|=1$, say $\Gamma_1=\{a\}$ and $\gamma(a)=b$, so $\JG=\Psi_q(X)^{-1}q^c$ and $Y=q^{-c}Xq^c$ as in \cref{eq:single-arrow-twist}. Put $\mathscr K=\Frac\widetilde{\Tor}$ and work in $\mathcal K^{\hgt}$.
    \begin{proposition}\label{prop:one-arrow-half-shift}
        For $\Gamma_1=\{a\}$ and every $x\in U$, there exist $A_x,B_x\in\mathscr K$ such that
        \[(\iota_1\otimes\iota_2)\Delta^\Gam(x)=A_x+B_xR_1(Y).\]
        Moreover, the division subring of $\mathcal K^{\hgt}$ generated by $\mathscr K$ and $(\iota_1\otimes\iota_2)\Delta^\Gam(U)$ equals the division subring generated by $\mathscr K$ and $R_1(Y)$.
    \end{proposition}
    \begin{proof}
        Write $T_u(z)=uzu^{-1}$ in $\Frac U$. The map $T_{F_a}$ fixes $F_a$, the $E_j$ with $j\ne a$ and the $F_j$ with $|j-a|>1$, and scales $K_i^{\pm1}$ by integral powers of $q$. For $j$ adjacent to $a$, right-multiplying the Serre relation by $F_a^{-2}$ gives $(T_{F_a}-q)(T_{F_a}-q^{-1})F_j=0$, and for $E_a$, $(T_{F_a}-1)E_a=-(q-q^{-1})(K_a-K_a^{-1})F_a^{-1}$ is a sum of $T_{F_a}$-eigenvectors of eigenvalues $q^{\pm 2}$. Thus every Chevalley generator is a finite sum of $T_{F_a}$-eigenvectors with eigenvalues in $q^\Z$, and similarly for $T_{E_b}$. Since $T_{K_a}$ commutes with $T_{F_a}$ and preserves weights (and likewise $T_{K_b^{-1}},T_{E_b}$), each generator in either tensor factor, and hence each $\Delta(x)$ for $x\in U$, is a finite sum of $T_X$-eigenvectors with eigenvalues in $q^\Z$. The $q^m$-component of $\Delta(x)$ is $P_m(T_X)\Delta(x)$, where $P_m(q^r)=\delta_{mr}$ for every eigenvalue $q^r$ occurring in $\Delta(x)$.

        Conjugating by $q^{-c}$ gives $q^{-c}\Delta(x)q^c=\sum_m Z_m$ with $Z_m\in\mathscr K$ and $YZ_m=q^m Z_m Y$. Hence
        \begin{equation}\label{eq:one-arrow-sum}
            \Delta^\Gam(x)=\Psi_q(Y)\left(\sum_m Z_m\right)\Psi_q(Y)^{-1}=\sum_m Z_m R_m(Y).
        \end{equation}
        By $R_{m+2}(Y)=(1+q^{m+1}Y)R_m(Y)$, the summand $Z_mR_m(Y)$ lies in $\mathscr K$ for even $m$ and in $\mathscr K R_1(Y)$ for odd $m$. By \cref{thm:chevalley-obstruction}, some $x\in U$ has $B_x\ne 0$. Hence $R_1(Y)=B_x^{-1}(\Delta^\Gam(x)-A_x)$.
    \end{proof}
    \begin{example}
        For $N=3$ and $\Gam=\{1\mapsto 2\}$, the exponent sets in \cref{eq:one-arrow-sum} are $\{0,2,4\}$ for $E_1,F_2$, $\{-3,-1\}$ for $E_2,F_1$, $\{3\}$ for $K_1$, and $\{-3\}$ for $K_2$, giving $\Delta^\Gam(K_1)=(K_1\otimes K_1)(1+q^2Y)R_1(Y)$ and
        \[\Delta^\Gam(E_2)=\left(q^{-c}(E_2\otimes 1)q^c(1+Y)^{-1}+q^{-c}(K_2\otimes E_2)q^c\left((1+q^{-2}Y)(1+Y)\right)^{-1}\right)R_1(Y).\]
    \end{example}
    Let $j$ be a Dynkin neighbour of $a$, and set $T=K_j\otimes 1$ and $W=R_1(Y)$. Since $Y$ has weight $-\alpha_a$ in the first factor, $R_1(z)R_1(qz)=1+qz$ gives
    \begin{equation}\label{eq:half-wall}
        TYT^{-1}=qY,\quad WY=YW,\quad TWT^{-1}=R_1(qY)=(1+qY)W^{-1}.
    \end{equation}
    We next show that these relations cannot hold in the fraction field of a quantum torus.
    \begin{lemma}\label{lem:half-shift-return}
        Let $s\ge 1$ be an integer. The skew field of fractions of a finite-rank quantum torus over $\C(q^{1/d})$ with commutation parameters in $q^\Q$ contains no nonzero elements $t,y,w$ satisfying
        \[tyt^{-1}=qy,\quad wy=yw,\quad twt^{-1}w=(1+qy)^s .\]
    \end{lemma}
    \begin{proof}
        Write $q=p^e$, where $e$ clears all parameter denominators. Suppose $t,y,w$ exist and write them as right fractions in the quantum torus. By the Ore condition, we may express both sides of each identity over a common right denominator. The resulting polynomial identities remain valid under specialization of $p$ outside a finite exceptional set, where some coefficient has a pole or some nonzero numerator or denominator vanishes.

        We now specialize $p$ to a complex number $p_0$ outside the exceptional set such that $\zeta=p_0^e$ has even order $2k$. The three identities hold with $q=\zeta$ in the skew field of fractions $\mathcal D$ of the specialized torus. Suitable powers of the torus generators are central and span a finite-index Laurent subring, so $\mathcal D$ is finite-dimensional over its centre $Z_0$ \cite{HLY}. The subfield $Z_0(y,w)\subseteq\mathcal D$ is commutative and finite-dimensional over $Z_0$, and $\sigma:=\Ad_t$ preserves it while fixing $Z_0$, so $\sigma$ must have finite order on $Z_0(y,w)$. Yet $\sigma^2(w)=((1+\zeta^2y)/(1+\zeta y))^s w$, and $\zeta^k=-1$ yields
        \begin{equation*}
            \sigma^{2k}(y)=y,\quad
            \sigma^{2k}(w)=\left(\prod_{i=0}^{k-1}\frac{1+\zeta^{2i+2}y}{1+\zeta^{2i+1}y}\right)^s w
            =\left(\frac{1-(-y)^k}{1+(-y)^k}\right)^s w .
        \end{equation*}
        Since $tyt^{-1}=\zeta y$ prevents $y$ from being a complex scalar (its minimal polynomial over $\C$ would split), $y$ is transcendental over $\C$. Thus the rational factor in the equation above has infinite multiplicative order, so $\sigma^{2k}$ has infinite order on $Z_0(y,w)$, a contradiction.
    \end{proof}
    \begin{theorem}\label{thm:no-mixed-seed}
        Let $\Gamma_1=\{a\}$ and let $s$ be rational and admissible. The division subring $\mathcal D_{\mathrm{joint}}\subseteq\mathcal K^{\hgt}$ generated by $U\otimes 1$, $1\otimes U$, and $\Delta^\Gam(U)$ admits no $\F$-algebra embedding into the fraction field of a quantum torus as in \cref{lem:half-shift-return}.
    \end{theorem}
    \begin{proof}
        We construct elements of $\mathcal D_{\mathrm{joint}}$ satisfying \cref{lem:half-shift-return}. Put $\sigma=\Ad_T$ with $T=K_j\otimes 1$ as in \cref{eq:half-wall}. If $d_i=a_{ia}-a_{ib}$ is odd for some $i$, set $M_i=K_i\otimes K_i$, $B=M_i^{-1}\Delta^\Gam(K_i)=R_{d_i}(Y)$, and $H=B^{-1}\sigma^2(B)$. By \cref{eq:dilog},
        \begin{equation}\label{eq:recover-mixed-Y}
            H=\frac{1+q^{d_i+1}Y}{1+qY},\quad Y=(H-1)(q^{d_i+1}-qH)^{-1}\in\mathcal D_{\mathrm{joint}},
        \end{equation}
        where $q^{d_i+1}-qH=(q^{d_i+1}-q)(1+qY)^{-1}\ne 0$. Since $d_i$ is odd, iterating $R_{m+2}(Y)=(1+q^{m+1}Y)R_m(Y)$ gives $B=f(Y)R_1(Y)$ for some nonzero $f\in\F(z)$. Hence $W=f(Y)^{-1}B\in\mathcal D_{\mathrm{joint}}$, and $T,Y,W$ satisfy \cref{lem:half-shift-return} with $s=1$.

        In the remaining $A_3$ cases $\{1\mapsto 3\}$ and $\{3\mapsto 1\}$, take $T=K_2\otimes 1$. Here $M_a^{-1}\Delta^\Gam(K_a)=R_2(Y)=1+qY$ recovers $Y\in\mathcal D_{\mathrm{joint}}$. With $P=(K_1K_2^2K_3)\otimes 1$, the proof of \cref{thm:chevalley-obstruction} gives
        \[V:=(E_2\otimes 1)^{-1}\frac{P\Delta^\Gam(E_2)P^{-1}-\Delta^\Gam(E_2)}{q^2-1}=H_2R_{-1}(Y)\in\mathcal D_{\mathrm{joint}},\]
        where $H_2$ is an invertible Cartan monomial in the second factor (hence commutes with $T$). Using $R_{-1}(z)=R_1(q^{-1}z)^{-1}$ and $R_1(q^{-1}z)R_1(z)=1+z$, we obtain $V^{-1}\sigma(V)=(1+Y)W^{-2}$, so $W^2\in\mathcal D_{\mathrm{joint}}$ and $T,Y,W^2$ satisfy \cref{lem:half-shift-return} with $s=2$.
    \end{proof}

    Dropping the assumption that $|\Gamma_1|=1$, we next show that $U\otimes 1$ and $\Delta^\Gam(U)$ cannot both be Laurent in a common quantum torus: for any $a\in\Gamma_1$, the two units $K_a\otimes 1$ and $\Delta^\Gam(K_a)$ already prevent this.
    \begin{proposition}\label{prop:joint-laurent}
        For each arrow $a\mapsto b=\gamma(a)$ in $\Gam$, the subalgebra generated by $(K_a\otimes 1)^{\pm 1}$ and $\Delta^\Gam(K_a)^{\pm 1}$ admits no embedding into any quantum torus over a field, nor into any upper quantum cluster algebra.
    \end{proposition}
    \begin{proof}
        Put $T=K_a\otimes 1$, $M=K_a\otimes K_a$, $D=\Delta^\Gam(K_a)$, and $J_*=\JG^{-1}q^c$, so $D=J_* M J_*^{-1}$. For $Z=\sum_u c_u M(u)$, let $[Z]_\nu$ be the sum of the terms with $(\wtL(u),\wtR(u))=\nu$. Take $\nu=(-\alpha_a,\alpha_b)$. Since $J_*$ has constant term $1$ and nilpotency of $\gamma$ allows only $m=1$ at weight $\nu$, \cref{eq:dilog} gives $[J_*]_\nu=Y_{1,\alpha_a}/(q-q^{-1})=:Y\ne 0$. Because $\Ad_M(Y)=q^{a_{ab}-2}Y$ and $\Ad_T(Y)=q^{-2}Y$, we find
        \[[D]_0=M,\quad [D]_\nu=YM-MY=(1-q^{a_{ab}-2})YM.\]
        Using $[D^{-1}]_\nu=-M^{-1}[D]_\nu M^{-1}$, the multiplicative commutator $W=TDT^{-1}D^{-1}$ has constant term $1$ and
        \[[W]_\nu=(q^{-2}-1)(1-q^{a_{ab}-2})Y,\quad [TWT^{-1}-W]_\nu=(q^{-2}-1)^2(1-q^{a_{ab}-2})Y\ne 0\]
        (as $a\ne b$ gives $a_{ab}\in\{0,-1\}$). Thus $T$ does not commute with $W$. In any quantum torus over a field, every unit is a scalar multiple of a monomial, so the multiplicative commutator of any two units is a central scalar. Therefore the subalgebra generated by $T^{\pm 1}$ and $D^{\pm 1}$ cannot embed into any quantum torus over a field, nor into any upper quantum cluster algebra.
    \end{proof}
    \begin{proof}[Proof of \cref{main:rational}]
        Parts~(a), (b), and~(c) follow from \cref{thm:chevalley-obstruction}, \cref{thm:no-mixed-seed}, and \cref{prop:joint-laurent}, respectively.
    \end{proof}

    \section{\texorpdfstring{The seeds $\Sigma_D$ and $\Sigma_Z$}{The seeds Sigma D and Sigma Z}}\label{sec:seeds}
    Returning to the Cartan parameter of \cref{lem:cartan}, we first form the quivers $\Dgl$ and $\Zgl$ by amalgamation and then construct the quantum seeds $\Sigma_D$ and $\Sigma_Z$ used both for $\Hq$ and for all of $U$. We also construct the embeddings $\iota_\Gam$ and $\iota_\Gam^{(2)}$ and determine how to enlarge the exponent lattices of $\Tor_D$ and $\Tor_Z$ to realize $U$ and $U\otimes U$, respectively.

    \subsection{Amalgamation of boundary vertices}\label{ssec:direct-gluing}
    Let $V=\Z^{\mathcal V}$. To construct $\Dgl$, identify $l_a$ with $b_{\gamma(a)}$ in $\mathcal D_n$ for each $a\in\Gamma_1$. For $\Zgl$, take two copies of $\mathcal D_n$, labelled $L$ and $R$, with skew form $\eps\oplus\eps$ on $V\oplus V$. As in the construction of $\mathcal Z_n$ in \cite{SS}, identify $b_i^L$ with $l_i^R$ for $1\le i\le n$. In addition, identify $l_a^L$ with $b_{\gamma(a)}^R$ for each $a\in\Gamma_1$. In $\Zgl$ we call the identifications indexed by $i$ \textit{ordinary} and those indexed by $a$ \textit{additional} (see \cref{fig:double-gluing}).

    \begin{figure}[ht]
        \centering
        \begin{tikzpicture}[
            vertex/.style={draw,circle,inner sep=0pt,minimum size=21pt,font=\scriptsize},
            frozen/.style={vertex,rectangle,minimum size=17pt},
            arr/.style={-{Stealth[length=4pt,width=3.1pt]},line width=0.5pt},
            half/.style={arr,dash pattern=on 2pt off 1.7pt},
            identify/.style={double,double distance=1.5pt,line width=0.4pt},
            joint/.style={fill=white,inner sep=3pt,font=\small}
        ]
            \foreach \side/\offset in {L/0,R/8.10}{
                \begin{scope}[xshift=\offset cm,name suffix=\side]
                    \node[vertex] (L10)  at (0,2.16)       {$\Lambda_{1,0}$};
                    \node[vertex] (L20)  at (0,0.64)       {$\Lambda_{2,0}$};
                    \node[vertex] (V20)  at (0,-0.64)      {$V_{2,0}$};
                    \node[vertex] (V10)  at (0,-2.16)      {$V_{1,0}$};
                    \node[vertex] (V2m1) at (-1.39,0)      {$V_{2,-1}$};
                    \node[vertex] (V2p1) at (1.39,0)       {$V_{2,1}$};
                    \node[frozen] (l2)   at (-2.65,1.27)   {$l_2^{\side}$};
                    \node[frozen] (l1)   at (-2.65,-1.27)  {$l_1^{\side}$};
                    \node[frozen] (b2)   at (2.65,1.27)    {$b_2^{\side}$};
                    \node[frozen] (b1)   at (2.65,-1.27)   {$b_1^{\side}$};

                    \foreach \u/\v in {
                        l1/V10,V10/b1,l2/V2m1,V2m1/V20,V20/V2p1,V2p1/b2,
                        V2m1/l1,b1/V2p1,V10/V2m1,V2p1/V10,
                        L10/l2,b2/L10,L20/V2m1,V2p1/L20,L10/V2p1,V2m1/L10}
                        \draw[arr] (\u) -- (\v);
                    \draw[half] (l1) -- (l2);
                    \draw[half] (b2) -- (b1);
                    \node at (0,-3.06) {$\mathcal D_2^{\side}$};
                \end{scope}
            }
            \draw[identify] (b2L) -- node[joint] {$o_2$} (l2R);
            \draw[identify] (b1L) -- node[joint] {$o_1$} (l1R);
            \draw[identify,rounded corners=8pt] (l1L.west) -- (-3.55,-1.27) -- (-3.55,3.12) -- node[joint] {$z_1$} (11.65,3.12) -- (11.65,1.27) -- (b2R.east);
        \end{tikzpicture}
        \caption{Gluing two copies of $\mathcal D_2$ to obtain $\mathcal Z_2(1\mapsto 2)$. Double lines mark the identifications at $o_1,o_2$ and $z_1$. Only $l_2^L$ and $b_1^R$ remain frozen.}
        \label{fig:double-gluing}
    \end{figure}
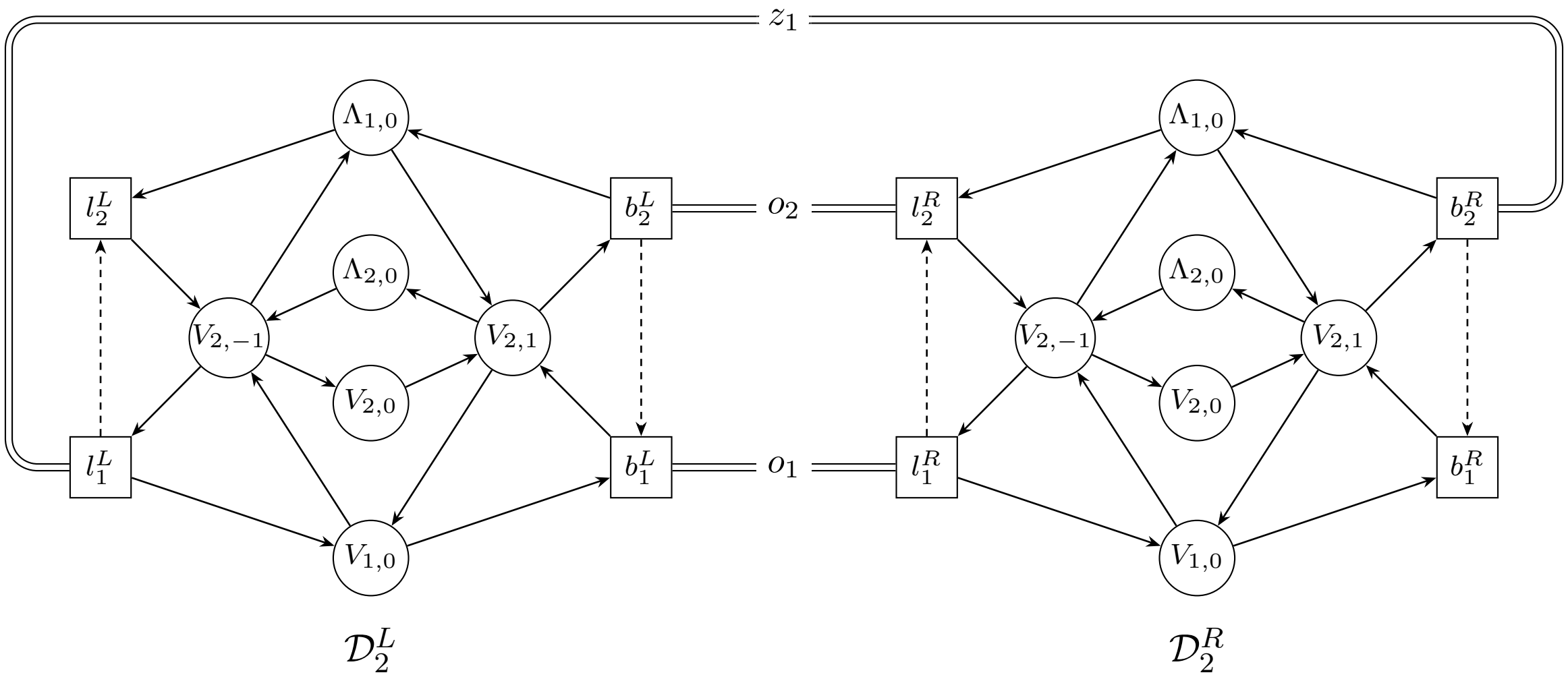
    \begin{definition}\label{def:glued}
        To obtain $\Dgl$ and $\Zgl$, replace each identified pair $\{x,y\}$ by a single vertex with vector $x+y$, retain all remaining basis vectors, and restrict $\eps$ (or $\eps\oplus\eps$) to compute signed arrow weights. Interior and identified vertices are mutable, and the remaining $2(n-|\Gamma_1|)$ boundary vertices are frozen. Whenever a frozen vertex has a half-integral pairing with a mutable vertex, double its corresponding vector.
    \end{definition}
    Thus $\Dgl$ has $|\mathcal V|-|\Gamma_1|$ vertices and $\Zgl$ has $2|\mathcal V|-n-|\Gamma_1|$ vertices. In $\Zgl$, write $o_i=b_i^L+l_i^R$ and $z_a=l_a^L+b_{\gamma(a)}^R$ for the vertices obtained by ordinary and additional identifications, respectively. The only half-arrows in $\mathcal D_n$ are $l_i\to l_{i+1}$ and $b_{i+1}\to b_i$ (\cref{app:incidence}). Their contributions between $o_i$ and $o_{i+1}$ cancel, and no arrow joins $o_i$ to $z_a$. The signed weight from $z_a$ to $z_{a'}$ is $\eps(l_a,l_{a'})+\eps(b_{\gamma(a)},b_{\gamma(a')})$, an integer since $\gamma$ preserves adjacency. The same formula holds in $\Dgl$ for the vertices $l_a+b_{\gamma(a)}$ and $l_{a'}+b_{\gamma(a')}$. Thus all arrows between mutable vertices have integral weight. For $\Gamma_1=\varnothing$ no frozen vertex requires doubling, so
    \begin{equation}\label{eq:empty-quivers}
        \mathcal D_n(\varnothing)=\mathcal D_n,\quad \mathcal Z_n(\varnothing)=\mathcal Z_n
    \end{equation}
    as labelled quivers with frozen vertices.

    Let $\mathsf C_{\mathcal D}\subseteq V$ and $\mathsf C_{\mathcal Z}\subseteq V\oplus V$ be the lattices spanned by the vertex vectors of $\Dgl$ and $\Zgl$, respectively. Denote their images in $L$ and $L\oplus L$ by $\overline{\mathsf C_{\mathcal D}}$ and $\overline{\mathsf C_{\mathcal Z}}$, respectively. Let $\nu_{\mathcal D}$ and $\nu_{\mathcal Z}$ count the doubled frozen vertices in the two quivers.
    \begin{lemma}\label{lem:direct-reduction}
        The kernel of $\mathsf C_{\mathcal D}\to L$ has basis $\sum_{i\in\str}\hat k_i$ (one per $\gamma$-string $\str$), and $L/\overline{\mathsf C_{\mathcal D}}\cong(\Z/2)^{|\Gamma_1|+\nu_{\mathcal D}}$. The kernel of $\mathsf C_{\mathcal Z}\to L\oplus L$ has basis $\sum_{i\in\str}(\hat k_i^L+\hat k_i^R)$, and $(L\oplus L)/\overline{\mathsf C_{\mathcal Z}}\cong(\Z/2)^{n+|\Gamma_1|+\nu_{\mathcal Z}}$. The restrictions of $\eps$ to $\overline{\mathsf C_{\mathcal D}}$ and of $\eps\oplus\eps$ to $\overline{\mathsf C_{\mathcal Z}}$ give the signed arrow weights of $\Dgl$ and $\Zgl$, respectively.
    \end{lemma}
    \begin{proof}
        For $x=\sum_{p\in\mathcal V}x_p[p]\in V$, define $\partial_D(x)_a=x_{l_a}-x_{b_{\gamma(a)}}$ for $a\in\Gamma_1$. For $(x,y)\in V\oplus V$, define
        \[\partial_Z(x,y)_{o_i}=x_{b_i}-y_{l_i},\quad 1\le i\le n,\quad \partial_Z(x,y)_{z_a}=x_{l_a}-y_{b_{\gamma(a)}},\quad a\in\Gamma_1.\]
        Since $\hat k_i$ has coefficient $2$ at $l_i$ and $b_i$ and zero at the other boundary vertices, the restrictions of $\partial_D$ to $R_c$ and of $\partial_Z$ to $R_c\oplus R_c$ are, respectively,
        \[(u_i)\longmapsto 2(u_a-u_{\gamma(a)})_{a\in\Gamma_1},\quad (u_i,v_i)\longmapsto 2\left((u_i-v_i)_{1\le i\le n},(u_a-v_{\gamma(a)})_{a\in\Gamma_1}\right).\]
        For a $\gamma$-string $i_1\mapsto\cdots\mapsto i_s$, these maps give, up to signs, twice the successive differences along $i_1,\dots,i_s$ and $R_{i_1},L_{i_1},\dots,R_{i_s},L_{i_s}$, respectively. The differences can be chosen freely and determine the coefficients up to a common additive constant on each string. This gives the stated kernels. Subtracting Cartan relations eliminates any even differences and preserves the parity of every boundary coefficient. Thus the only obstructions are the parities of the differences and of the coefficients at doubled frozen vertices. These parity conditions are independent since they involve disjoint sets of vertices. The forms descend by \cref{lem:cartanpair}.
    \end{proof}
    \begin{example}\label{ex:direct-sites}
        For $\Gam=\{1\mapsto 2\mapsto 3\}$, the quiver $\mathcal D_3(\Gam)$ has $14$ mutable vertices and two frozen vertices $l_3,b_1$ (\cref{fig:disk}). The two half-arrows between $z_{12}$ and $z_{23}$ cancel. The half-arrows $z_{23}\to l_3$ and $z_{12}\to b_1$ require doubling $l_3$ and $b_1$. The quiver $\mathcal Z_3(\Gam)$ has $29$ mutable vertices and two frozen vertices $l_3^L,b_1^R$.
    \end{example}

    Neither quiver in \cref{def:glued} admits a compatible pair with its given frozen vertices, because the compatibility equation following \cref{def:seed} requires the extended exchange matrix to have full column rank. By \cref{app:incidence}, however, the columns of the mutable vertices $V_{n,0}$ and $\Lambda_{n,0}$ sum to zero, and this relation persists under both the boundary identifications and the doubling of frozen vertices.

    \subsection{The shifted prefixes}\label{ssec:shifted-prefixes}
    In the formulas of Schrader and Shapiro, each summand of $\iota(E_i)$ or $\iota(F_i)$ corresponds to a prefix of a path in $\mathcal D_n$. We now describe how these prefixes change when we replace $E_i,F_i$ by $E_i^c,F_i^c$. The two orders we introduce here will also determine the order of the elementary matrices in \cref{sec:L-ops} and of the mutations in \cref{sec:mutations}.

    Multiplying $E_i,F_i$ by the Cartan monomials in $E_i^c,F_i^c$ translates every prefix of a given path by the same vector. Define the \textit{shifted prefixes}
    \begin{equation}\label{eq:dressed}
        \bfw_i^u=v_i^u+\kmap(c\T Ae_i),\quad \bfm_i^v=\ell_i^v-\kmap(cAe_i).
    \end{equation}
    By the torus multiplication rule and \cref{lem:reduced,eq:kappapair},
    \begin{equation}\label{eq:shifted-images}
        \iota(E_i^c)=\ii q^{-\frac12 e_i\T AcAe_i}\sum_{u=-i}^{i-1}X(\bfw_i^u),\quad
        \iota(F_i^c)=\ii q^{\frac12 e_i\T AcAe_i}\sum_{v=-\theta(i)}^{\theta(i)-1}X(\bfm_i^v).
    \end{equation}
    Denote the first and last shifted prefixes of each path by $\bfw_i^\first=\bfw_i^{-i}$, $\bfw_i^\last=\bfw_i^{i-1}$, $\bfm_i^\first=\bfm_i^{-\theta(i)}$, and $\bfm_i^\last=\bfm_i^{\theta(i)-1}$. The following identities pair the endpoint terms that make the matrix entries Laurent after mutation at a glued vertex (see \cref{ex:glued-cancellation}).
    \begin{lemma}\label{lem:z}
        For every arrow $a\mapsto b=\gamma(a)$, the glued boundary class $z_{ab}:=l_a+b_b\in L$ satisfies
        \begin{equation}\label{eq:promote}
            z_{ab}=\bfm_b^\first-\bfm_a^\last=\bfw_a^\first-\bfw_b^\last .
        \end{equation}
    \end{lemma}
    \begin{proof}
        By \cref{eq:K}, $\ell_a^{\theta(a)-1}=k_a'-l_a=-\kmap(e_a)-l_a$ and $v_b^{b-1}=k_b-b_b=\kmap(e_b)-b_b$, while $\ell_b^{-\theta(b)}=b_b$ and $v_a^{-a}=l_a$. Hence $\bfm_b^\first-\bfm_a^\last=z_{ab}+\kmap(e_a-cA(e_b-e_a))$ and $\bfw_a^\first-\bfw_b^\last=z_{ab}-\kmap(e_b+c\T A(e_b-e_a))$. Both Cartan terms vanish by \cref{eq:cident}.
    \end{proof}
    Let $\mm$ be the total order on $\{(i,v):1\le i\le n, -\theta(i)\le v\le\theta(i)-1\}$ obtained by concatenating
    \begin{equation}\label{eq:morder}
        \begin{aligned}
            &(i, k-n+i-2)\quad\text{for }k=1,\dots,n, i=1,\dots,n+1-k,\quad \text{all pairs with }v<0,\\
            &(i, k-i)\quad\text{for }k=1,\dots,n, i=k,k-1,\dots,1,\quad \text{all pairs with }v\ge 0,
        \end{aligned}
    \end{equation}
    which is the factor order of $\bar\R$ in \cite{SS}. Let $\mw$ be the total order on $\{(i,u):1\le i\le n, -i\le u\le i-1\}$ given by decreasing $u$, breaking ties by decreasing $i$ if $u<0$ and increasing $i$ if $u\ge 0$. Comparing adjacent indices directly from \cref{eq:morder} gives:
    \begin{lemma}\label{lem:orders}
        For $1\le i<n$, we have $(i,v)\mm(i+1,t)$ if and only if $t>v$ or $t=v\ge 0$, and $(i,u)\mw(i+1,t)$ if and only if $u>t$ or $u=t\ge 0$.
    \end{lemma}
    \begin{lemma}\label{lem:prefix}
        \begin{enumerate}[\normalfont(a)]
            \item \cite{SS} For $1\le i<n$, $\eps(v_i^u,v_{i+1}^t)$ equals $\frac12$ if $(i,u)\mw(i+1,t)$ and $-\frac12$ otherwise. Moreover, $\eps(v_i^u,v_j^t)=0$ for $|i-j|\ge 2$, and $\eps(v_i^u,v_i^t)=1$ for $u<t$. The same holds for the prefixes $\ell_i^v$, with $\mw$ replaced by the reverse of $\mm$.
            \item For $i\ne j$,
            \begin{equation}\label{eq:prefix}
                \eps(\bfm_i^v,\bfm_j^t)=-p_{ij}+a_{ij}\one{(i,v)\mm(j,t)},\quad
                \eps(\bfw_i^u,\bfw_j^t)=p_{ij}-a_{ij}\one{(i,u)\mw(j,t)}.
            \end{equation}
            Moreover, $\eps(\bfw_i^u,\bfw_i^t)=\eps(\bfm_i^u,\bfm_i^t)=1$ for $u<t$, and $\eps(\bfm_i^\first,\bfw_j^\first)=0$ for all $i,j$.
        \end{enumerate}
    \end{lemma}
    \begin{proof}
        (a) Direct summation over the arrows between consecutive $V$-paths in \cref{app:incidence} yields $\eps(v_i^u,v_{i+1}^t)=-\frac12+\one{t<u}$ for $t<0$ and $-\frac12+\one{t\le u}$ for $t\ge 0$, matching \cref{lem:orders}. Within one path only $V_{i,r}\to V_{i,r+1}$ gives a nonzero contribution. The $180^\circ$ rotation gives $\eps(\ell_i^v,\ell_{i+1}^t)=-\eps(v_{\theta(i)-1}^t,v_{\theta(i)}^v)$, and $(\theta(i)-1,t)\mw(\theta(i),v)\iff (i,v)\mm(i+1,t)$ by \cref{lem:orders}.

        (b) By \cref{eq:kappapair}, $\eps(v_i^u+\kmap(t),v_j^{u'}+\kmap(t'))=\eps(v_i^u,v_j^{u'})+\frac12(t'^{\mathsf T}Ae_i-t\T Ae_j)$. Setting $t=c\T Ae_i$ and $t'=c\T Ae_j$ adds $\frac12 e_i\T A(c\T-c)Ae_j=-(AsA)_{ij}=p_{ij}-\frac12 a_{ij}$ by \cref{lem:cartan} (which vanishes for $i=j$), turning part~(a) into the formula for $\bfw$. The $\bfm$-formula follows identically with $(AsA)_{ij}=\frac12 a_{ij}-p_{ij}$. Finally, $\bfm_i^\first=b_i-\kmap(cAe_i)$ and $\bfw_j^\first=l_j+\kmap(c\T Ae_j)$ have no arrow between $b_i$ and $l_j$, and their two Cartan corrections $-\frac12 e_j\T AcAe_i$ and $\frac12 e_i\T Ac\T Ae_j$ cancel.
    \end{proof}

    \subsection{\texorpdfstring{The seed $\Sigma_D$}{The seed Sigma D}}\label{ssec:disk-seed}
    We want the mutable subquiver of $\Sigma_D$ to be that of $\Dgl$. There is still some freedom in the choice of frozen vertices. We use it to make the exchange matrix nonsingular and to ensure that the images of $E_i^c,F_i^c$ and $Z_i^{\pm1}$ under $\iota_\Gam$ all lie in $\Tor_D$.

    List the $|I|=N^2-N$ interior vertices of $\mathcal D_n$ in a sequence $I$: first $V_{i,u}$ ($|u|<i$) in increasing order of $i$ then $u$, followed by $\Lambda_{1,0},\dots,\Lambda_{n,0}$. Form a list $\mathcal Y$ in $L_\Q$ consisting of (1) the classes of the interior vertices in $I$, (2) the glued classes $z_{ab}$ for $a\mapsto b$ in $\Gam$ (ordered by $\gamma$-strings, initial to terminal), and (3) the initial shifted prefixes $f_a:=\bfm_a^\first$ for initial elements $a$ of $\gamma$-strings (in increasing order). Put $t_D=N^2-1+n$ and $m_D=N^2-N+|\Gamma_1|$.
    \begin{lemma}\label{lem:basis}
        The list $\mathcal Y$ is a basis of $L_\Q$, and $\kmap(\Q^n)$ lies in the span $L_I$ of $I$. Let $\chi:L_\Q\to\Q$ be the unique linear form such that $\chi(v)=0$ for $v\in I$, $\chi(z_{ab})=0$ for every arrow $a\mapsto b$, and $\chi(f_a)=1$ for every initial element $a$ of a $\gamma$-string. Then $\chi(\bfw_i^u)=-1$, $\chi(\bfm_i^v)=1$, and $\chi\circ\kmap=0$.
    \end{lemma}
    \begin{proof}
        The inclusion $\kmap(\Q^n)\subseteq L_I$ is \cref{eq:K}, which also gives $l_i\equiv -b_i\pmod{L_I}$. Since $\dim L_\Q=|I|+n$, the classes of $I$ and $b_1,\dots,b_n$ form a basis. Along any $\gamma$-string $(a_0,\dots,a_k)$, the definitions $f_{a_0}=b_{a_0}-\kmap(cAe_{a_0})$ and $z_{a_j a_{j+1}}=l_{a_j}+b_{a_{j+1}}$ imply, modulo $L_I$,
        \begin{equation}\label{eq:bmodW}
            b_{a_j}\equiv f_{a_0}+\sum_{t<j}z_{a_ta_{t+1}},\quad l_{a_j}\equiv -f_{a_0}-\sum_{t<j}z_{a_ta_{t+1}} .
        \end{equation}
        Thus the transition from $(b_i)$ to types (2) and (3) is unitriangular modulo $L_I$, so $\mathcal Y$ is a basis. Since $\chi$ vanishes on $L_I$ and on all $z_{ab}$, \cref{eq:bmodW} gives $\chi(b_i)=-\chi(l_i)=1$. The assertion follows from $\bfw_i^u\equiv l_i$ and $\bfm_i^v\equiv b_i\pmod{L_I}$.
    \end{proof}
    Following the general construction of Fock and Goncharov \cite{FG1}, we extend the skew form $\eps$ on $L_\Q$ to a nondegenerate skew form by adjoining frozen vertices. Since $\dim\ker\eps=n$, at least $n$ additional vertices are necessary. We show that $n$ frozen vertices $\lambda_1,\dots,\lambda_n$ suffice while preserving the integrality of the shifted prefix exponents. In the ordered basis $(\mathcal Y,\lambda_1,\dots,\lambda_n)$, define the skew-symmetric $t_D\times t_D$ matrix $Q_D$ by
    \begin{equation}\label{eq:QD}
        Q_D(y,y')=\eps(y,y'),\quad y,y'\in\mathcal Y,\quad Q_D(\lambda_j,\lambda_{j'})=0,
    \end{equation}
    and, for $1\le j\le n$,
    \begin{equation}\label{eq:spectral}
        Q_D(\lambda_j,v)=\one{v=V_{n,0}}+\one{v=\Lambda_{j,0}}-\one{j>1, v=V_{n,j-N}},\quad v\in I,\quad Q_D(\lambda_j,z_{ab})=Q_D(\lambda_j,f_a)=0 .
    \end{equation}
    Declare the $m_D$ vertices $I\cup\{z_{ab}\}$ mutable and $\{f_a\}\cup\{\lambda_j\}$ frozen. By \cref{eq:QD} the arrows between mutable vertices are exactly those of $\Dgl$. For each $\gamma$-string $(i_1,\ldots,i_s)$, the quiver $\Dgl$ has two frozen boundary vertices $b_{i_1},l_{i_s}$. After Cartan reduction we use one basis vector $f_{i_1}$ per string as in \cref{lem:basis}. The $\lambda_j$ pair with the kernel of $\eps$ as shown below. Once we verify that $Q_D$ is nonsingular, the above defines the disk seed $\Sigma_D$ with $\Lambda_D=\Z^{t_D}$, $\Omega_D=Q_D^{-1}$, and $\Tor_D=\Tor(\Lambda_D,\Omega_D)$. Define the linear exponent map
    \begin{equation}\label{eq:D}
        D: L_\Q\to\Q^{t_D},\quad Dx=Q_D\binom{[x]_{\mathcal Y}}{0},
    \end{equation}
    where $[x]_{\mathcal Y}$ is the column of coefficients of $x$ in the ordered basis $\mathcal Y$ and $[x]_v$ denotes the coefficient of $v$. Thus $(Dx)_y=\eps(y,x)$ for $y\in\mathcal Y$, and $(Dx)_{\lambda_j}=\varsigma_j(x):=\sum_{v\in I}Q_D(\lambda_j,v)[x]_v$.
    \begin{proposition}\label{prop:integral}
        The matrix $Q_D$ is integral and nonsingular, $D$ is injective, and
        \begin{equation}\label{eq:Disometry}
            (Dx)\T\Omega_D(Dy)=-\eps(x,y),\quad x,y\in L_\Q.
        \end{equation}
        For $t\in\Q^n$, the only possibly nonzero entries of $D\kmap(t)$ are
        \begin{equation}\label{eq:cartandeg}
            (D\kmap(t))_{z_{ab}}=\tfrac12 t\T A(e_a-e_b),\quad (D\kmap(t))_{f_a}=-\tfrac12 t\T Ae_a .
        \end{equation}
        In particular, $D\kmap(t)\in\Z^{t_D}$ if and only if $At\in 2\Z^n$. Moreover, the vectors $D\bfw_i^u$, $D\bfm_i^v$, and $D\kmap(2\omega e_i)$ are integral.
    \end{proposition}
    \begin{proof}
        Only frozen vertices of $\mathcal D_n$ have half-integral pairings, and Cartan vectors pair trivially with $I$, so the $I$-rows are integral. Each $z_{ab}$ and $f_a$ is an integral combination of $\bfm$-prefixes by \cref{eq:promote}, whose pairings are integral by \cref{lem:prefix}(b). The $\lambda_j$-rows are integral by \cref{eq:spectral}.

        Assign depth $i-|u|$ to $V_{i,u}$ and depth $i$ to $\Lambda_{i,0}$. We claim that $\ker\eps\subset L_\Q$ has basis the depth-$k$ sums
        \[\varrho_k=[V_{k,0}]+[\Lambda_{k,0}]+\sum_{i>k}\left([V_{i,i-k}]+[V_{i,k-i}]\right),\quad 1\le k\le n.\]
        Direct inspection of \cref{app:incidence} shows that at every vertex, the incoming and outgoing arrow weights from depth $k$ balance, so $\eps(-,\varrho_k)=0$. Conversely, lift any $x\in\ker\eps$ to $\Q^{\mathcal V}$. Pairing with $k_j$ gives $A(x_b-x_l)=0$ by \cref{lem:cartanpair}, so subtracting $\frac12\sum_i x_{l_i}\hat k_i$ eliminates all boundary coefficients. If $x$ vanishes below depth $k$, then for $k\le i\le n$ the only depth-$k$ neighbours of $V_{i,k-1-i}$ are $V_{i,k-i}$ and $V_{i+1,k-1-i}$ (with the latter replaced by $\Lambda_{k,0}$ at $i=n$) with weights $\pm 1$, forcing equal coefficients along $V_{k,0},V_{k+1,-1},\dots,V_{n,k-n},\Lambda_{k,0}$. Pairing with $V_{i,i+1-k}$ forces the same value on the opposite side. Subtracting a multiple of $\varrho_k$ and inducting on $k$ shows that $\varrho_1,\dots,\varrho_n$ span $\ker\eps$, and they are independent because their supports in $I$ are disjoint.

        Write $Q_D=\left(\begin{smallmatrix}\mathcal E & -\mathcal F\T\\ \mathcal F & 0\end{smallmatrix}\right)$ in the ordered basis $(\mathcal Y,\lambda_1,\dots,\lambda_n)$. For $x=\sum_{k=1}^n t_k\varrho_k$, we have $(\mathcal F x)_j=t_n+t_j-t_{j-1}$ with $t_0=0$, so $\mathcal F x=0$ forces $t_j=-jt_n$ and hence $t_n=0$. Thus $\mathcal F:\ker\mathcal E\xrightarrow{\sim}\Q^n$. If $\mathcal E x=\mathcal F\T y$ and $\mathcal F x=0$, pairing the first equation with $\ker\mathcal E$ gives $y=0$, whence $x\in\ker\mathcal E\cap\ker\mathcal F=\{0\}$.

        Nonsingularity implies $D$ is injective and $(Dx)\T Q_D^{-1}Dy=-\hat x\T Q_D\hat y=-\eps(x,y)$ for $\hat x=([x]_{\mathcal Y},0)$. Since $V_{n,j-N}=\Lambda_{j,1}$ for $j\ge 2$, \cref{eq:spectral} gives $\varsigma_j(I_{V_i})=\varsigma_j(I_{\Lambda_{\theta(i)}})=\delta_{in}\delta_{j1}$. By \cref{eq:K}, $\varsigma_j\circ\kmap=0$, and then \cref{eq:kappapair} yields \cref{eq:cartandeg}. For each $\gamma$-string, the $f_a$-coordinate gives $-\tfrac12(At)_a$ at its initial vertex $a$, and the $z_{ij}$-coordinates give the successive differences of the entries of $\tfrac12 At$. Thus $D\kmap(t)$ is integral if and only if every entry of $\tfrac12 At$ is integral. This applies in particular to $t=2\omega e_i$. For the shifted prefixes, integrality at $I$, $z_{ab}$, and $f_a$ follows from \cref{lem:prefix}(b) (using $\eps(\bfm_a^\first,\bfw_j^\first)=0$ and the fact that extending a prefix adds only interior vertices). For $\varsigma=(\varsigma_j)_j$, \cref{eq:K} gives $\varsigma(l_i)+\varsigma(b_i)=-\delta_{in}e_1$. Since $\varsigma$ vanishes on $f_{a_0}$ and every $z_{ab}$, induction along any string $(a_0,a_1,\dots)$ gives $\varsigma(b_{a_0})=0$ and $\varsigma(b_{a_{j+1}})=-\varsigma(l_{a_j})=\varsigma(b_{a_j})+\delta_{a_j,n}e_1\in\Z^n$.
    \end{proof}
    Let $L_\Gam=\{x\in L_\Q:Dx\in\Z^{t_D}\text{ and }\chi(x)\in\Z\}$, which contains all $\bfw_i^u$, $\bfm_i^v$, and $\kmap(2\omega e_i)$ by \cref{lem:basis} and \cref{prop:integral}. By \cref{eq:Disometry}, the map
    \begin{equation}\label{eq:realization}
        \Tor(L_\Gam,-\eps)\to\Tor_D,\quad X(x)\longmapsto\ii^{\chi(x)}M(Dx),
    \end{equation}
    is an injective $\F$-algebra homomorphism. Since $\chi\circ\kmap=0$, $\chi$ remains integral on $L_\Gam+\kmap(\LK)$. Thus \cref{eq:realization} extends to this lattice, sending $X(\kmap(v))$ to $M(D\kmap(v))$ for $v\in\LK$. By \cref{eq:dressed}, every exponent occurring in $\iota(\Uq)$ belongs to this lattice.
    \begin{definition}\label{def:twisted-disk}
        The \textit{twisted disk embedding} $\iota_\Gam:\Uq\hookrightarrow\Tor'_D=\Tor(\Lambda_D+D\kmap(\LK),\Omega_D)$ is obtained by applying \cref{eq:realization} termwise to the image of $\iota$ in \cref{lem:reduced}.
    \end{definition}   
    \begin{lemma}\label{lem:interiordeg}
        Let $w$ be an interior vertex of $\mathcal D_n$. If $w=V_{i,d}$, then $\eps(w,v_i^u)$ equals $-1$ for $u\in\{d-1,d\}$ and $0$ otherwise. If $w$ does not lie on the $V_i$-path, then $\eps(w,v_i^u)\in\{0,1\}$. The same holds for $\ell_i^v$ relative to the $\Lambda_{\theta(i)}$-path, and for the shifted prefixes $\bfw_i^u$ and $\bfm_i^v$.
    \end{lemma}
    \begin{proof}
        If $w=V_{i,d}$, only its two path neighbours contribute, giving $-\one{u\ge d-1}+\one{u\ge d+1}$. Off the $V_i$-path, \cref{app:incidence} leaves only the neighbouring paths $V_{i\pm 1}$ and (when $i=n$) the vertices $\Lambda_{k,0}$. Direct summation of arrow weights over the prefix gives:
        \[\begin{array}{c|ccc}
            w & j<0 & j=0 & j>0\\ \hline
            V_{i+1,j}, |j|\le i & \one{u=j} & 0 & \one{u=j-1}\\
            V_{i-1,j}, |j|\le i-2 & \one{u=j-1} & \one{u\in\{-1,0\}} & \one{u=j}
        \end{array}\]
        and $\eps(\Lambda_{k,0},v_n^u)=\one{u=k-1-n}+\one{u=n-k}$ for $k<n$, while $\eps(\Lambda_{n,0},v_n^u)=\one{u\in\{-1,0\}}$. Rotation yields the statement for $\ell_i^v$, and \cref{lem:cartanpair} extends it to the shifted prefixes.
    \end{proof}
    \begin{lemma}\label{lem:walltable}
        Let $b=\gamma(a)$ and $z=z_{ab}$. The nonzero pairings of $z$ with the shifted prefixes are
        \[\begin{aligned}
            \eps(z,\bfm_b^\first)&=\eps(z,\bfm_a^\last)=\eps(z,\bfw_b^\last)=\eps(z,\bfw_a^\first)=-1,\\
            \eps(z,\bfm_{b-1}^\first)&=\eps(z,\bfm_{a-1}^\last)=\eps(z,\bfw_{b+1}^\last)=\eps(z,\bfw_{a+1}^\first)=1.
        \end{aligned}\]
        We omit terms with subscripts outside $\{1,\dots,n\}$.
    \end{lemma}
    \begin{proof}
        We check only $\bfm_i^v$, as the $\bfw$-case is identical using $z=\bfw_a^\first-\bfw_b^\last$. By \cref{eq:promote,eq:pids}, $p_{bi}=p_{ai}+a_{bi}$ for all $i$ (so $p_{ab}=-1$ and $p_{ba}=a_{ab}+1$). For $i\notin\{a,b\}$, \cref{eq:prefix} yields
        \[\eps(z,\bfm_i^v)=-a_{bi}\one{(i,v)\mm(b,-\theta(b))}-a_{ai}\one{(a,\theta(a)-1)\mm(i,v)}.\]
        By \cref{lem:orders}, when $i$ is adjacent to $b$, the first indicator equals $1$ precisely at $(b-1,-\theta(b-1))$, and when $i$ is adjacent to $a$, the second equals $1$ precisely at $(a-1,\theta(a-1)-1)$. For $i=b$, \cref{eq:prefix} gives $\eps(\bfm_b^\first,\bfm_b^v)=\one{v>-\theta(b)}$ and $\eps(\bfm_a^\last,\bfm_b^v)=1+a_{ab}\one{(a,\theta(a)-1)\mm(b,v)}$, whose $a_{ab}$-correction is nonzero only at $b=a-1$, $v=\theta(b)-1$. For $i=a$, $\eps(\bfm_a^\last,\bfm_a^v)=-\one{v<\theta(a)-1}$ and $\eps(\bfm_b^\first,\bfm_a^v)=-1-a_{ab}\one{(a,v)\mm(b,-\theta(b))}$, whose correction is nonzero only at $b=a+1$, $v=-\theta(a)$, completing the proof.
    \end{proof}

    \subsection{\texorpdfstring{The seed $\Sigma_Z$}{The seed Sigma Z}}\label{ssec:double-seed}
    We now need a seed in which we can follow the action of the twisted braiding on $U\otimes 1$ and $1\otimes U$. We construct $\Sigma_Z$ from two copies of $\Sigma_D$ and give the change of coordinates relating $\iota_\Gam^{(2)}$ to $\iota_\Gam^{\otimes 2}$. In \cref{prop:direct-return} we show that the mutable subquiver of $\musq_+(\Sigma_Z)$ coincides with that of $\Zgl$.

    Take two copies of $\Sigma_D$, labelled $L$ and $R$, and replace the frozen vertex $f_{i_1}^L$ by a mutable vertex $\mathsf s_\str$ for each $\gamma$-string $\str=(i_1,\dots,i_s)$. This gives $m_Z=2m_D+c_0=2(N^2-N)+n+|\Gamma_1|$ mutable vertices. Identify $x\in L_\Q$ with $([x]_{\mathcal Y},0)\in\Q^{t_D}$, and for each $\gamma$-string $\str=(i_1,\dots,i_s)$ write
    \[\mathsf s_\str=(\bfm_{i_1}^\first)^L+(\bfw_{i_s}^\first)^R\in\Q^{t_D}\oplus\Q^{t_D}.\]
    For the first $2m_D$ columns of the $2t_D\times 2t_D$ matrix $\Theta$, take the vectors $y^L$ and $y^R$ corresponding to the mutable vertices $y$ of $\Sigma_D$, in the order of $\mathcal Y$ in each copy. Append $(\mathsf s_\str)_\str$, $(f_{i_1}^R)_\str$, $(\lambda_j^L)_{j=1}^n$, and $(\lambda_j^R)_{j=1}^n$, ordering the $\gamma$-strings by their initial roots. Modulo the span of the first $2m_D$ columns, \cref{eq:bmodW} gives $\mathsf s_\str\equiv f_{i_1}^L-f_{i_1}^R$, so $\det\Theta=\pm 1$ even though $\Theta$ may have fractional entries. Set
    \begin{equation}\label{eq:double}
        Q_Z=\Theta\T\diag(Q_D,Q_D)\Theta,\quad \Omega_Z=Q_Z^{-1},\quad \widehat D(x,y)=\Theta\T\binom{Dx}{Dy},\quad x,y\in L_\Q.
    \end{equation}
    Declaring the $\mathsf s_\str$ mutable and all subsequent columns frozen defines $\Sigma_Z$ and $\Tor_Z=\Tor(\Lambda_Z,\Omega_Z)$ with $\Lambda_Z=\Z^{2t_D}$.

    For comparison, the following table lists the frozen vertices. Here $(i_1,\dots,i_s)$ runs over the $c_0=n-|\Gamma_1|$ strings and $1\le j\le n$. The boundary labels include the doubling in \cref{def:glued} when required.
    \[\begin{array}{ccc}
        \text{Quiver or seed} & \text{Frozen vertices} & \text{Number}\\ \midrule
        \Dgl & b_{i_1},\,l_{i_s} & 2c_0\\
        \Sigma_D & f_{i_1},\,\lambda_j & c_0+n\\
        \Zgl & b_{i_1}^R,\,l_{i_s}^L & 2c_0\\
        \Sigma_Z & f_{i_1}^R,\,\lambda_j^L,\,\lambda_j^R & c_0+2n
    \end{array}\]
    \begin{lemma}\label{lem:double}
        The matrix $Q_Z$ is integral and nonsingular, and
        \begin{equation}\label{eq:Zisometry}
            \widehat D(x,y)\T\Omega_Z\widehat D(x',y')=-\eps(x,x')-\eps(y,y'),\quad x,x',y,y'\in L_\Q.
        \end{equation}
        For every vertex $v^L$ of $\Sigma_Z$ coming from the left copy of $\Sigma_D$, we have $\widehat D(x,y)_{v^L}=(Dx)_v$. Similarly, $\widehat D(x,y)_{v^R}=(Dy)_v$ for every vertex $v^R$ coming from the right copy. The coordinate at $\mathsf s_\str$ is $\eps(\bfm_{i_1}^\first,x)+\eps(\bfw_{i_s}^\first,y)$. For every shifted prefix $x$, both $\widehat D(x,0)$ and $\widehat D(0,x)$ belong to $\Lambda_Z$.
    \end{lemma}
    \begin{proof}
        \cref{eq:Zisometry} and the formulas for the exponents follow from \cref{eq:double,eq:Disometry}. To prove that $Q_Z$ is integral, it suffices to check the pairings involving a string vertex $\mathsf s_\str$. Its pairings with the vertices $v^L$ and $v^R$ are, up to sign, entries of $D\bfm_{i_1}^\first$ or $D\bfw_{i_s}^\first$, which are integral by \cref{prop:integral}. The pairing of two string vertices is integral by \cref{lem:prefix}(b).

        Let $x$ be a shifted prefix. At the vertices $v^L$ and $v^R$, the integrality of $\widehat D(x,0)$ and $\widehat D(0,x)$ follows from \cref{prop:integral}. At a string vertex, \cref{lem:prefix}(b) gives integrality for two prefixes of the same family. For the mixed pairings, the two initial prefixes pair to zero by the same lemma. Extending either prefix adds only interior vertices, whose pairings with shifted prefixes are integral by \cref{lem:interiordeg}.
    \end{proof}
    Let $L_\Gam^{(2)}=\{(x,y)\in L_\Q^{\oplus 2}:\widehat D(x,y)\in\Z^{2t_D}, \chi(x)+\chi(y)\in\Z\}$. By \cref{eq:Zisometry},
    \begin{equation}\label{eq:jointrealization}
        X(x)\otimes X(y)\longmapsto\ii^{\chi(x)+\chi(y)}M(\widehat D(x,y)),\quad (x,y)\in L_\Gam^{(2)}
    \end{equation}
    embeds $\Tor(L_\Gam^{(2)},-\eps\oplus-\eps)$ into $\Tor_Z$.

    Write $\kmap_1v=\widehat D(\kmap(v),0)$ and $\kmap_2v=\widehat D(0,\kmap(v))$ for $v\in\Q^n$. By \cref{lem:double,eq:dressed}, every exponent pair occurring in $(\iota\otimes\iota)(\Uq\otimes\Uq)$ is the sum of an element of $L_\Gam^{(2)}$ and a pair of Cartan vectors in $\kmap(\LK)\oplus\kmap(\LK)$. The latter contribute nothing to $\chi(x)+\chi(y)$.
    \begin{definition}\label{def:twisted-double}
        Put $\Lambda'=\Lambda_Z+\kmap_1\LK+\kmap_2\LK$. The \textit{twisted double embedding} $\iota_\Gam^{(2)}:\Uq\otimes\Uq\hookrightarrow\Tor'_Z=\Tor(\Lambda',\Omega_Z)$ is obtained by applying \cref{eq:jointrealization} termwise to the image of $\iota\otimes\iota$.
    \end{definition}
    Put $\Theta_0=\Theta^{-\mathsf T}$. By \cref{eq:double}, $\Theta_0\widehat D(x,y)=(Dx,Dy)$. Thus the tensor swap $P$ acts on the image of $\iota_\Gam^{(2)}$ by $M(u)\mapsto M(\Theta_0^{-1}(u_2,u_1))$, where $(u_1,u_2)=\Theta_0u$.

    To compute the mutation sequence in \cref{sec:mutations}, we represent the mutable vertices of $\Sigma_Z$ by pairs $(x,y)\in L_\Q\oplus L_\Q$. Their pairings determine the arrows, and \cref{eq:vec-mut} describes how mutation changes the vectors. Let $w,w'\in\Q^{2t_D}$ have zero coefficients at all $\lambda_j^L,\lambda_j^R$, so the same holds for $\Theta w$ and $\Theta w'$. Define $\mathrm{pr}(w)=(x,y)\in L_\Q\oplus L_\Q$ by $\Theta w=([x]_{\mathcal Y},0,[y]_{\mathcal Y},0)$. Then
    \begin{equation}\label{eq:QZph}
        Q_Zw=\widehat D(\mathrm{pr}(w)),\quad w\T Q_Zw'=(\eps\oplus\eps)(\mathrm{pr}(w),\mathrm{pr}(w')).
    \end{equation}
    In particular, \cref{eq:jointrealization} sends $X(\bfm_{i_1}^\first)\otimes X(\bfw_{i_s}^\first)$ to the $\mathcal X$-variable $M(Q_Ze_{\mathsf s_\str})$ of the string vertex, since $\chi(\bfm_{i_1}^\first)+\chi(\bfw_{i_s}^\first)=0$.

    After $j$ mutations, the column $L_je_k$ of each mutable vertex $k$ is supported on mutable indices. Put $x_k=\mathrm{pr}(L_je_k)$. By \cref{eq:QZph,def:signed}, a mutation of positive sign at $k$ acts on these vectors by
    \begin{equation}\label{eq:vec-mut}
        (Q_j)_{kl}=(\eps\oplus\eps)(x_k,x_l),\quad x_k\longmapsto -x_k,\quad x_l\longmapsto x_l+[(Q_j)_{kl}]_+x_k,\quad l\ne k.
    \end{equation}
    The Cartan factor of the twist acts on the coproduct by $\Ad(q^{-c})$. We now express this action as a linear transformation of exponent pairs. Define $\mathrm{wt}: L_\Q\to\Q^n$ by $\eps(\kmap(v),x)=-\frac12 v\T A\operatorname{wt}(x)$ for all $v\in\Q^n$. By \cref{eq:kappapair}, $\mathrm{wt}(\bfw_i^u)=e_i$, $\mathrm{wt}(\bfm_i^v)=-e_i$, and interior vertices and $\kmap(t)$ have weight $0$. For $B\in\mathrm{Mat}_n(\Q)$, define the linear shear on $L_\Q\oplus L_\Q$ by
    \begin{equation}\label{eq:shear}
        \mathcal S_B(x,y)=\left(x-\kmap(BA\operatorname{wt}(y)), y-\kmap(B\T A\operatorname{wt}(x))\right).
    \end{equation}
    By Cartan conjugation and the torus multiplication rule, $\Ad(q^{-B})(X(x)\otimes X(y))=X(x')\otimes X(y')$ where $(x',y')=\mathcal S_B(x,y)$. One checks directly that $\mathcal S_B$ preserves $\eps\oplus\eps$ and satisfies
    \begin{equation}\label{eq:shear-rules}
        \mathcal S_B\mathcal S_{B'}=\mathcal S_{B+B'},\quad P\mathcal S_B P=\mathcal S_{B\T},
    \end{equation}
    where $P(x,y)=(y,x)$. Viewing $\kmap_1,\kmap_2$ as $2t_D\times n$ matrices, we obtain from \cref{eq:Zisometry}
    \begin{equation}\label{eq:weights-Z}
        \kmap_1\T\Omega_Z\widehat D(x,y)=\tfrac12 A\operatorname{wt}(x),\quad \kmap_2\T\Omega_Z\widehat D(x,y)=\tfrac12 A\operatorname{wt}(y).
    \end{equation}
    For $u\in\Q^{2t_D}$, define the two tensor weights $\wtL(u)=2\omega\kmap_1\T\Omega_Zu$, $\wtR(u)=2\omega\kmap_2\T\Omega_Zu$, the second-weight height $\phi(u)=\sum_i\wtR(u)_i$, and the matrix
    \begin{equation}\label{eq:Shat}
        \widehat S_B=I-2\left(\kmap_1 B\kmap_2\T+\kmap_2 B\T\kmap_1\T\right)\Omega_Z .
    \end{equation}
    For the twisted braiding we must also interchange the tensor factors. Put $\mathcal W=P\mathcal S_{\omega-2s}$ on $L_\Q\oplus L_\Q$ and let $\mathcal P$ interchange the two copies of $\Q^{t_D}$. The corresponding transformations on the exponents of the $\mathcal A$- and $\mathcal X$-variables are
    \begin{equation}\label{eq:WA}
        W_{\mathcal A}=\Theta_0^{-1}\mathcal P\Theta_0\widehat S_{\omega-2s},\quad W_{\mathcal X}=\Omega_Z W_{\mathcal A}Q_Z .
    \end{equation}
    \begin{lemma}\label{lem:Shat}
        For all $B,B'\in\mathrm{Mat}_n(\Q)$ and $x,y\in L_\Q$:
        \begin{enumerate}[\normalfont(a)]
            \item $\widehat S_B\widehat D(x,y)=\widehat D(\mathcal S_B(x,y))$ and $W_{\mathcal A}\widehat D(x,y)=\widehat D(\mathcal W(x,y))$.
            \item $\widehat S_B$ preserves $\Omega_Z$, $\wtL$, $\wtR$, and $\phi$, fixes the columns of $\kmap_1,\kmap_2$, and satisfies $\widehat S_B\widehat S_{B'}=\widehat S_{B+B'}$ and $\det\widehat S_B=1$. For every lattice $\Lambda\subseteq\Q^{2t_D}$, $\Lambda+\widehat S_B\Lambda$ is $\widehat S_B$-stable.
            \item $W_{\mathcal A}$ preserves $\Omega_Z$, $W_{\mathcal X}$ preserves $Q_Z$, and $W_{\mathcal X}^{-\mathsf T}=W_{\mathcal A}$.
        \end{enumerate}
    \end{lemma}
    \begin{proof}
        (a) Follows immediately from \cref{eq:weights-Z} and $\Theta_0\widehat D(x,y)=(Dx,Dy)$.
        (b) Set $\mathcal M_B=\kmap_1 B\kmap_2\T+\kmap_2 B\T\kmap_1\T$ and $\mathcal N_B=\mathcal M_B\Omega_Z$. Since $\kmap_a\T\Omega_Z\kmap_b=0$ ($a,b\in\{1,2\}$) by \cref{eq:Zisometry} and $\eps(\kmap(t),\kmap(t'))=0$, we have $\mathcal N_B\mathcal N_{B'}=0$ and $\mathcal M_B\Omega_Z\mathcal M_{B'}=0$. Thus $\widehat S_B\widehat S_{B'}=\widehat S_{B+B'}$, $\det\widehat S_B=1$, and $\widehat S_B\T\Omega_Z\widehat S_B=\Omega_Z$ (as $\mathcal M_B$ is symmetric and $\Omega_Z$ skew-symmetric). Since $\operatorname{im}\mathcal N_B\subseteq\operatorname{span}(\kmap_1,\kmap_2)\subseteq\ker(\kmap_a\T\Omega_Z)$, $\widehat S_B$ fixes $\kmap_1,\kmap_2$ and preserves $\wtL,\wtR,\phi$. If $u\in\Lambda$ and $\widehat S_B u=u+v$ with $v\in\operatorname{im}\mathcal N_B$, then $\widehat S_B(\widehat S_B u)=2\widehat S_B u-u$ and $\widehat S_B^{-1}u=2u-\widehat S_B u$ both lie in $\Lambda+\widehat S_B\Lambda$.
        (c) Both $\Theta_0^{-1}\mathcal P\Theta_0$ and $\widehat S_{\omega-2s}$ preserve $\Omega_Z$, so $W_{\mathcal A}\T\Omega_Z W_{\mathcal A}=\Omega_Z$. Inverting yields $W_{\mathcal X}^{-\mathsf T}=W_{\mathcal A}$ and $W_{\mathcal X}\T Q_Z W_{\mathcal X}=Q_Z$.
    \end{proof}
    Consequently, $\mathsf S_B: M(u)\mapsto M(\widehat S_B u)$ is an automorphism of $\Tor(\Lambda,\Omega_Z)$ for every lattice $\Lambda$ satisfying $\widehat S_B(\Lambda)=\Lambda$, extends to $\Tor^\phi\subseteq\mathcal K^\phi$, and agrees with $\Ad(q^{-B})$ on the image of $\iota_\Gam^{(2)}$ (since $\chi\circ\kmap=0$).

    Finally, because the generators $E_i,F_i$ of $U$ differ from $E_i^c,F_i^c$ by fractional Cartan shifts $cA,c\T A$, we introduce the finite-index lattice extensions
    \begin{equation}\label{eq:physical-lattice}
        P_\Gam=\Z^n+cA\Z^n+c\T A\Z^n,\quad
        \Ldisk=\Lambda_D+D\kmap(P_\Gam),\quad
        \Lphys=\Lambda_Z+\kmap_1 P_\Gam+\kmap_2 P_\Gam .
    \end{equation}
    By \cref{eq:dressed,prop:integral,lem:double}, $\iota_\Gam$ embeds $U$ into $\Tor(\Ldisk)=\Tor(\Ldisk,\Omega_D)$ and $\iota_\Gam^{(2)}$ embeds $U\otimes U$ into $\Tor(\Lphys)=\Tor(\Lphys,\Omega_Z)$. Write $U_L,U_R\subset\Tor(\Lphys)$ for the images of $U\otimes 1$ and $1\otimes U$. Since $P_\Gam\subseteq\LK$, we have $\Lphys\subseteq\Lambda'$.

    To compare $\iota_\Gam^{(2)}$ with $\iota_\Gam^{\otimes 2}$, let $\operatorname{pr}_1,\operatorname{pr}_2:\Q^{t_D}\oplus\Q^{t_D}\to\Q^{t_D}$ be the projections onto the first and second summands, respectively, and put $\Lambda_*=\Lambda_D+\operatorname{pr}_1(\Theta_0\Lambda')+\operatorname{pr}_2(\Theta_0\Lambda')$. This lattice contains $\Lambda_D+D\kmap(\LK)$ since $\Theta_0\kmap_1v=(D\kmap(v),0)$ and $\Theta_0\kmap_2v=(0,D\kmap(v))$. The isometry $\Theta_0$ from \cref{eq:double} induces the injective monomial homomorphism
    \begin{equation}\label{eq:common-product-cover}
        \Phi_{\Theta_0}:\Tor(\Lambda',\Omega_Z)\hookrightarrow\Tor(\Lambda_*,\Omega_D)^{\otimes 2},\quad M(u)\longmapsto M(u_1)\otimes M(u_2),
    \end{equation}
    where $(u_1,u_2)=\Theta_0u$. Since $\Theta_0\widehat D(x,y)=(Dx,Dy)$ and $\ii^{\chi(x)+\chi(y)}=\ii^{\chi(x)}\ii^{\chi(y)}$ for the exponents occurring in $(\iota\otimes\iota)(\Uq\otimes\Uq)$, \cref{eq:realization,eq:jointrealization} give
    \[\Phi_{\Theta_0}\circ\iota_\Gam^{(2)}=\iota_\Gam^{\otimes 2}\quad\text{on }\Uq\otimes\Uq.\]
    In particular, $\Phi_{\Theta_0}$ sends $U_L$ to $\iota_\Gam(U)\otimes 1$ and $U_R$ to $1\otimes\iota_\Gam(U)$.

    We now show that adjoining $\iota_\Gam(U)$ to $\Frac\Tor_D$ and $U_L,U_R$ to $\Frac\Tor_Z$ generates the full skew fields of fractions of the enlarged tori in \cref{eq:physical-lattice}.
    \begin{proposition}\label{prop:physical-lattice-alg}
        The skew field $\Frac\Tor_Z$ together with $U_L$ and $U_R$ generates $\Frac\Tor(\Lphys)$, and $\Frac\Tor_D$ together with $\iota_\Gam(U)$ generates $\Frac\Tor(\Ldisk)$.
    \end{proposition}
    \begin{proof}
        First, for any Laurent polynomial $f$ on a finite cover, $\Frac\Tor_Z$ and $f$ generate every monomial in $\supp f$: by nondegeneracy of $\Omega_Z$, choose $b\in\Lambda_Z$ such that $\Omega_Z(b,u)$ separates the finitely many $u\in\supp f$, and apply polynomial interpolation in $\Ad M(b)$ to isolate each term.

        By \cref{eq:dressed}, the exponents occurring in the images of $E_i\otimes 1$, $F_i\otimes 1$ and $K_i\otimes 1$ are $\widehat D(\bfw_i^u,0)-\kmap_1 c\T Ae_i$, $\widehat D(\bfm_i^v,0)+\kmap_1 cAe_i$ and $\kmap_1 e_i$, respectively. By \cref{lem:double}, the shifted prefixes contribute integral exponents. We can therefore extract a monomial from each image and cancel the shifted prefix monomials in $\Tor_Z$. This gives $M(-\kmap_1 c\T Ae_i)$, $M(\kmap_1 cAe_i)$ and $M(\kmap_1 e_i)$ up to scalars, hence $M(\kmap_1 v)$ for every $v\in P_\Gam$. The same argument for $1\otimes U$ recovers $M(\kmap_2 v)$. These monomials together with $\Tor_Z$ generate $\Frac\Tor(\Lphys)$ as a skew field. The same argument with $D\kmap$ in place of $\kmap_1$ and $\kmap_2$ shows that $\Frac\Tor_D$ and $\iota_\Gam(U)$ generate $\Frac\Tor(\Ldisk)$.
    \end{proof}

    \section{The Hopf algebra \texorpdfstring{$\Hq$}{H(Gamma)}}\label{sec:L-ops}
    When we constructed $\iota_\Gam$, we passed from $\Tor_D$ to a finite monomial cover $\Tor'_D$. We would now like to find the largest twisted Hopf subalgebra of $\Uq$ whose image lies in $\Frac\Tor_D$. In this section we show that $\Hq$ is a Hopf algebra under the twisted operations, prove that $\iota_\Gam(\Hq)\subseteq\Up(\Sigma_D)$, and identify its skew field of fractions with $\mathscr F_c=\Frac\Bcart$. We shall postpone the proof of maximality until \cref{sec:finite-coproduct}, where we determine which elements of $\Uq$ have finite twisted coproduct.

    \subsection{Factorization of the normalized \texorpdfstring{$L$}{L}-operators}\label{ssec:formula}
    The entries of $\iota_\Gam(L^+)$ and $\iota_\Gam(L^-)$ may involve fractional powers of the frozen variables of $\Sigma_D$. We can remove these powers from both matrices by multiplying $L^+$ and $L^-$ on the left by the same group-like element $\kappa^{-1}$. We show this by factoring $\iota_\Gam(G)$ and $\iota_\Gam(H^-)$ into elementary matrices and diagonal matrices of monomials in $\Tor_D$.

    Recall $\pi(K^v)=\diag_k(q^{\xi_k v})$ and $\xi_k-\xi_{k+1}=(Ae_k)\T$. Define $t\in\Q^n$ on each $\gamma$-string with initial element $a$ by
    \begin{equation}\label{eq:kappa}
        (At)_i=-2\xi_N\omega p e_a,\quad i\text{ in the }\gamma\text{-string starting at }a,
    \end{equation}
    and set $\kappa=K^t$. This choice of $t$ cancels the fractional frozen exponents in the diagonal factor of $\iota_\Gam(L^\pm)$, as we verify in \cref{thm:formula}. Because $At$ is constant along every $\gamma$-string, $\kappa\otimes\kappa$ commutes with $(\gamma^m\otimes\id)(\R^{-1})$ for all $m$, hence with $\JG$ and $\RG$. Define
    \[L^+=(\pi\otimes\id)(\RG),\quad L^-=(\pi\otimes\id)\left((\RG_{21})^{-1}\right),\quad G=\kappa^{-1}L^+,\quad H^-=\kappa^{-1}L^-.\]
    For $1\le k\le N$, set $a_k=-t\T-\xi_k c\T$ and $b_k=-\xi_k c$. Define the rational exponents
    \[u_k=-\tfrac12(a_k+a_{k+1})Ae_k,\quad v_k=\tfrac12(b_k+b_{k+1})Ae_k,\quad 1\le k\le n,\]
    and the vectors in $L_\Q$
    \[\mathsf g_k=\kmap\left((2s-\omega)\T\xi_k\T-t\right),\quad \mathsf g_k'=\kmap\left((2s+\omega)\T\xi_k\T-t\right),\quad 1\le k\le N.\]
    For $0\le m\le h$, define $N\times N$ matrices over $\Tor_D$ (omitting factors where $\gamma^{\pm m}$ is undefined) by
    \begin{align}
        U_m&=\prod_{(i,v)}^{\mm}\left(1+q^{u_k}M(D\bfm_i^v)\ee_{k,k+1}\right),\quad k=\gamma^m(i),\label{eq:upper}\\
        L_m&=\prod_{(j,u)}^{\mw}\left(1+q^{v_k}M(D\bfw_j^u)\ee_{k+1,k}\right),\quad j=\gamma^m(k),\label{eq:lower}
    \end{align}
    taken left to right in the indicated orders. We call $q^{u_k}M(D\bfm_i^v)$ and $q^{v_k}M(D\bfw_j^u)$ the \textit{coefficients} of the factors, and the entries immediately above or below the diagonal the \textit{simple entries} of $U_m,L_m$.
    \begin{lemma}\label{lem:brackets}
        Let $0\le m\le h$. The simple entries of $U_m,L_m$ are $(U_m)_{k,k+1}=q^{u_k}\sum_v M(D\bfm_i^v)$ (for $\gamma^m(i)=k$) and $(L_m)_{k+1,k}=q^{v_k}\sum_u M(D\bfw_j^u)$ (for $j=\gamma^m(k)$), and $0$ when $\gamma^{-m}(k)$ (respectively, $\gamma^m(k)$) is undefined. For $l>k+1$:
        \begin{enumerate}[\normalfont(a)]
            \item With $X=(U_m)_{k,k+1}$, $Y=(U_m)_{k+1,l}$, and $b=-\sum_{r=2}^{l-k}p_{i_1 i_r}$ where $\gamma^m(i_r)=k+r-1$,
            \[(U_m)_{k,l}=\frac{q^{2b}XY-YX}{q^{2b}-q^{2b-2}}.\]
            \item With $X=(L_m)_{l,l-1}$, $Y=(L_m)_{l-1,k}$, and $b=\sum_{r=2}^{l-k}p_{j_1 j_r}$ where $j_r=\gamma^m(l-r)$,
            \[(L_m)_{l,k}=\frac{YX-q^{2b}XY}{q^{2b+2}-q^{2b}}.\]
        \end{enumerate}
        These entries vanish if any $i_r$ (respectively, $j_r$) is undefined. In particular, every entry of $U_m$ or $L_m$ is a noncommutative polynomial in its simple entries.
    \end{lemma}
    \begin{proof}
        Expanding \cref{eq:upper}, $(U_m)_{k,l}$ is the sum of products $x_1x_2\cdots x_{l-k}$ of coefficients $x_r=q^{u_{k+r-1}}M(D\bfm_{i_r}^{v_r})$ whose pairs $(i_r,v_r)$ strictly increase in $\mm$. Because $\gamma^m$ preserves $A$, $i_1$ is adjacent to $i_2$ and to no other $i_r$. Putting $y=x_2\cdots x_{l-k}$, \cref{eq:Disometry,eq:prefix} give $\eps(\bfm_{i_1}^{v_1},\sum_{r\ge 2}\bfm_{i_r}^{v_r})=b-\one{(i_1,v_1)\mm(i_2,v_2)}$, so $yx_1=q^{2b-2}x_1y$ when $(i_1,v_1)\mm(i_2,v_2)$ and $yx_1=q^{2b}x_1y$ otherwise. By induction on $l-k$, $Y$ is the sum of increasing products $y$ and $XY$ is the sum of all $x_1y$, so $q^{2b}XY-YX=(q^{2b}-q^{2b-2})(U_m)_{k,l}$. The proof for $(L_m)_{l,k}$ is identical using $\eps(\bfw_{j_1}^{u_1},\sum_{r\ge 2}\bfw_{j_r}^{u_r})=b+\one{(j_1,u_1)\mw(j_2,u_2)}$.
    \end{proof}
    \begin{theorem}\label{thm:formula}
        The entries of $G$ and $H^-$ belong to $\Uq$. Writing $\Gc=\iota_\Gam(G)$ and $\Hc=\iota_\Gam(H^-)$ entrywise,
        \begin{equation}\label{eq:matrixformula}
            \begin{aligned}
                \Gc&=U_h\cdots U_1U_0\diag\left(M(D\mathsf g_1),\dots,M(D\mathsf g_N)\right) L_1L_2\cdots L_h,\\
                \Hc&=U_h\cdots U_1\diag\left(M(D\mathsf g_1'),\dots,M(D\mathsf g_N')\right) L_0L_1\cdots L_h,\quad \iota_\Gam(\kappa^{\pm N})=M(\pm D\kmap(Nt)).
            \end{aligned}
        \end{equation}
        The vectors $D\mathsf g_k$, $D\mathsf g_k'$, and $D\kmap(Nt)$ are integral, and $D\kmap(Nt)$ vanishes at all mutable indices.
    \end{theorem}
    \begin{proof}
        Set $\mathcal K(B)=(\pi\otimes\id)(q^B)=\diag_k K^{B\T\xi_k\T}$, $B_m=\hat\gamma^m\omega$, and $S_r=\sum_{m=1}^r B_m$ ($S_0=0$), and work in $\Tor(\frac1{d_0}L,-\eps)$ via $\iota$.

        By \cite{SS}, $(\id\otimes\iota)(\bar\R)=\prod_{(i,v)}^{\mm}\Psi_q(-E_i\otimes\ii X(\ell_i^v))$. Applying $\pi\circ\gamma^m$ to the first factor and truncating $\Psi_q(z)=1+z/(q-q^{-1})$ for $z^2=0$ yields
        \[U_m^0:=\left((\pi\circ\gamma^m)\otimes\id\right)(\bar\R)=\prod_{(i,v)}^{\mm}\left(1-\ii X(\ell_i^v)\ee_{k,k+1}\right),\quad k=\gamma^m(i).\]
        For $\bar\R_{21}^{-1}=\prod_\alpha^{\longleftarrow}\Psi_q(-F_\alpha\otimes E_\alpha)^{-1}$ in the normal order $\alpha_1\prec\alpha_1+\alpha_2\prec\cdots\prec\alpha_2\prec\cdots$ of \cite{SS}, we have $\pi(F_\alpha)=(q-q^{-1})\ee_{j,i}$ for $\alpha=\alpha_i+\cdots+\alpha_{j-1}$ ($i<j$), hence $(\pi\otimes\id)\Psi_q(-F_\alpha\otimes E_\alpha)^{-1}=1+\ee_{j,i}\otimes E_\alpha$. Expanding $L_0^0:=(\pi\otimes\id)(\bar\R_{21}^{-1})$, its $(j,i)$-entry ($i<j$) is the sum $\mathcal E_{[i,j)}$ of products $E_{I_r}\cdots E_{I_1}$ over partitions of $\{i,\dots,j-1\}$ into consecutive intervals $I_1<\cdots<I_r$ (reversing the normal order places larger intervals on the left). Because $E_{\alpha+\alpha_j}=(E_\alpha E_j-qE_jE_\alpha)/(q-q^{-1})$ gives $(E_\alpha E_j-q^{-1}E_jE_\alpha)/(q-q^{-1})=E_{\alpha+\alpha_j}+E_jE_\alpha$ and $E_j$ commutes with $E_{I_{r-1}}\cdots E_{I_1}$, extending the last interval or adding $\{j\}$ yields the recursion
        \begin{equation}\label{eq:Eaux}
            \mathcal E_{[i,i+1)}=E_i,\quad \mathcal E_{[i,j+1)}=\frac{\mathcal E_{[i,j)}E_j-q^{-1}E_j\mathcal E_{[i,j)}}{q-q^{-1}}.
        \end{equation}
        Applying $\gamma^m$ to \cref{eq:Eaux} gives $L_m^0:=(\pi\otimes\gamma^m)(\bar\R_{21}^{-1})$ with entries $\gamma^m(\mathcal E_{[i,j)})$.

        Using $\R^{-1}=q^\omega\bar\R^{-1}$, $(\gamma^m\otimes\id)(q^\omega)=q^{B_m}$, $c=s-\frac12(\omega-\Omega_\fl)$, and $c\T=-s-\frac12(\omega-\Omega_\fl)$, the formula in \cref{eq:ESS} gives (in increasing order of $m$)
        \[(\pi\otimes\id)(\JG)=\prod_{m=1}^h\left(\mathcal K(B_m\T)L_m^0\right)\mathcal K(c-S_h\T),\quad (\pi\otimes\id)(\JG^{21})=\prod_{m=1}^h\left(\mathcal K(B_m)(U_m^0)^{-1}\right)\mathcal K(c\T-S_h),\]
        while $(\pi\otimes\id)(\R)=U_0^0\mathcal K(-\omega)$ and $(\pi\otimes\id)(\R_{21}^{-1})=\mathcal K(\omega)L_0^0$. Substituting into $G=\kappa^{-1}(\pi\otimes\id)((\JG^{21})^{-1}\R\JG)$ and $H^-=\kappa^{-1}(\pi\otimes\id)((\JG^{21})^{-1}\R_{21}^{-1}\JG)$ and moving all diagonal matrices to the middle yields (with the left-hand products taken in decreasing order of $r$)
        \begin{align*}
            G&=\left(\prod_{r=h}^0\Ad\left(\kappa^{-1}\mathcal K(S_r-c\T)\right)(U_r^0)\right)\kappa^{-1}\mathcal K(2s-\omega)\left(\prod_{r=1}^h\Ad\left(\mathcal K(S_r\T-c)\right)(L_r^0)\right),\\
            H^-&=\left(\prod_{r=h}^1\Ad\left(\kappa^{-1}\mathcal K(S_r-c\T)\right)(U_r^0)\right)\kappa^{-1}\mathcal K(2s+\omega)\left(\prod_{r=0}^h\Ad\left(\mathcal K(S_r\T-c)\right)(L_r^0)\right),
        \end{align*}
        where we used $c-c\T\mp\omega=2s\mp\omega$. Thus $G,H^-$ have entries in $\Uq$, and the diagonal matrices map under $\iota$ to $\diag_k X(\mathsf g_k)$ and $\diag_k X(\mathsf g_k')$.

        For a segment $i=i_0,\dots,i_m=k$ of a $\gamma$-string, \cref{cor:segment} gives $S_m\T Ae_k=cA(e_k-e_i)$ and $S_m Ae_i=-c\T A(e_k-e_i)$. At position $(k,k+1)$ of $U_m^0$, conjugation by $\kappa^{-1}\mathcal K(S_m-c\T)$ multiplies $-\ii X(\ell_i^v)$ on the left by $X(\kmap(\alpha))$ and on the right by $X(-\kmap(\beta))$, where $\alpha=-t+(S_m\T-c)\xi_k\T$ and $\beta=-t+(S_m\T-c)\xi_{k+1}\T$. Since $\xi_k-\xi_{k+1}=(Ae_k)\T$, we find $\alpha-\beta=(S_m\T-c)Ae_k=-cAe_i$. By the torus multiplication rule and \cref{eq:kappapair,eq:dressed}, the result is $-\ii q^{-\frac12(\alpha+\beta)\T Ae_i}X(\bfm_i^v)$. Writing $\alpha=a_k\T+S_m\T\xi_k\T$ and $\beta=a_{k+1}\T+S_m\T\xi_{k+1}\T$,
        \[-\tfrac12(\alpha+\beta)\T Ae_i - u_k = t\T A(e_i-e_k)+\tfrac12(\xi_k+\xi_{k+1})\left(c\T A(e_i-e_k)-S_mAe_i\right)=0\]
        because $At$ is constant along strings and $S_mAe_i=c\T A(e_i-e_k)$.

        Similarly, for $k=i_0,\dots,i_m=j$, conjugation of each summand $\ii X(v_j^u)$ in the $(k+1,k)$-entry of $L_m^0$ by $\mathcal K(S_m\T-c)$ multiplies on the left by $X(\kmap(\alpha'))$ and on the right by $X(-\kmap(\beta'))$, where $\alpha'=(S_m-c\T)\xi_{k+1}\T$ and $\beta'=(S_m-c\T)\xi_k\T$. \cref{cor:segment} yields $\alpha'-\beta'=c\T Ae_j$ and $\frac12(\alpha'+\beta')\T Ae_j-v_k=\frac12(\xi_k+\xi_{k+1})(S_m\T Ae_j-cA(e_j-e_k))=0$, giving $\ii q^{v_k}X(\bfw_j^u)$. Finally, since $\chi(\bfm_i^v)=1$ and $\chi(\bfw_j^u)=-1$, \cref{eq:realization} sends $-\ii X(\bfm_i^v)\mapsto M(D\bfm_i^v)$ and $\ii X(\bfw_j^u)\mapsto M(D\bfw_j^u)$, producing \cref{eq:upper,eq:lower}.

        Diagonal conjugation preserves the elementary-matrix factorization of $U_r^0$, mapping the left products to $U_h\cdots U_0$ and $U_h\cdots U_1$. For the lower unitriangular matrix $\Ad(\mathcal K(S_r\T-c))(L_r^0)$, write $\mathcal K(S_r\T-c)=\diag(K^{\tau_1},\dots,K^{\tau_N})$. For $k<l-1$, let $X_0=\gamma^r(E_{l-1})$ and $Y_0=\gamma^r(\mathcal E_{[k,l-1)})$ of weights $\alpha,\beta$, and put $X=K^{\tau_l}X_0K^{-\tau_{l-1}}$, $Y=K^{\tau_{l-1}}Y_0K^{-\tau_k}$. The preceding conjugation formula gives $\tau_l-\tau_{l-1}=c\T A\alpha$ and $\tau_{l-1}-\tau_k=c\T A\beta$, so
        \[K^{\tau_l}X_0Y_0K^{-\tau_k}=XY,\quad K^{\tau_l}Y_0X_0K^{-\tau_k}=q^{\alpha\T A(c-c\T)A\beta}YX=q^{-1-2b}YX,\]
        where $b=\alpha\T p\beta$ (using $\alpha\T A\beta=-1$ and $A(c-c\T)A=2AsA=A-2p$). By \cref{eq:Eaux}, the $(l,k)$-entry becomes $(q^{-1-2b}YX-q^{-1}XY)/(q-q^{-1})=(YX-q^{2b}XY)/(q^{2b+2}-q^{2b})$. By \cref{lem:brackets} and induction on $l-k$, this agrees with $L_r$, proving \cref{eq:matrixformula}.

        For $b=\gamma(a)$, \cref{eq:cartandeg} gives $(D\mathsf g_k)_{z_{ab}}=-\xi_k e_a$ and $(D\mathsf g_k')_{z_{ab}}=-\xi_k e_b$, using $t\T A(e_a-e_b)=0$ and $2sA(e_a-e_b)=-(e_a+e_b)$. At an initial root $a$, using $2s-\omega=-2\omega p\omega$ and \cref{eq:kappa} gives
        \[(D\mathsf g_k)_{f_a}=\xi_k\omega p e_a+\tfrac12(At)_a=(\xi_k-\xi_N)\omega p e_a=\sum_{j=k}^n e_j\T p e_a\in\Z,\]
        and $(D\mathsf g_k')_{f_a}$ differs by $-\xi_k e_a\in\Z$. All remaining entries of $D\mathsf g_k$ and $D\mathsf g_k^{\prime}$ vanish. Finally, $D\kmap(Nt)$ is supported on the $f_a$ with entries $N\xi_N\omega p e_a\in\Z$ because $N\omega$ is integral, and $\chi$ vanishes on all Cartan vectors.
    \end{proof}

    We now show that the entries of $G$ and $H^-$, together with $\kappa^{\pm N}$, generate a Hopf subalgebra of $\Uq$ under the twisted operations. Write $X^{(1)}=(X_{ij}\otimes 1)$ and $X^{(2)}=(1\otimes X_{ij})$.
    \begin{proposition}\label{prop:matrix-coalgebra}
        For $X\in\{G,H^-\}$, we have $\Delta^\Gam(X_{ij})=\sum_{k=1}^N X_{kj}\otimes X_{ik}$ (i.e.\ $\Delta^\Gam(X)=X^{(2)}X^{(1)}$), $\epsilon(X)=I_N$, and $\kappa^{\pm N}$ are group-like. The twisted antipode $S^\Gam$ preserves $\Hq$, so $\Hq$ is a Hopf algebra.
    \end{proposition}
    \begin{proof}
        Let $\mathcal R$ be either $\RG$ or $(\RG_{21})^{-1}$. Both are universal $R$-matrices for $\Delta^\Gam$. For $L=(\pi\otimes\id)(\mathcal R)$, $(\id\otimes\Delta^\Gam)\mathcal R=\mathcal R_{13}\mathcal R_{12}$ yields $\Delta^\Gam(L_{ij})=\sum_k(1\otimes L_{ik})(L_{kj}\otimes 1)=\sum_k L_{kj}\otimes L_{ik}$, and $\epsilon(L)=I_N$. Because $\kappa\otimes\kappa$ commutes with $\JG$ and $\R$, $\kappa$ is group-like and $\pi(\kappa)\otimes\kappa$ commutes with $L$. Hence $X=\kappa^{-1}L$ satisfies the same coproduct and counit formulas, and conjugation by $\kappa$ rescales every entry by a power of $q$ since $\pi(\kappa)$ is diagonal. All comparisons with formal identities hold over $\F$ by \cref{lem:hbar-series}.

        Let $V=\F^N$ be the standard representation $\pi$. To show $S^\Gam(\Hq)\subseteq\Hq$, realize the right dual $V^\vee\simeq\bigwedge_q^{N-1}V$ (the simple module of highest weight $-\xi_N$) as a direct summand of $W_0=V^{\otimes(N-1)}$ via an untwisted split inclusion $I_0: V^\vee\to W_0$ and projection $P_0: W_0\to V^\vee$ over $\F$ \cite{Lu}. Since $\JG\Delta^\Gam(x)=\Delta(x)\JG$ and $\JG$ satisfies the cocycle identity, the iterated action of $\JG$ produces a coherent isomorphism $J_W: W\to W_0$ from the twisted tensor power $W$ to $W_0$. It is defined over $\F$ because Cartan terms act by powers of $q$ and the root series truncate on finite-dimensional weight modules. Thus $I=J_W^{-1}I_0$ and $P_*=P_0J_W$ split off a twisted submodule $(V^\vee,\pi')$ of $W$. Transporting the evaluation and coevaluation by $\JG$ preserves the duality axioms, giving a perfect $\F$-pairing. Over $\C((\hbar))$, where $S^\Gam$ is defined, this pairing identifies $\pi'$ with $\pi^\vee(x)=\pi((S^\Gam)^{-1}x)\T$ via a change-of-basis matrix in $\GL_N(\F)$.

        Write $\rho_W$ for the twisted action on $W=V^{\otimes(N-1)}$ and $L_{(a)}$ for $L$ acting in the $a$-th tensor factor of $W$. Iterating $(\Delta^\Gam\otimes\id)(\mathcal R)=\mathcal R_{13}\mathcal R_{23}$ yields $(\rho_W\otimes\id)(\mathcal R)=L_{(1)}L_{(2)}\cdots L_{(N-1)}$. Composing with $I$ and $P_*$ expresses every entry of $(\pi^\vee\otimes\id)(\mathcal R)$ as an $\F$-linear combination of products of $N-1$ entries of $L$. Since $(S^\Gam\otimes S^\Gam)\mathcal R=\mathcal R$ implies $(S^\Gam(L_{ij}))=((\pi^\vee\otimes\id)(\mathcal R))\T$, the same holds for every $S^\Gam(L_{ij})$. Finally, since $S^\Gam$ is an anti-homomorphism, substituting $L_{kl}=\kappa X_{kl}$ into $S^\Gam(X_{ij})=S^\Gam(L_{ij})\kappa$ and commuting all $N$ copies of $\kappa$ to the right produces terms ending in $\kappa^N$, so $S^\Gam(X_{ij})\in\Hq$. Clearly $S^\Gam(\kappa^{\pm N})=\kappa^{\mp N}$.
    \end{proof}
    Over $\F$, the entries of $G$ and $H^-$ generate a proper subalgebra of $\Uq$ (see \cref{prop:field,prop:cartan-grading}). In the formal setting, after subtracting $I_N$ and dividing by $\hbar$, their entries recover the full $\hbar$-adic quantum group.
    \begin{proposition}\label{prop:matrix-formal}
        Setting $q=\exp(\hbar/2)$ and viewing $G,H^-$ over $U_\hbar=U_\hbar(\sll_N)$, the closed $\C[[\hbar]]$-subalgebra $\mathcal A_\hbar\subseteq U_\hbar$ generated by the entries of $(G-I_N)/\hbar$ and $(H^{-}-I_N)/\hbar$ equals $U_\hbar$.
    \end{proposition}
    \begin{proof}
        Since $\JG,\R,\kappa\equiv 1\pmod\hbar$, both $G,H^-$ reduce to $I_N\pmod\hbar$. Thus $G^{-1}\in\mathrm{Mat}_N(\mathcal A_\hbar)$ by the geometric series. Hence $(G^{-1}H^{-}-I_N)/\hbar=G^{-1}((H^{-}-I_N)/\hbar-(G-I_N)/\hbar)$ has entries in $\mathcal A_\hbar$. Writing $\RG=1+\hbar r+O(\hbar^2)$, the normalization cancels in $G^{-1}H^-=(L^+)^{-1}L^-=I_N-\hbar(\pi\otimes\id)(r+r_{21})+O(\hbar^2)$. Twisting preserves the symmetric Casimir tensor $r+r_{21}$, whose contractions against matrix coefficients of the faithful representation $\pi$ span $\sll_N$. Thus $\mathcal A_\hbar$ surjects onto $U(\sll_N)$ modulo $\hbar$; since $\mathcal A_\hbar$ is $\hbar$-adically closed, it follows that $\mathcal A_\hbar=U_\hbar$.
    \end{proof}

    \subsection{The embedding of \texorpdfstring{$\Hq$}{H(Gamma)} into \texorpdfstring{$\Up(\Sigma_D)$}{Uq(Sigma D)}}\label{ssec:matrix-walls}
    In the previous subsection, we showed that $\iota_\Gam(\Hq)$ is Laurent in the initial seed $\Sigma_D$. To prove that it remains Laurent in every chart, we need only check the seeds obtained from $\Sigma_D$ by a single mutation (see \cref{eq:upperbound}). The main difficulty arises when we mutate at a vertex obtained by identifying $l_a$ with $b_{\gamma(a)}$ for $a\in\Gamma_1$.

    At any mutable vertex $y$ of $\Sigma_D$, the $y$-degree of $M(Dx)$ is $(Dx)_y=\eps(y,x)$. By \cref{lem:adjacent-laurent}, both $M(u)$ ($u_y\ge 0$) and $\lambda(M(u)+M(u\pm Q_De_y))$ ($u_y=-1$, $\lambda\in\F$) remain Laurent after mutation at $y$.
    \begin{example}\label{ex:glued-cancellation}
        Consider the exceptional triple $\Gam=\{1\mapsto 3\}$ in type $A_3$ and the glued vertex $z=z_{13}$. Since $D\mathsf g_4=0$ by the proof of \cref{thm:formula}, \cref{eq:matrixformula} gives
        \[\Gc_{34}=q^{u_3}\left(\sum_{v=-3}^2 M(D\bfm_1^v)+\sum_{v=-1}^0 M(D\bfm_3^v)\right).\]
        By \cref{lem:walltable}, each sum has a single term of $z$-degree $-1$, with exponents $D\bfm_1^2$ and $D\bfm_3^{-1}$, respectively. Neither sum is Laurent after mutation at $z$. The two terms have the same coefficient in $\Gc_{34}$, and \cref{eq:promote} gives $D\bfm_3^{-1}-D\bfm_1^2=Dz=Q_De_z$. Thus $\Gc_{34}$ is Laurent after mutation at $z$.
    \end{example}
    \begin{proposition}\label{prop:matrix-disk}
        The homomorphism $\iota_\Gam$ maps $\Hq$ injectively into $\Up(\Sigma_D)$.
    \end{proposition}
    \begin{proof}
        By \cref{thm:formula}, $\iota_\Gam(\Hq)\subseteq\Tor_D$. Since $\iota_\Gam$ is injective, \cref{eq:upperbound} reduces the proof to testing $\mu_y^*(\Tor_{\mu_y\Sigma_D})$ at each mutable vertex $y$ on the generators $G_{ij},H^-_{ij},\kappa^{\pm N}$. The element $\iota_\Gam(\kappa^{\pm N})$ has degree $0$ at every mutable vertex, while the entries $M(D\mathsf g_k)$ and $M(D\mathsf g_k')$ of the two middle diagonal factors in \cref{eq:matrixformula} have degree $0$ at interior vertices and degrees $-\xi_ke_a$ (for $\Gc$) and $-\xi_ke_b$ (for $\Hc$) at $z_{ab}$ by the proof of \cref{thm:formula}.

        At any $w\in I$, \cref{lem:interiordeg} shows that every simple entry of $U_m,L_m$ either has nonnegative $w$-degrees or contains two degree $-1$ terms coming from consecutive prefixes with equal scalar coefficients whose exponents differ by $Dw=Q_De_w$. Thus every simple entry is Laurent after mutation at $w$, and \cref{lem:brackets} and \cref{eq:matrixformula} extend this to all entries of $\Gc$ and $\Hc$.

        Fix $z=z_{ab}$ ($b=\gamma(a)$). By \cref{lem:walltable}, the only degree $-1$ elementary factors in $U_m$ are those of $\bfm_b^\first$ and $\bfm_a^\last$, and in $L_m$ those of $\bfw_b^\last$ and $\bfw_a^\first$ (when $\gamma^{\pm m}$ is defined). By \cref{lem:orders}, $\bfm_b^\first$ precedes $\bfm_a^\last$ in $\mm$ and $\bfw_b^\last$ precedes $\bfw_a^\first$ in $\mw$, so moving them to opposite ends never makes them cross each other. Within each $U_m$, move the $\bfm_b^\first$-factor to the left end and the $\bfm_a^\last$-factor to the right end. Within each $L_m$, move $\bfw_b^\last$ to the left end and $\bfw_a^\first$ to the right end. Let $X=x\ee_{kl}$ and $Y=y'\ee_{k'l'}$ be either both strictly upper triangular or both strictly lower triangular. Then $X^2=0$ and $XYX=0$, so
        \[(1\mp X)(1+Y)(1\pm X)=1+Y\pm\left(y'x\ee_{k'l}\delta_{l'k}-xy'\ee_{kl'}\delta_{lk'}\right).\]
        A correction appears only when $Y$ sits at an adjacent matrix position crossed during the move. Since $\gamma^m$ preserves adjacency, \cref{lem:orders} leaves at most one crossed neighbour in each case: $(b-1,-\theta(b-1))$ for $\bfm_b^\first$ and $(a-1,\theta(a-1)-1)$ for $\bfm_a^\last$ in $U_m$, and $(b+1,b)$ for $\bfw_b^\last$ and $(a+1,-a-1)$ for $\bfw_a^\first$ in $L_m$. By \cref{lem:walltable}, every such neighbour has $z$-degree $+1$, so all correction terms have $z$-degree $0$.

        We now pair the factors at the ends of consecutive matrices. In $U_h\cdots U_0$, the right-end factor $\bfm_a^\last$ of $U_m$ meets the left-end factor $\bfm_b^\first$ of $U_{m-1}$ ($m\ge 1$). They are present together (since $\gamma^m(a)=\gamma^{m-1}(b)=k$) and multiply to $1+q^{u_k}(M(D\bfm_a^\last)+M(D\bfm_b^\first))\ee_{k,k+1}$, whose two exponents differ by $Dz=Q_De_z$ by \cref{eq:promote}. Likewise, the right-end $\bfw_a^\first$ of $L_m$ pairs with the left-end $\bfw_b^\last$ of $L_{m+1}$. At the left end of $U_h$, the $\bfm_b^\first$-factor is absent, since $b\in\Dom\gamma^h$ would imply $a\in\Dom\gamma^{h+1}$. At the right end of $L_h$, the $\bfw_a^\first$-factor is absent, since $a\in\operatorname{im}\gamma^h$ would imply $\gamma^{-h}(a)\in\Dom\gamma^{h+1}$. In either case this would contradict the maximality of $h$.

        Finally, at the middle of $\Gc$, the unpaired factors of $U_0$ and $L_1$ have coefficients $x=q^{u_a}M(D\bfm_a^\last)$ and $y=q^{v_a}M(D\bfw_b^\last)$. Setting $d_j=M(D\mathsf g_j)$ and $\mathcal D=\diag(d_j)$, the principal submatrix on indices $a,a+1$ of $(1+x\ee_{a,a+1})\mathcal D(1+y\ee_{a+1,a})$ is $\left(\begin{smallmatrix}d_a+xd_{a+1}y & xd_{a+1}\\ d_{a+1}y & d_{a+1}\end{smallmatrix}\right)$. Only the $(a,a)$-entry can have negative $z$-degree (since $\deg_z d_a=-1$ and $\deg_z d_{a+1}=+1$, so $xd_{a+1}$ and $d_{a+1}y$ have degree $0$). Using \cref{eq:dressed}, $\ell_a^{\theta(a)-1}=-\kmap(e_a)-l_a$, $v_b^{b-1}=\kmap(e_b)-b_b$, $\mathsf g_{a+1}-\mathsf g_a=\kmap(2sAe_a+e_a)$, and \cref{eq:cident}, we compute
        \[\bfm_a^\last+\mathsf g_{a+1}+\bfw_b^\last=\mathsf g_a-z,\]
        and by \cref{eq:kappapair} (noting $\eps(\ell_a^{\theta(a)-1},v_b^{b-1})=0$, $t\T A(e_a-e_b)=0$, $2sA(e_b-e_a)=e_a+e_b$, and $e_a\T AsAe_a=0$),
        \[\eps(\bfm_a^\last,\mathsf g_{a+1})+\eps(\bfm_a^\last+\mathsf g_{a+1},\bfw_b^\last)=t\T Ae_a-(\xi_a+\xi_{a+1})sAe_a=u_a+v_a .\]
        The Weyl phase from \cref{eq:Disometry} therefore cancels $q^{u_a+v_a}$, leaving $d_a+xd_{a+1}y=M(D\mathsf g_a)+M(D\mathsf g_a-Q_De_z)$, which remains Laurent after mutation at $z$ by \cref{lem:adjacent-laurent}. For $\Hc$, the same computation at $U_1,\diag(M(D\mathsf g_j')),L_0$ with index $b$ in place of $a$ gives $M(D\mathsf g_b')+M(D\mathsf g_b'-Q_De_z)$. Thus $\Gc$ and $\Hc$ are Laurent after mutation at $z$.
    \end{proof}

    \subsection{The skew field of fractions of \texorpdfstring{$\Hq$}{H(Gamma)}}\label{ssec:matrix-field}
    We now characterize the elements $x\in\Uq$ for which $\iota_\Gam(x)\in\Frac\Tor_D$, showing that they are precisely the elements of $\Bcart$. First, we use Gaussian elimination to recover the generators of $\Bcart$ from the entries of $G$ and $H^-$, proving that $\Hq$ and $\Bcart$ have the same skew field of fractions.

    \begin{lemma}\label{lem:torus-ore}
        Every finitely generated subalgebra of a finite-rank quantum torus is a left and right Ore domain.
    \end{lemma}
    \begin{proof}
        Let $A$ be such a subalgebra and take $0\ne a,b\in A$. Choose a finite-dimensional generating subspace $V$ containing $1,a,b$. In lattice coordinates the supports of a basis of $V$ lie in $[-R,R]^r$ for some integer $R$, where $r$ is the rank of the torus. Thus $\dim V^m\le(2mR+1)^r$, so $\dim V^{m+1}<2\dim V^m$ for some $m$. Since $A$ is a domain, $aV^m$ and $bV^m$ both have dimension $\dim V^m$ and hence intersect nontrivially in $V^{m+1}$. The same argument for $V^ma$ and $V^mb$ gives a common left multiple.
    \end{proof}
    \begin{proposition}\label{prop:field}
        One has $\Frac\Hq=\mathscr F_c=\Frac\Bcart$.
    \end{proposition}
    \begin{proof}
        By \cref{eq:shifted-images} and \cref{lem:brackets}, every entry of $U_m,L_m$ lies in $\iota_\Gam(\Bcart)$. For each diagonal exponent $g=(2s\mp\omega)\T\xi_k\T-t$, $\iota_\Gam(K^g)=M(D\kmap(g))\in\Tor_D$ by \cref{thm:formula}. Hence $\frac12 Ag\in\Z^n$ by \cref{prop:integral}, so $K^g=\prod_i Z_i^{(Ag)_i/2}\in\Bcart$. The same holds for $\kappa^{\pm N}$, proving $\Hq\subseteq\Bcart$.

        Conversely, put $\mathscr F'=\Frac\Hq$. Over a skew field, factoring a matrix into upper unitriangular, invertible diagonal, and lower unitriangular factors is unique and recovered by Gaussian elimination starting from the $(N,N)$-corner using only entries and inverses of nonzero pivots. By \cref{thm:formula}, all six factors
        \[\begin{aligned}
            \mathsf U_G&=U_h\cdots U_0, & \mathsf D_G&=\diag(M(D\mathsf g_k)), & \mathsf L_G&=L_1\cdots L_h,\\
            \mathsf U_H&=U_h\cdots U_1, & \mathsf D_H&=\diag(M(D\mathsf g_k')), & \mathsf L_H&=L_0\cdots L_h
        \end{aligned}\]
        therefore have entries in $\iota_\Gam(\mathscr F')$. Consequently $U_0=\mathsf U_H^{-1}\mathsf U_G$, $L_0=\mathsf L_H\mathsf L_G^{-1}$, and (since $\sum_{j\le i}\xi_j=e_i\T$) $\prod_{j=1}^i(\mathsf D_H)_{jj}(\mathsf D_G)_{jj}^{-1}=M(D\kmap(2\omega e_i))=\iota_\Gam(Z_i)$ all have entries in $\iota_\Gam(\mathscr F')$. Reading the simple entries of $U_0$ and $L_0$ recovers all $F_i^c,E_i^c$ up to nonzero scalars, so $\mathscr F_c\subseteq\mathscr F'$.
    \end{proof}
    \begin{proposition}\label{prop:cartan-grading}
        For $\LK=d_0^{-1}\Z^n$ and $\Lzero=2\omega\Z^n$ we have
        \begin{equation}\label{eq:grading}
            \Uq=\bigoplus_{[v]\in\LK/\Lzero} K^v\Bcart,\quad
            \Uq\cap\mathscr F_c=\Bcart=\{x\in\Uq\mid \iota_\Gam(x)\in\Frac\Tor_D\}.
        \end{equation}
        The summand $K^v\Bcart$ depends only on $[v]$ since $K^u$ is a unit of $\Bcart$ for $u\in\Lzero$. For $v\in\LK$, $K^v\in\mathscr F_c$ if and only if $Av\in 2\Z^n$. In particular, $K_i^2\in\mathscr F_c$ while $K_i\notin\mathscr F_c$.
    \end{proposition}
    \begin{proof}
        By \cref{eq:shifted-images,prop:integral}, $\iota_\Gam(\Bcart)\subseteq\Tor_D$ and $D\kmap(v)\in\Z^{t_D}\iff Av\in 2\Z^n\iff v\in\Lzero$. Because Cartan powers normalize $\Bcart$ and $K^{2\omega u}=\prod_i Z_i^{u_i}\in\Bcart$, moving Cartan powers left gives $\Uq=\sum_{[v]\in\LK/\Lzero}K^v\Bcart$. On a common finite cover of $\Tor_D$, distinct cosets of $\Lzero$ map to distinct cosets of $\Lambda_D$, proving directness. If $\iota_\Gam(x)=ab^{-1}$ with $a,b\in\Tor_D$, $b\ne 0$, right multiplication by $b$ preserves these cosets without annihilating any nonzero component, forcing $x\in\Bcart$. Since $\iota_\Gam(\mathscr F_c)\subseteq\Frac\Tor_D$, both equalities in \cref{eq:grading} follow. Since $n\ge 2$, every column $Ae_i$ contains $-1$, so $K_i\notin\mathscr F_c$.
    \end{proof}

    Having characterized the elements of $\Uq$ with rational disk image, we will show by a rigidity argument that the $\Bcart$-component of \cref{eq:grading} satisfies $\Ufin\cap\Bcart=\Hq$ (\cref{lem:rigidity,prop:finite-part}). To treat the remaining components, we use the mutation sequence $\musq_+$ of the next section, which realizes the non-Cartan part of $\JG^{-1}$ and thereby makes $\Delta^\Gam(b)$ rational in the coordinates of $\Sigma_Z$ for every $b\in\Bcart$ (\cref{prop:twist,prop:finite-part}). Thus for any nonzero $K^v b\in\Ufin$,
    \[\Delta^\Gam(K^v)=\Delta^\Gam(K^v b)\Delta^\Gam(b)^{-1}\]
    is rational on a finite monomial cover of $\Sigma_Z$, and the argument of \cref{sec:obstruction} then forces $(Av)_i-(Av)_{\gamma(i)}\in 2\Z$ for each $i\in\Gamma_1$, determining the cosets that occur in $\Ufin$.

    \section{\texorpdfstring{The mutation sequence $\musq_\Gam$}{The mutation sequence mu(Gamma)}}\label{sec:mutations}
    The three parts of the mutation sequence reflect the factorization of the twisted braiding: in the $\hbar$-adic completion, $\RG=(\JG^{21})^{-1}\R\JG$ yields
    \[\beta=\Ad(\JG^{-1})\circ\beta_{\mathrm{std}}\circ\Ad(\JG),\quad \beta_{\mathrm{std}}=P\circ\Ad(\R).\]
    The initial sequence $\musq_+$ produces the quantum dilogarithms of $\JG^{-1}q^c$, the middle sequence $\musq_0$ generalizes the half Dehn twist of \cite{SS} for $\beta_{\mathrm{std}}$, and reversing $\musq_+$ after relabelling the mutable vertices supplies the inverse factors. We use the resulting factorization of $\musq_\Gam^*$ in \cref{ssec:seams} to prove that $\iota_\Gam^{(2)}\Delta^\Gam(\Hq)\subseteq\Up(\Sigma_Z)$.

    \subsection{\texorpdfstring{The sequence $\musq_+\musq_0$}{The sequence mu+ mu0}}\label{ssec:rows}
    For each $\gamma$-string we arrange the shifted prefixes in a row. A mutation interchanges two adjacent symbols in the row, and the difference of their attached vectors determines the argument of the quantum dilogarithm. In this way we describe the sequences $\musq_+$ and $\musq_0$.

    For each $\gamma$-string $\str=(i_1,\dots,i_s)$, form the row $\mathfrak L_\str$ of symbols
    \[\mathbf m_{i_s}\cdots\mathbf m_{i_1} \mathbf w_{i_s}\cdots\mathbf w_{i_1},\]
    where the block $\mathbf m_i$ consists of $(\mathbf m;i,v)$ for $v=\theta(i)-1,\theta(i)-2,\dots,-\theta(i)$, and $\mathbf w_j$ consists of $(\mathbf w;j,u)$ for $u=-j,\dots,j-1$, in that order. Attach to each symbol a vector in $L_\Q\oplus L_\Q$:
    \[\mathrm{val}(\mathbf m;i,v)=-(\bfm_i^v)^L,\quad \mathrm{val}(\mathbf w;j,u)=(\bfw_j^u)^R .\]
    Initially place mutable vertices in the gaps of every row $\mathfrak L_\str$ as follows:
    \[\begin{array}{ll@{\quad}ll}
        \text{adjacent symbols / blocks} & \text{vertex} & \text{adjacent blocks} & \text{vertex}\\ \midrule
        (\mathbf m;i,v), (\mathbf m;i,v-1) & \Lambda_{\theta(i),v}^L & \mathbf m_{\gamma(a)}, \mathbf m_a & z_{a\gamma(a)}^L \\
        (\mathbf w;j,u-1), (\mathbf w;j,u) & V_{j,u}^R & \mathbf w_{\gamma(a)}, \mathbf w_a & z_{a\gamma(a)}^R \\
        & & \mathbf m_{i_1}, \mathbf w_{i_s} & \mathsf s_\str
    \end{array}\]
    Under the dual labelling of \cref{def:prefixes}, every mutable vertex of $\Sigma_Z$ appears once except $V_{k,0}^L$ and $\Lambda_{k,0}^R$ ($1\le k\le n$). By \cref{eq:promote}, the initial vector $\mathrm{pr}(e_k)$ of every gap vertex equals the value of the symbol to its right minus that of the symbol to its left.

    Define a positive-sign mutation sequence as follows. Iterate $m=h,h-1,\dots,0$ in decreasing order. For fixed $m$, run through $(i,v)$ in the order $\mm$, skipping pairs where $j=\gamma^m(i)$ is undefined. For each such $(i,v)$, run through $u=-j,\dots,j-1$, mutating with sign $+1$ at the gap between $(\mathbf m;i,v)$ and $(\mathbf w;j,u)$ and interchanging these two symbols. The steps with $m>0$ form $\musq_+$, and those with $m=0$ form $\musq_0$.
    \begin{lemma}\label{lem:adjacent}
        For a $\gamma$-string $\str=(i_1,\dots,i_s)$ (writing $\mathbf m_r=\mathbf m_{i_r},\mathbf w_r=\mathbf w_{i_r}$), immediately before index $m\le s-1$ the row $\mathfrak L_\str$ has block order (each block preserving its internal order)
        \[\mathbf m_s\cdots\mathbf m_{s-m+1} \big[\mathbf m_{s-m}\mathbf w_s\big]\big[\mathbf m_{s-m-1}\mathbf w_{s-1}\big]\cdots\big[\mathbf m_1\mathbf w_{m+1}\big] \mathbf w_m\cdots\mathbf w_1,\]
        and the index-$m$ steps interchange the two blocks of each bracketed pair (no step with $m\ge s$ affects $\str$). In particular, $(\mathbf m;i,v)$ immediately precedes $(\mathbf w;j,u)$ at every step.
    \end{lemma}
    \begin{proof}
        Induct downwards from $m=s-1$ (the initial row). At level $m$, the active pairs are precisely $(\mathbf m_r,\mathbf w_{r+m})$ since $\gamma^m(i_r)=i_{r+m}$. For fixed $i$, $\mm$ runs through $v$ in increasing order, so the rightmost remaining symbol of $\mathbf m_r$ crosses all of $\mathbf w_{r+m}$ left to right, swapping the two blocks while preserving their internal orders. Because the bracketed intervals are disjoint, interleaving their steps does not disturb adjacency.
    \end{proof}
    Counting $4\theta(i)\gamma^m(i)$ steps per pair $(i,\gamma^m(i))$, we get $|\musq_0|=4\sum_{i=1}^n i(N-i)=4\binom{N+1}{3}$ and
    \begin{equation}\label{eq:length}
        |\musq_+|=4\sum_{m=1}^h\sum_{i\in\Gamma_1^{(m)}}(N-i)\gamma^m(i).
    \end{equation}

    For $1\mapsto 2$ in type $A_2$, $\musq_+$ moves the four symbols of $\mathbf m_1$ past the four symbols of $\mathbf w_2$ in $16$ mutations. The resulting row is $\mathbf m_2\mathbf w_2\mathbf m_1\mathbf w_1$. Then $\musq_0$ interchanges $\mathbf m_i$ and $\mathbf w_i$ for $i=1,2$, taking $8$ mutations for each pair.

    \begin{lemma}\label{lem:gaps}
        After the first $t$ mutations of $\musq_+\musq_0$, the vector $\mathrm{pr}(L_te_k)$ of each gap vertex $k$ equals the right symbol's value minus the left symbol's value, while the vectors at $V_{k,0}^L$ and $\Lambda_{k,0}^R$ remain unchanged. In particular, by \cref{eq:QZph,lem:sequence}, the step swapping $(\mathbf m;i,v)$ and $(\mathbf w;j,u)$ has quantum dilogarithm argument $M(\widehat D(\bfm_i^v,\bfw_j^u))$.
    \end{lemma}
    \begin{proof}
        Induct on the steps. Let $k$ be the active gap between positions $p,p+1$, with difference vector $x=\mathrm{val}(\sigma_{p+1})-\mathrm{val}(\sigma_p)=(\bfm_i^v,\bfw_j^u)$. Define the height function $H(\sigma)=(\eps\oplus\eps)(x,\mathrm{val}(\sigma))$ on all symbols $\sigma$. By \cref{eq:QZph}, the current exchange entry between $k$ and any gap $l$ between $\sigma_r,\sigma_{r+1}$ is the slope $\eps_{kl}=H(\sigma_{r+1})-H(\sigma_r)$. Swapping $\sigma_p,\sigma_{p+1}$ negates $x$ and adds $x$ to the two neighbouring gaps, leaving all other gaps unchanged. By the positive-sign vector rule in \cref{eq:vec-mut}, it suffices to prove $\eps_{kl}=1$ at the existing neighbouring gaps of $k$ and $\eps_{kl}\le 0$ at all other mutable vertices $l\ne k$.

        For $V_{k',0}^L$ and $\Lambda_{k',0}^R$, the pairings are $-\eps(V_{k',0},\bfm_i^v)\le 0$ and $-\eps(\Lambda_{k',0},\bfw_j^u)\le 0$ by \cref{lem:interiordeg}. On all row symbols, \cref{eq:prefix} gives (for $i'\ne i$, $j'\ne j$)
        \begin{equation}\label{eq:Hvalues}
            H(\mathbf m;i',v')=p_{ii'}-a_{ii'}\one{(i,v)\mm(i',v')},\quad
            H(\mathbf w;j',u')=p_{jj'}-a_{jj'}\one{(j,u)\mw(j',u')},
        \end{equation}
        and for the active roots $H(\mathbf m;i,v')=\one{v'<v}-\one{v'>v}$, $H(\mathbf w;j,u')=\one{u'>u}-\one{u'<u}$. By \cref{lem:orders} and $a_{xy}\le 0$ ($x\ne y$), $H$ is nonincreasing along every block $\mathbf m_b$ ($b\ne i$) and $\mathbf w_t$ ($t\ne j$), bounded by
        \begin{equation}\label{eq:Hblocks}
            p_{ib}\le H\le p_{ib}-a_{ib}\text{ on }\mathbf m_b,\quad
            p_{jt}\le H\le p_{jt}-a_{jt}\text{ on }\mathbf w_t .
        \end{equation}

        Partition each row at level $m$ as in \cref{lem:adjacent}, taking each bracketed pair $[\mathbf m_b\mathbf w_t]$ ($t=\gamma^m(b)$) and each unpaired block as an interval. In the active interval, the symbol order is
        \[\mathbf m_i^{v'>v}\quad \mathbf w_j^{u'<u}\quad (\mathbf m;i,v)\quad (\mathbf w;j,u)\quad \mathbf w_j^{u'>u}\quad \mathbf m_i^{v'<v},\]
        whose $H$-values are a string of $-1$'s, two $0$'s, and a string of $+1$'s, giving slope $+1$ at the two neighbours of $k$ and $0$ everywhere else inside the interval. In any other bracketed pair $[\mathbf m_b\mathbf w_t]$, since level-$m$ steps proceed in $\mm$-order, the symbols of $\mathbf m_b$ still to the left of $\mathbf w_t$ satisfy $(i,v)\mm(b,v')$ and have $H=p_{ib}-a_{ib}$, while those already to the right of $\mathbf w_t$ have $H=p_{ib}$. Since $p_{jt}=p_{ib}$ and $a_{jt}=a_{ib}$ by \cref{eq:pids}, \cref{eq:Hblocks} makes $H$ nonincreasing across the entire interval.

        Write $L(P),U(P)$ for the bounds in \cref{eq:Hblocks} on an inactive interval $P$. For consecutive inactive intervals $P,P'$, $H(\operatorname{first}P')-H(\operatorname{last}P)\le U(P')-L(P)$. Using \cref{eq:pids} across the five adjacency patterns permitted by \cref{lem:adjacent}:
        \[\begin{array}{lll}
            P & P' & U(P')-L(P)\\ \midrule
            \mathbf m_{\gamma(b)} & \mathbf m_b & p_{ib}-a_{ib}-p_{i\gamma(b)}=0\\
            \mathbf w_{\gamma(t)} & \mathbf w_t & p_{jt}-a_{jt}-p_{j\gamma(t)}=0\\
            \mathbf m_{\gamma(b)}\text{ or }[\mathbf m_{\gamma(b)}\mathbf w_{\gamma(t)}] & [\mathbf m_b\mathbf w_t] & p_{ib}-a_{ib}-p_{i\gamma(b)}=0\\
            {}[\mathbf m_b\mathbf w_t] & \mathbf w_{t'}, \gamma(t')=t & p_{jt'}-a_{jt'}-p_{ib}=p_{jt}-p_{ib}=0\\
            \mathbf m_{b_0} & \mathbf w_{b_{\ell-1}} & p_{jb_{\ell-1}}-a_{jb_{\ell-1}}-p_{ib_0}=\sum_{r=1}^{m-\ell}a_{\gamma^r(i),b_0}\le 0
        \end{array}\]
        (in the last row, the string $(b_0,\dots,b_{\ell-1})$ has $\ell\le m$, and applying \cref{eq:pids} reduces the bound to a sum of off-diagonal Cartan entries between distinct strings).

        The preceding interval $P_-$ (if present) is $\mathbf m_{\gamma(i)}$ or $[\mathbf m_{\gamma(i)}\mathbf w_{\gamma(j)}]$, and the following interval $P_+$ (if present) is $[\mathbf m_b\mathbf w_t]$ ($\gamma(b)=i,\gamma(t)=j$) or $\mathbf w_t$ ($\gamma(t)=j$). By \cref{eq:pids}, $p_{i\gamma(i)}=-1$ and $p_{ib}-a_{ib}=p_{jt}-a_{jt}=1$, so $\min_{P_-}H\ge -1$ and $\max_{P_+}H\le 1$. Thus if the active pair has symbols to its left inside its interval, those symbols have $H=-1$ and the left boundary slope is nonpositive; symmetrically, symbols to its right have $H=1$ and yield a nonpositive right boundary slope. If the active pair starts its interval (so $v=\theta(i)-1\ge 0$ and $u=-j$) and $P_-$ exists, the last symbol of $P_-$ is $(\mathbf m;\gamma(i),-\theta(\gamma(i)))$---already moved right when $P_-$ is paired, since its second index is negative while $v\ge 0$---which has $H=-1$ and gives the required jump of $+1$ to $0$. If the active pair ends its interval ($v=-\theta(i),u=j-1$) and $P_+$ exists, the first symbol of $P_+$ is either the unmoved symbol $(\mathbf m;b,\theta(b)-1)$ or $(\mathbf w;t,-t)$; both have $H=1$ by \cref{eq:Hvalues}, giving the required jump of $+1$ from $0$.
    \end{proof}

    \subsection{\texorpdfstring{The comparison with $\Zgl$}{Comparison with Z n(Gamma)}}\label{ssec:return}
    After $\musq_+$ the mutable subquiver of the seed agrees with that of $\Zgl$. We now show that $\musq_0$ takes the full exchange matrix of $\Zgl$, including its frozen vertices, back to itself up to a permutation of the mutable vertices. This permutation tells us how to finish $\musq_\Gam$ by reversing the mutations of $\musq_+$.

    Let $d_k^-$ and $d_k^+$ denote the column vectors $L_je_k$ of \cref{def:signed} for each mutable vertex $k$ of $\Sigma_Z$ immediately before and immediately after $\musq_0$. Recall $\mathcal W=P\mathcal S_{\omega-2s}$ and $W_{\mathcal X}=\Omega_ZW_{\mathcal A}Q_Z$ from \cref{eq:WA}.
    \begin{lemma}\label{lem:return}
        There is a unique bijection $\pi_\Gam$ of the mutable vertices of $\Sigma_Z$ such that $\mathcal W(\mathrm{pr}(d_k^-))=\mathrm{pr}(d_{\pi_\Gam(k)}^+)$, and equivalently $W_{\mathcal X}d_k^-=d_{\pi_\Gam(k)}^+$, for all mutable $k$.
    \end{lemma}
    \begin{proof}
        By \cref{lem:adjacent,lem:gaps}, immediately before $\musq_0$ the blocks occur in pairs $\mathbf m_i\mathbf w_i$, and the gap vectors between $\mathbf m_i,\mathbf w_i$ and between $\mathbf w_b,\mathbf m_a$ ($b=\gamma(a)$) are
        \begin{equation}\label{eq:join-columns}
            (\bfm_i^\first)^L+(\bfw_i^\first)^R=\mathcal S_c(b_i^L+l_i^R),\quad
            -(\bfm_a^\last)^L-(\bfw_b^\last)^R=\mathcal S_c(l_a^L+b_b^R)
        \end{equation}
        (using $\mathrm{wt}(l_i)=e_i$, $\mathrm{wt}(b_i)=-e_i$, \cref{eq:K}, and \cref{eq:cident}). Immediately after $\musq_0$, the blocks are $\mathbf w_i\mathbf m_i$ and the corresponding gap vectors are $-(\bfm_i^\last)^L-(\bfw_i^\last)^R$ and $(\bfm_b^\first)^L+(\bfw_a^\first)^R$. By \cref{eq:shear-rules} and $\omega-2s+c=\omega+c\T$,
        \[\mathcal W\mathcal S_c(b_i,l_i)=P\mathcal S_{\omega+c\T}(b_i,l_i)=(-\bfm_i^\last,-\bfw_i^\last),\quad \mathcal W\mathcal S_c(l_a,b_b)=(\bfm_b^\first,\bfw_a^\first).\]
        Every other mutable vertex carries an interior vertex class (of weight $0$), which $\mathcal W$ swaps to the other copy. Every interior class of both copies occurs once before and once after $\musq_0$ (including $V_{k,0}^L,\Lambda_{k,0}^R$). Linear independence of the $d_k^+$ yields uniqueness of $\pi_\Gam$, and $W_{\mathcal A}Q_Zd_k^-=\widehat D(\mathcal W\mathrm{pr}(d_k^-))=Q_Zd_{\pi_\Gam(k)}^+$ gives $W_{\mathcal X}d_k^-=d_{\pi_\Gam(k)}^+$.
    \end{proof}
    Let $\pi_\Gam(\operatorname{rev}\musq_+)$ mutate at the vertices $\pi_\Gam(k)$ in the reverse order of $\musq_+$, each with sign $-1$, and set
    \begin{equation}\label{eq:word}
        \musq_\Gam=\musq_+\cdot\musq_0\cdot\pi_\Gam(\operatorname{rev}\musq_+),
    \end{equation}
    of total length
    \begin{equation}\label{eq:intro-length}
        |\musq_\Gam|=|\musq_0|+2|\musq_+|=4\binom{N+1}{3}+8\sum_{m\ge 1}\sum_{i\in\Gamma_1^{(m)}}(N-i)\gamma^m(i).
    \end{equation}
    For $1\mapsto 3$ in type $A_3$ (\cref{ex:glued-cancellation}), the three sequences have lengths $36$, $40$, and $36$, giving $112$ mutations in total.

    Match the mutable vertices of $\Zgl$ (\cref{def:glued}) with the mutable vertices of $\musq_+(\Sigma_Z)$ by sending $b_i^L+l_i^R$ to the gap between $\mathbf m_i,\mathbf w_i$, $l_a^L+b_{\gamma(a)}^R$ to the gap between $\mathbf w_{\gamma(a)},\mathbf m_a$, and interior vertices to their classes.
    \begin{proposition}\label{prop:direct-return}
        Represent each vertex of $\Zgl$ by its image in $L_\Q\oplus L_\Q$ under \cref{lem:direct-reduction}.
        \begin{enumerate}[\normalfont(a)]
            \item $\mathcal S_c$ carries the column of every mutable vertex $k$ of $\Zgl$ to $\mathrm{pr}(d_k^-)$, so the mutable subquiver of $\musq_+(\Sigma_Z)$ coincides with that of $\Zgl$.
            \item The sequence $\musq_0$ transforms the full exchange matrix of $\Zgl$ (including frozen vertices) into the matrix obtained by relabelling mutable vertices by $\pi_\Gam$.
            \item Let $\mathcal Z_n'(\Gam)$ be the quiver obtained by applying the mutations of $\musq_+$ in reverse order to $\Zgl$. Its mutable subquiver agrees with that of $\Sigma_Z$. The sequence $\musq_\Gam$ returns the full exchange matrix of $\mathcal Z_n'(\Gam)$ to itself up to the permutation $\pi_\Gam$ of the mutable vertices. For $\Gamma_1=\varnothing$ we have $\mathcal Z_n'(\Gam)=\mathcal Z_n$.
        \end{enumerate}
    \end{proposition}
    \begin{proof}
        (a) Immediate from \cref{eq:join-columns}, since $\mathcal S_c$ preserves $\eps\oplus\eps$ and fixes weight $0$ interior classes.
        (b) Column mutation commutes with linear isometries of $\eps\oplus\eps$. Setting $W_0=P\mathcal S_\omega$, we have $\mathcal W\mathcal S_c=\mathcal S_cW_0$, so by (a) and \cref{lem:return}, $W_0$ maps every mutable column of $\Zgl$ before $\musq_0$ to the column of $\pi_\Gam(k)$ after $\musq_0$. For the frozen vertices of $\Zgl$, fix a root $j$ and translate the $\mathcal S_c^{-1}$-values of $\mathbf m_j,\mathbf w_j$ by $-(\kmap(cAe_j),\kmap(c\T Ae_j))$ to $-(\ell_j^v)^L$ and $(v_j^u)^R$. Let $p_j,q_j$ denote the current first and last translated values of the segment $\mathbf m_j\mathbf w_j$. Initially $l_j^L=p_j-k_j^L$ (when $j$ is terminal) and $b_j^R=k_j^R-q_j$ (when $j$ is initial) by \cref{eq:K}. At a step for root $i$ with column $x=(\ell_i^v,v_i^u)$, set $H(y)=(\eps\oplus\eps)(x,y)$. For $i\ne j$, \cref{lem:cartanpair} and \cref{lem:prefix}(a) give $H(p_j-k_j^L)\le 0$ and $H(k_j^R-q_j)\le 0$, so neither frozen column moves. For $i=j$, $[H(p_j-k_j^L)]_+$ equals $1$ precisely when the active pair contains the first symbol, in which case adding $x$ replaces $p_j$ by the next first translated value; likewise, $[H(k_j^R-q_j)]_+$ equals $1$ precisely when the active pair contains the last symbol, updating $-q_j$. At the end of $\musq_0$ the two columns reach $l_j^R-k_j^L=W_0(l_j^L)$ and $k_j^R+b_j^L=W_0(b_j^R)$, and the same holds for any doubled frozen column since scaling a frozen vector by $2$ commutes with positive-sign mutation. Since $W_0$ is an isometry of $\eps\oplus\eps$, the full exchange matrix transforms by $\pi_\Gam$.
        (c) Reversing $\musq_+$ in (a) gives the equality of mutable subquivers, since restriction to mutable vertices commutes with mutation. Starting from $\mathcal Z_n'(\Gam)$, the sequence $\musq_+$ first recovers $\Zgl$, and applying (b) followed by reversing $\musq_+$ with the vertices relabelled by $\pi_\Gam$ yields the claim.
    \end{proof}

    The following table summarizes the comparison in \cref{ssec:disk-seed,prop:direct-return}. In each row the mutable subquivers agree. The frozen vertices differ and are listed in \cref{ssec:double-seed}.
    \[\begin{array}{lll}
        & \text{Quiver} & \text{Quantum seed}\\ \midrule
        \text{Disk} & \Dgl & \Sigma_D\\
        \text{Double before }\musq_+ & \mathcal Z_n'(\Gam) & \Sigma_Z\\
        \text{Double after }\musq_+ & \Zgl & \musq_+(\Sigma_Z)
    \end{array}\]

    Before returning to $\Sigma_Z$, we record how the boundary vectors of $\Zgl$ (used in the full exchange matrices of \cref{prop:direct-return}(b) and (c)) correspond to exponents in the seed tori. After the reduction of \cref{lem:direct-reduction}, the maps on exponents for the disk and the double are
    \[x\longmapsto Dx\in\Ldisk,\quad (x,y)\longmapsto\widehat D\mathcal S_c(x,y)\in\Lphys.\]
    Indeed, the shifts in \cref{eq:dressed,eq:shear} are Cartan vectors with parameters in $P_\Gam$, so the inclusions follow from \cref{prop:integral,lem:double,eq:physical-lattice}. For a mutable vertex $k$ of $\Zgl$ the second map gives $Q_Zd_k^-$ by \cref{prop:direct-return}(a) and \cref{eq:QZph}. For a string $(a,\dots,b)$ the frozen boundary vectors give
    \[l_b^L\longmapsto\widehat D(l_b,-\kmap(c\T Ae_b)),\quad b_a^R\longmapsto\widehat D(\kmap(cAe_a),b_a).\]
    Both sides are doubled whenever \cref{def:glued} doubles the boundary vector. These exponents describe monomials in the initial double coordinates, up to scalars.

    Returning to $\Sigma_Z$ (whose frozen variables are indexed by $f_a^R,\lambda_j^L,\lambda_j^R$ as in \cref{ssec:double-seed}), we now track the final mutated vectors along $\musq_\Gam$.
    \begin{lemma}\label{lem:replay}
        Let $r_+=|\musq_+|$ and let $\mathbf g_1,\dots,\mathbf g_{r_+}$ be the mutated vertex vectors along $\musq_+$ (so the arguments of $\musq_+$ are $Y_t=M(Q_Z\mathbf g_t)$). At the $t$-th step of $\pi_\Gam(\operatorname{rev}\musq_+)$, the mutated vertex has vector $-W_{\mathcal X}\mathbf g_{r_++1-t}$, and after the final step vertex $\pi_\Gam(k)$ has vector $W_{\mathcal X}e_k$ for every mutable $k$. Furthermore, $W_{\mathcal X}\in\GL_{2t_D}(\Z)$.
    \end{lemma}
    \begin{proof}
        Because a mutation of sign $-1$ at $-g$ undoes a mutation of sign $+1$ at $g$ (and frozen columns do not affect mutable vector updates), linearity and $Q_Z$-invariance of $W_{\mathcal X}$ (\cref{lem:Shat}(c)) together with \cref{lem:return} prove the first claim by backward induction through $\musq_+$.

        In particular, $W_{\mathcal X}e_k\in\Z^{2t_D}$ for all mutable $k$. Since $\varsigma_j\circ\kmap=0$, $\widehat S_{\omega-2s}$ fixes $Q_Ze_{\lambda_j^L},Q_Ze_{\lambda_j^R}$, so $W_{\mathcal X}$ simply swaps $e_{\lambda_j^L}$ and $e_{\lambda_j^R}$. For a frozen string vertex $f_a^R$ of $\str=(a,\dots,a')$, set
        \[w=e_{f_a^R}+e_{\mathsf s_\str}+\sum_{i\in\str}\sum_{|u|<i}e_{V_{i,u}^R}+\sum_{x\in\str\cap\Gamma_1}e_{z_{x\gamma(x)}^R}\in\Z^{2t_D}.\]
        The coefficients of all $\lambda_j^L,\lambda_j^R$ in $\Theta e_{f_a^R}$ and $\Theta w$ vanish. By \cref{eq:K} and \cref{cor:segment} (which gives $c\T Ae_{a'}=c\T Ae_a-\sum_{i\in\str,i\ne a}e_i$),
        \[\mathrm{pr}(w)=\left(\bfm_a^\first, \kmap\left(\sum_{i\in\str}e_i-cAe_a+c\T Ae_{a'}\right)\right)=\left(\bfm_a^\first, \kmap((\omega-2s)Ae_a)\right)=\mathcal W(\mathrm{pr}(e_{f_a^R})).\]
        By \cref{eq:QZph} and \cref{lem:Shat}(a), $W_{\mathcal X}e_{f_a^R}=w\in\Z^{2t_D}$. Thus $W_{\mathcal X}$ is integral, and $\det W_{\mathcal X}=\det W_{\mathcal A}^{-1}=\pm 1$ by \cref{lem:Shat}(b).
    \end{proof}

    \subsection{\texorpdfstring{The factorization of $\musq_\Gam^*$}{Factorization of mu(Gamma)*}}\label{sec:adjoint}
    We can now identify the products of quantum dilogarithms that occur in the mutation sequence. For $\musq_+$ we obtain $\iota_\Gam^{(2)}(\JG^{-1}q^c)$, and for $\musq_0$ we obtain $\mathsf S_c(\iota_\Gam^{(2)}(\bar\R_{21}))$. Together with the change of exponents, these products give a factorization of $\musq_\Gam^*$. Recall the second-weight height $\phi(u)=\sum_i\wtR(u)_i$. Every argument $M(\widehat D(\bfm_i^v,\bfw_j^u))$ of $\musq_+\musq_0$ has $\phi$-degree $1$ by \cref{lem:gaps}, so their dilogarithm products live in $\Tor_Z^\phi\subseteq\mathcal K^\phi$ on the required finite covers.
    \begin{proposition}\label{prop:twist}
        Let $\Phi_+$ and $\Phi_0$ denote the composites of the dilogarithm conjugations along $\musq_+$ and $\musq_0$ in \cref{lem:sequence}, and set $\mathscr J=\prod_{t=1}^{r_+}\Psi_q(Y_t)$ and $\mathscr B=\mathsf S_c(\iota_\Gam^{(2)}(\bar\R_{21}))$ in $\Tor_Z^\phi$.
        \begin{enumerate}[\normalfont(a)]
            \item In $\Tor_Z^\phi$ (ordered by the steps of $\musq_+$),
            \begin{equation}\label{eq:twistword}
                \iota_\Gam^{(2)}(\JG^{-1}q^c)=\mathscr J=\prod_{(i,v;j,u)\in\musq_+}^{\to}\Psi_q\left(M\left(\widehat D(\bfm_i^v,\bfw_j^u)\right)\right),
            \end{equation}
            so $\iota_\Gam^{(2)}(\JG^{-1}x\JG)=\Phi_+\mathsf S_c(\iota_\Gam^{(2)}(x))$ for $x\in\Uq\otimes\Uq$.
            \item On $\mathcal K^\phi$, $\Phi_0=\Ad(\mathscr B)=\mathsf S_c\circ\Ad(\iota_\Gam^{(2)}(\bar\R_{21}))\circ\mathsf S_c^{-1}$.
        \end{enumerate}
    \end{proposition}
    \begin{proof}
        Put $B_m=\hat\gamma^m\omega$ and $S_m=\sum_{r=1}^m B_r$ ($S_0=0$). Swapping factors in \cref{eq:ESS} and moving all Cartan factors through the root factors gives (in decreasing order of $m$)
        \[\JG^{-1}q^c=\prod_{m=h}^1\Ad(q^{S_m\T-c})\left((\id\otimes\gamma^m)(\bar\R_{21})\right).\]
        By \cite{SS}, $(\iota\otimes\id)(\bar\R_{21})=\prod_{(i,v)}^{\mm}\Psi_q(-\ii X(\ell_i^v)\otimes E_i)$. For any $m\ge 0$ and $j=\gamma^m(i)$, \cref{cor:segment} gives $S_m\T Ae_j=p_-=cA(e_j-e_i)$ and $S_mAe_i=p_+=-c\T A(e_j-e_i)$. Conjugating $X(\ell_i^v)\otimes X(v_j^u)$ by $q^{S_m\T-c}$ produces
        \[q^{e_i\T A(c-S_m\T)Ae_j} X(\ell_i^v)K^{-cAe_i}\otimes X(v_j^u)K^{c\T Ae_j}=q^\eta X(\bfm_i^v)\otimes X(\bfw_j^u),\]
        where the torus multiplication rule and \cref{eq:kappapair} give
        \[\eta=e_i\T AcAe_j-e_i\T Ap_{-}-\tfrac12 e_i\T AcAe_i-\tfrac12 e_j\T AcAe_j=\tfrac12\left(e_i\T AcAe_i-e_j\T AcAe_j\right).\]
        Only the symmetric part $-\frac12(\omega-\Omega_\fl)$ of $c$ contributes to $\eta$. Because $\hat\gamma$ is orthogonal and fixes $\fl$, it preserves $\omega-\Omega_\fl$, so $e_j=\hat\gamma^m e_i$ forces $\eta=0$.

        Under \cref{eq:jointrealization}, the $\ii$-factors cancel because $\chi(\bfm_i^v)+\chi(\bfw_j^u)=0$. Writing $Y_u=M(\widehat D(\bfm_i^v,\bfw_j^u))$, the factor for $(i,v)$ and $m$ becomes $\Psi_q(\sum_{u=-j}^{j-1}Y_u)$. By \cref{eq:Zisometry} and \cref{lem:prefix}, $Y_uY_{u'}=q^{-2}Y_{u'}Y_u$ for $u<u'$, so \cref{eq:dilog} splits this into $\Psi_q(Y_{-j})\cdots\Psi_q(Y_{j-1})$. For $m\ge 1$, \cref{lem:gaps} identifies these with the dilogarithms of $\musq_+$, proving \cref{eq:twistword} and (a) since $\JG^{-1}x\JG=(\JG^{-1}q^c)\Ad(q^{-c})(x)(\JG^{-1}q^c)^{-1}$. Setting $m=0$ ($j=i,S_0=0$) identifies the dilogarithms of $\musq_0$ with $\mathscr B$, proving (b).
    \end{proof}
    Let $L_{\mathrm{fin}}$ be the final matrix of vertex vectors for $\musq_\Gam$ as in \cref{def:signed}. Let $P_\pi e_k=e_{\pi_\Gam(k)}$ for mutable $k$ and $P_\pi e_k=e_k$ for frozen $k$. The final matrix of vertex vectors in the original labelling is $L_\pi=L_{\mathrm{fin}}P_\pi$, and the corresponding skew matrix is $Q_\pi=L_\pi\T Q_ZL_\pi$. Set
    \[R_*=L_\pi^{-1}W_{\mathcal X},\quad T_*=R_*^{-\mathsf T}.\]
    By \cref{lem:replay}, $L_{\mathrm{fin}}e_{\pi_\Gam(k)}=W_{\mathcal X}e_k$ and hence $R_*e_k=e_k$ for every mutable $k$. Since both $R_*$ and $T_*$ are integral and unimodular, $T_*$ preserves the frozen lattice and shifts each mutable basis vector $e_k$ by a frozen vector.

    Since $W_{\mathcal X}$ preserves $Q_Z$, we have $R_*\T Q_\pi R_*=Q_Z$. Inverting this identity and using $R_*e_k=e_k$ in the original identity gives
    \[T_*\T Q_\pi^{-1}T_*=Q_Z^{-1},\quad T_*Q_Ze_k=Q_\pi e_k\quad\text{for every mutable }k.\]
    The first equality makes $T_\Gam(M(u))=M_\pi(T_*u)$ an isomorphism from $\Tor_Z$ to the relabelled final torus. The second gives $T_*\widetilde B_Z=\widetilde B_\pi$ for the extended exchange matrices in the convention following \cref{def:seed}, whose columns are $-Q_Ze_k$ and $-Q_\pi e_k$, respectively. Together with the form of $T_*$ on mutable and frozen exponents, these are the conditions of \cite[Proposition~2.8]{CHL} for a quantum quasi-homomorphism, and they hold for the inverse as well. Writing $(\pi^*)^{-1}(M_\pi(u))=M_{\mathrm{fin}}(P_\pi u)$, we obtain the quantum quasi-automorphism
    \begin{equation}\label{eq:muGamma}
        \musq_\Gam^*=\mu_{\musq_\Gam}^*\circ(\pi^*)^{-1}\circ T_\Gam:\Frac\Tor_Z\to\Frac\Tor_Z .
    \end{equation}
    \begin{theorem}\label{thm:braidcluster}
        Writing $\mathsf W: M(u)\mapsto M(W_{\mathcal A}u)$ on $\Tor_Z$, we have
        \[\musq_\Gam^*=\Phi_+\circ\Phi_0\circ\mathsf W\circ\Phi_+^{-1} .\]
        On $\Uq\otimes\Uq$ we have $\mathsf W\circ\iota_\Gam^{(2)}=\iota_\Gam^{(2)}\circ P\circ\mathsf S_{\omega-2s}$, where $P\circ\mathsf S_{\omega-2s}=\mathsf S_c\circ P\circ\mathsf S_\omega\circ\mathsf S_c^{-1}$.
    \end{theorem}
    \begin{proof}
        By \cref{lem:sequence}, $\mu_{\musq_\Gam}^*=\Phi_+\circ\Phi_0\circ\Phi_{\mathrm{ret}}\circ\tau$ with $\tau(M_{\mathrm{fin}}(u))=M(L_{\mathrm{fin}}^{-\mathsf T}u)$. By \cref{lem:replay}, the $t$-th step of $\pi_\Gam(\operatorname{rev}\musq_+)$ has sign $-1$ and argument $M(Q_ZW_{\mathcal X}\mathbf g_{r_++1-t})=\mathsf W(Y_{r_++1-t})$ (since $Q_ZW_{\mathcal X}=W_{\mathcal A}Q_Z$), so $\Phi_{\mathrm{ret}}=\mathsf W\circ\Phi_+^{-1}\circ\mathsf W^{-1}$. Since $P_\pi^{-\mathsf T}=P_\pi$ and $L_{\mathrm{fin}}P_\pi R_*=W_{\mathcal X}$, \cref{lem:Shat}(c) gives
        \[\tau\circ(\pi^*)^{-1}\circ T_\Gam(M(u))=M(L_{\mathrm{fin}}^{-\mathsf T}P_\pi T_*u)=M(W_{\mathcal X}^{-\mathsf T}u)=M(W_{\mathcal A}u).\]
        Substituting these identities gives the factorization. The second claim follows from \cref{lem:Shat}(a), \cref{eq:shear-rules}, and $c-c\T=2s$.
    \end{proof}

    \section{\texorpdfstring{The twisted coproduct and braiding for $\Hq$}{The twisted coproduct and braiding for H(Gamma)}}\label{sec:finish-B}
    We can now complete the proof of \cref{main:matrix}. We first establish the maximality of $\Hq$ left open in \cref{sec:L-ops}, and then use the factorization obtained in the previous section to study the twisted coproduct and the braiding in the seed $\Sigma_Z$.

    \subsection{Elements with finite twisted coproduct}\label{sec:finite-coproduct}
    Let $d_i\in\Z_{\ge 0}$ be the number of steps from the initial vertex of the $\gamma$-string containing $i$ to $i$, so $d_{\gamma(i)}=d_i+1$. We use $\phi_1^{(r)}$ below to grade the iterated coproducts, and record $\phi_2^{(r)},\phi_3^{(r)}$, and the disk weight map here for use in \cref{ssec:matrix-braid,ssec:orders}. On $(\Q^n)^r$ for $r\ge 1$, put
    \begin{equation}\label{eq:phi-forms}
        \phi_1^{(r)}(\alpha)=\sum_{a=1}^r\sum_{i=1}^n d_i(\alpha_a)_i,\quad
        \phi_2^{(r)}(\alpha)=\sum_{a=1}^r\sum_{i=1}^n (\alpha_a)_i,\quad
        \phi_3^{(r)}(\alpha)=\sum_{a=1}^r(a-1)\sum_{i=1}^n (\alpha_a)_i ,
    \end{equation}
    and transfer all three forms to $(\Q^{t_D})^r$ via $\mathrm{wt}_D(u):=2\omega\kmap_D\T\Omega_Du$ (where $\kmap_D$ has columns $D\kmap(e_i)$, so $\mathrm{wt}_D(Dx)=\mathrm{wt}(x)$). For $r\ge 2$, let $\mathcal U_r$ be the ring of formal series $\sum_{k\ge k_0}x_k$ with $x_k\in\Uq^{\otimes r}$ homogeneous of $\phi_1^{(r)}$-degree $k$. Each $Y_{m,\alpha}$ in the product for $J_*$ has weights $(-\alpha,\gamma^m(\alpha))$ and hence $\phi_1^{(2)}$-degree $m\hgt(\alpha)\ge 1$. Thus $J_*^{\pm1}$ have constant term $1$ and all other terms have positive $\phi_1^{(2)}$-degree. Ordinary coproducts and Cartan shears preserve $\phi_1^{(r)}$, so $\Delta^\Gam(\Uq)\subseteq\mathcal U_2$ and both $(\Delta^\Gam\otimes\id)\Delta^\Gam$ and $(\id\otimes\Delta^\Gam)\Delta^\Gam$ map $\Uq\to\mathcal U_3$.
    \begin{lemma}\label{lem:coassoc-U3}
        Putting $J_{*(12)3}=(\Delta\otimes\id)(J_*)$ and $J_{*1(23)}=(\id\otimes\Delta)(J_*)$, we have
        \begin{equation}\label{eq:three-disk-seed-cocycle}
            (J_*)_{12}\mathsf S_c^{12}(J_{*(12)3})=(J_*)_{23}\mathsf S_c^{23}(J_{*1(23)})\quad\text{in }\mathcal U_3,
        \end{equation}
        and consequently $(\Delta^\Gam\otimes\id)\circ\Delta^\Gam=(\id\otimes\Delta^\Gam)\circ\Delta^\Gam$ on $\Uq$ inside $\mathcal U_3$.
    \end{lemma}
    \begin{proof}
        Since $(\Delta\otimes\id)(q^c)=q_{13}^c q_{23}^c$ and $(\id\otimes\Delta)(q^c)=q_{12}^c q_{13}^c$, the two iterated coproducts of $x\in\Uq$ conjugate $\mathsf S_c^{12}\mathsf S_c^{13}\mathsf S_c^{23}((\Delta\otimes\id)\Delta(x))$ by the left and right sides of \cref{eq:three-disk-seed-cocycle}, which simplify in $U_\hbar^{\widehat\otimes 3}[\hbar^{-1}]$ to $(\JG)_{12}^{-1}(\Delta\otimes\id)(\JG^{-1})q_{12}^cq_{13}^cq_{23}^c$ and $(\JG)_{23}^{-1}(\id\otimes\Delta)(\JG^{-1})q_{12}^cq_{13}^cq_{23}^c$. These agree formally by the cocycle identity $(\Delta\otimes\id)(\JG)(\JG)_{12}=(\id\otimes\Delta)(\JG)(\JG)_{23}$ (obtained from the $\Delta^{\mathrm{op}}$-cocycle identity for $J_{\gamma,s}$ in \cite{ESS} by swapping factors $1$ and $3$). Every dilogarithm argument $Y$ in \cref{eq:three-disk-seed-cocycle} has $\phi_1^{(3)}$-degree $m\hgt(\alpha)\ge 1$ and $v_\hbar(\beta_\hbar^{\otimes 3}(Y))\ge 2$, so \cref{lem:hbar-series}(b) and~(c) with $g=\phi_1^{(3)}$ prove \cref{eq:three-disk-seed-cocycle} degree by degree in $\mathcal U_3$.
    \end{proof}
    For the remainder of this subsection, write $\delta=\Delta^\Gam$ and $S=S^\Gam$.
    \begin{lemma}\label{lem:rigidity}
        Let $H\subseteq\Uq$ be a finitely generated Hopf subalgebra for the twisted operations. If $x\in\Uq$ satisfies $\delta(x)\in\Uq\otimes\Uq$ and $(\id\otimes\lambda)\delta(x)\in\Frac H$ for every $\F$-linear functional $\lambda$ on $\Uq$, then $x\in H$.
    \end{lemma}
    \begin{proof}
        Assume $x\ne 0$ and choose a minimal decomposition $\delta(x)=\sum_{i=1}^r c_i\otimes b_i$ with both $\{c_i\}$ and $\{b_i\}$ linearly independent. Then $V:=\sum_i\F c_i\subseteq\Frac H$ contains $x$ by the counit. By \cref{lem:coassoc-U3}, $\sum_i\delta(c_i)\otimes b_i=\sum_j c_j\otimes\delta(b_j)$ in $\mathcal U_3$. Choose functionals $\lambda_i$ dual to $\{b_i\}$ and vanishing outside the finite weight set of $\{b_j\}$. Since each nonconstant term of $J_*^{\pm 1}$ adds weights $(-\alpha,\beta)$ with $\alpha,\beta\ge 0$ and $\hgt(\alpha)=\hgt(\beta)>0$, only finitely many terms of $\delta(b_j)$ can hit those weights. Applying $\id\otimes\id\otimes\lambda_i$ gives $\delta(c_i)=\sum_j c_j\otimes d_{ji}$ with $d_{ji}=(\id\otimes\lambda_i)\delta(b_j)\in\Uq$. Coassociativity on $c_i$ and the counit give $\delta(d_{ji})=\sum_k d_{jk}\otimes d_{ki}$ and $\epsilon(d_{ji})=\delta_{ji}$. In the $\hbar$-adic completion, $S$ is bijective (reducing to the bijective classical antipode mod $\hbar$), so applying $S^{-1}$ yields
        \begin{equation}\label{eq:cancel}
            \sum_i S^{-1}(d_{ik})d_{ji}=\delta_{jk}\cdot 1 .
        \end{equation}
        Embedding $H\subseteq\Uq$ into $\Tor'_D$ via $\iota_\Gam$, \cref{lem:torus-ore} shows that the right ideal $I=\{h\in H\mid Vh\subseteq H\}$ is nonzero. We claim $\delta(I)\subseteq I\otimes H$. For $h\in I$ and any functional $\lambda$ on $\Uq$ vanishing on $H$, put $z_j=(\lambda\otimes\id)((c_j\otimes 1)\delta(h))$. Since $c_ih\in H$ implies $\delta(c_ih)\in H\otimes H$, we get $0=(\lambda\otimes\id)\delta(c_ih)=\sum_j d_{ji}z_j$ for all $i$. Multiplying on the left by $S^{-1}(d_{ik})$ and summing over $i$ via \cref{eq:cancel} gives $z_k=0$ formally, hence in $\Uq$ by \cref{lem:hbar-series}(a). Varying $\lambda$ yields $(c_j\otimes 1)\delta(h)\in H\otimes H$ for all $j$, proving $\delta(I)\subseteq I\otimes H$. Since $I\ne 0$ and $(\epsilon\otimes\id)\delta(y)=y$ for all $y\in I$, the counit cannot vanish identically on $I$; rescaling yields $h\in I$ with $\epsilon(h)=1$, so $1=\sum h_{(1)}S(h_{(2)})\in I$ and $x\in V\subseteq H$.
    \end{proof}
    Write $\delta_c=\Ad(q^{-c})\Delta$ and $Z^u=K^{2\omega u}$ ($u\in\Z^n$).
    \begin{lemma}\label{lem:cartan-components}
        One has $\delta_c(\Bcart)\subseteq\Bcart\otimes\Bcart$, and every homogeneous component (for the height of the second weight) of $J_*^{\pm 1}$ and $\Ad(q^{-c})(\bar\R_{21}^{\pm 1})$ lies in $\Bcart\otimes\Bcart$. Hence $\delta(K^v\Bcart)$ is supported in bidegree $([v],[v])$ for the Cartan grading in \cref{eq:grading}.
    \end{lemma}
    \begin{proof}
        Conjugating the coproducts of $E_i^c=E_iK^{c\T Ae_i}$ and $F_i^c=K^{-cAe_i}F_i$ by $q^{-c}$ and using $c-c\T=2s$ gives
        \begin{equation}\label{eq:shifted-coproduct}
            \delta_c(E_i^c)=E_i^c\otimes 1+K^{(I-2sA)e_i}\otimes E_i^c,\quad
            \delta_c(F_i^c)=F_i^c\otimes K^{-(I+2sA)e_i}+1\otimes F_i^c.
        \end{equation}
        Since $2s=\omega-2\omega p\omega$ and $p+p\T=A$, the two Cartan factors are $Z^{pe_i}$ and $Z^{-p\T e_i}$, respectively. Together with $\delta_c(K^v)=K^v\otimes K^v$, this proves $\delta_c(\Bcart)\subseteq\Bcart\otimes\Bcart$.

        For $m=0$, put $Y_{0,\alpha}=\Ad(q^{-c})(-F_\alpha\otimes E_\alpha)$, so the factors of $\Ad(q^{-c})(\bar\R_{21})$ are $\Psi_q(Y_{0,\alpha})$. For $m\ge0$, the computation in \cref{prop:twist} extends linearly from simple roots to $\alpha$ and gives $Y_{m,\alpha}$ as a scalar multiple of $F_\alpha K^{-cA\alpha}\otimes\gamma^m(E_\alpha)K^{c\T A\gamma^m(\alpha)}$. Expanding $F_\alpha,\gamma^m(E_\alpha)$ as words in the simple generators and moving Cartan factors past them changes only scalar coefficients, placing $Y_{m,\alpha}$ in $\Bcart\otimes\Bcart$. Since the dilogarithm products are locally finite in the second weight, $\delta=\Ad(J_*)\delta_c$ preserves the diagonal bidegree $([v],[v])$.
    \end{proof}
    \begin{proposition}\label{prop:finite-part}
        We have $\Ufin\cap\Bcart=\Hq$ and
        \[\Ufin=\bigoplus_{v\in\Linv/(\Linv\cap\Lzero)} K^v\Hq .\]
        In particular, $\Ufin$ is a Hopf algebra under the twisted operations.
    \end{proposition}
    \begin{proof}
        By \cref{lem:cartan-components}, finiteness holds componentwise in \cref{eq:grading}, and $x\in\Ufin\cap\Bcart$ satisfies $\delta(x)\in\Bcart\otimes\Bcart$. Since $\Bcart\subseteq\Frac\Hq$ (\cref{prop:field}), \cref{lem:rigidity} gives $x\in\Hq$. The reverse inclusion follows from \cref{prop:matrix-coalgebra,prop:field}.

        Let $0\ne x=K^v b\in\Ufin$ with $b\in\Bcart$. Under $\iota_\Gam^{(2)}$ both copies of $\Bcart$ lie in $\Tor_Z$ by \cref{lem:double} for the shifted prefixes and by \cref{eq:cartandeg,lem:double} for $Z_i^{\pm 1}$. Thus $\delta_c(b)\in\Tor_Z$, and conjugating by $\mathscr J$ via \cref{prop:twist} and \cref{eq:AdPsi} makes $\delta(b)$ rational in $\Frac\Tor_Z$. Hence $\delta(K^v)=\delta(x)\delta(b)^{-1}$ is rational in $\mathcal K^\phi$ on a common finite cover.

        As in the proof of \cref{thm:chevalley-obstruction}, we claim that $d:=(Av)_i-(Av)_j\in 2\Z$ for every arrow $i\mapsto j=\gamma(i)$. Grade weight pairs $(\alpha,\beta)$ by $w(\alpha,\beta)=-\sum_{k\ne i}\alpha_k+\sum_{k\ne j}\beta_k$. Each $Y_{m,\alpha}$ in the product for $J_*$ has nonnegative $w$-degree, and by nilpotency of $\gamma$ only $Y=Y_{1,\alpha_i}$ has degree $0$. With $M=K^v\otimes K^v$, the $w$-degree $0$ part of $M^{-1}\delta(K^v)$ is $R_d(Y)=\Psi_q(q^dY)/\Psi_q(Y)$. Clearing a right Laurent denominator and comparing lowest $w$-degrees makes $R_d(Y)$ rational. Since $Y\ne 0$ has $\phi$-degree $1$, \cref{lem:odd-torus-germ} forces $d\in 2\Z$.

        On each string starting at $a$, define $w'\in\fl$ by $(Aw')_i=(Av)_a$. Since $(Av)_i-(Av)_{\gamma(i)}\in 2\Z$, we have $v-w'\in\Lzero\subseteq\LK$, and hence $w'\in\Linv$. Because $K^{w'}\otimes K^{w'}$ commutes with every factor of $\JG$, $K^{w'}$ is group-like, so $K^{-w'}x\in\Bcart\cap\Ufin=\Hq$. Conversely, $K^{w'}\Hq\subseteq\Ufin$ for all $w'\in\Linv$, directness follows from \cref{eq:grading}, and the group-like elements $K^{\pm w'}$ together with $\Hq$ make $\Ufin$ a Hopf algebra.
    \end{proof}
    \begin{example}\label{ex:finite-not-rational}
        For $1\mapsto 2$ in type $A_2$, $v=(1,1)\T$ has $Av=(1,1)\T$, so $K_1K_2\in\Ufin\setminus\mathscr F_c$ (its $f_1$-exponent is $-\frac12$) and $\Hq\subsetneq\Ufin$.
    \end{example}
    \begin{proposition}\label{prop:unnormalized}
        Let $m$ be the order of $t$ modulo $\Lzero$. Then $m\mid N$ and
        \[\Lop=\bigoplus_{j=0}^{m-1}\kappa^j\Hq,\quad \iota_\Gam(\Lop)\cap\Tor_D=\iota_\Gam(\Hq).\]
    \end{proposition}
    \begin{proof}
        The proof of \cref{prop:matrix-coalgebra} before normalization shows $\Lop$ is a Hopf algebra. Gaussian elimination from the $(N,N)$-corner on $L^\pm=\kappa U_{\mathrm{tri}}D_{\mathrm{diag}}L_{\mathrm{tri}}=(\kappa U_{\mathrm{tri}}\kappa^{-1})(\kappa D_{\mathrm{diag}})L_{\mathrm{tri}}$ recovers the diagonal pivots $K^{(2s\mp\omega)\T\xi_k\T}\in\Frac\Lop$. Taking products of ratios recovers every $Z_i\in\Frac\Lop$ as in \cref{prop:field}, hence every normalized pivot $K^{g_k}\in\Frac\Lop$ (since $Ag_k\in 2\Z^n$), and dividing the unnormalized pivot by $K^{g_k}$ yields $\kappa\in\Frac\Lop$. Since $\delta(\kappa)=\kappa\otimes\kappa$, \cref{lem:rigidity} gives $\kappa\in\Lop$ and the antipode gives $\kappa^{-1}\in\Lop$, so $\Lop=\Hq[\kappa^{\pm 1}]$. Conjugation by $\kappa$ rescales the generators of $\Hq$, and $Nt\in\Lzero$ (\cref{thm:formula} and \cref{prop:cartan-grading}) forces $m\mid N$ and $\kappa^{\pm m}\in\Bcart\cap\Ufin=\Hq$. Moving powers of $\kappa$ to the left gives the direct sum, and distinct cosets modulo $\Lambda_D$ (\cref{prop:cartan-grading}) yield $\iota_\Gam(\Lop)\cap\Tor_D=\iota_\Gam(\Hq)$.
    \end{proof}
    \begin{example}
        For the Cremmer-Gervais triple $\gamma(i)=i+1$ ($1\le i<n$), $p$ is upper bidiagonal with $1$'s on the diagonal and $-1$'s on the superdiagonal, so \cref{eq:kappa} gives $At=(2/N)\mathbf 1$ and $m=N$.
    \end{example}

    \subsection{\texorpdfstring{The embedding of $\Hq$ into $\Up(\Sigma_Z)$}{The embedding into Uq(Sigma Z)}}\label{ssec:seams}
    For $x\in\Hq$, we must check that $\iota_\Gam^{(2)}\Delta^\Gam(x)$ remains Laurent after a single mutation at any mutable vertex of $\Sigma_Z$. For vertices coming from either copy of $\Sigma_D$ this follows from the result for $\iota_\Gam$. It remains to treat the vertex $\mathsf s_\str$ associated with each $\gamma$-string $\str$.

    \begin{proposition}\label{prop:matrix-double}
        The images of $\Hq\otimes 1$, $1\otimes\Hq$, and $\Delta^\Gam(\Hq)$ under $\iota_\Gam^{(2)}$ lie in $\Tor_Z$. For every $x\in\Hq$, the element $f=\iota_\Gam^{(2)}\Delta^\Gam(x)$ satisfies the following conditions.
        \begin{enumerate}[\normalfont(a)]
            \item $f\in\mu_k^*(\Tor_{\mu_k\Sigma_Z})$ for every mutable vertex $k$ of $\Sigma_Z$ coming from either copy of $\Sigma_D$.
            \item Letting $\Sigma^+=\musq_+(\Sigma_Z)$, we have $(\mu_{\musq_+}^*)^{-1}(f)=\tau_+^{-1}\mathsf S_c(\iota_\Gam^{(2)}\Delta(x))\in\Tor_{\Sigma^+}$.
        \end{enumerate}
    \end{proposition}
    \begin{proof}
        We already checked in \cref{prop:finite-part} that both copies of $\Bcart$ (hence $\Hq$) map into $\Tor_Z$, and $\Delta^\Gam(\Hq)\subseteq\Hq\otimes\Hq$.
        (a) An exponent $u\in\Lambda_D$ in the left or right copy of $\Sigma_D$ corresponds to $T_Lu=\Theta\T(u,0)$ or $T_Ru=\Theta\T(0,u)$, respectively, in the coordinates of $\Sigma_Z$. For $a=L,R$, put $L_a=\{u\in\Lambda_D:T_au\in\Lambda_Z\}$. Every exponent occurring in $\iota_\Gam(\Hq)$ lies in $L_a$. For any mutable vertex $y$ of $\Sigma_D$, \cref{eq:QZph} gives $T_a(Q_De_y)=Q_Ze_{y^a}$ and $(T_au)_{y^a}=u_y$. Thus $T_a$ maps each coset $u+\Z Q_De_y$ bijectively onto $T_au+\Z Q_Ze_{y^a}$, preserving degrees and coefficients in \cref{lem:adjacent-laurent}, so \cref{prop:matrix-disk} implies that the image of $\Hq$ in copy $a$ lies in $\mu_{y^a}^*(\Tor_{\mu_{y^a}\Sigma_Z})$. Since the opposite copy has degree $0$ at $y^a$ and $\mu_{y^a}^*(\Tor_{\mu_{y^a}\Sigma_Z})$ is a subalgebra, it contains $\iota_\Gam^{(2)}(\Hq\otimes\Hq)$ and hence $f$.
        (b) Put $\eta=\iota_\Gam^{(2)}\Delta(x)$. By \cref{prop:twist}, $\mathsf S_c(\eta)=\mathscr J^{-1}f\mathscr J$ in $\Tor_Z^\phi$ on a finite cover. Every exponent on the right lies in $\Lambda_Z$ while the left side is a finite Laurent polynomial, so $\mathsf S_c(\eta)\in\Tor_Z$. By \cref{lem:sequence}, $\mu_{\musq_+}^*=\Ad(\mathscr J)\circ\tau_+$ on $\Frac\Tor_{\Sigma^+}$ inside $\mathcal K^\phi$, so $(\mu_{\musq_+}^*)^{-1}(f)=\tau_+^{-1}\mathsf S_c(\eta)\in\Tor_{\Sigma^+}$.
    \end{proof}
    \begin{lemma}\label{lem:gap}
        Let $k$ be a mutable vertex of a seed $(Q,Q^{-1})$, set $s_0=Qe_k$, $X=M(s_0)$, and let $F=\Psi_q(Y_1)\cdots\Psi_q(Y_T)$ with $Y_j=M(y_j)$ integral of strictly positive degree for some rational grading, such that $Y_p=X$. Assume:
        \begin{enumerate}[\normalfont(a)]
            \item there is a linear form $\ell$ with $\ell(s_0)=0$ and $\ell(y_j)>0$ for all $j\ne p$,
            \item $(y_j)_k\ge 0$ for all $j<p$.
        \end{enumerate}
        If $f=\Ad(F)(a)$ with both $a$ and $f$ in $\Tor_\Sigma$, then $f\in\mu_k^*(\Tor_{\mu_k\Sigma})$.
    \end{lemma}
    \begin{proof}
        Write $F=F_<\Psi_q(X)F_>$ in the positive-degree completion and put $F'=\Psi_q(X)^{-1}F=(\Ad(\Psi_q(X))^{-1}F_<)F_>$. For $j<p$, $\Omega(Qe_k,y_j)=-(y_j)_k\le 0$, so by \cref{eq:AdPsi} inverse conjugation sends $Y_j$ to $Y_j$ times a polynomial in $X$, preserving strict positivity of $\ell$ (since $\ell(s_0)=0$). Hence $F'$ and $(F')^{-1}$ are finite products of series in polynomials of strictly positive $\ell$-degree, so only finitely many monomials of $F'a(F')^{-1}$ lie below any $\ell$-bound. Since $F'a(F')^{-1}=\Psi_q(X)^{-1}f\Psi_q(X)$ has only the finitely many $\ell$-degrees occurring in $f$ (as $\ell(s_0)=0$), it is a Laurent polynomial, and \cref{lem:sequence} with $\sigma=+1$ applies.
    \end{proof}
    \begin{theorem}\label{thm:seams}
        The map $\iota_\Gam^{(2)}\circ\Delta^\Gam$ embeds $\Hq$ into $\Up(\Sigma_Z)$.
    \end{theorem}
    \begin{proof}
        For $x\in\Hq$, set $f=\iota_\Gam^{(2)}\Delta^\Gam(x)$, $\eta=\iota_\Gam^{(2)}\Delta(x)$, and $a_0=\mathsf S_c(\eta)$. By \cref{prop:matrix-double} and \cref{lem:replay}, $f,a_0,\mathsf W(a_0)\in\Tor_Z$. By \cref{prop:twist}(b), \cref{thm:braidcluster}, and quasitriangularity $\Ad(\R_{21})P(\eta)=\eta$,
        \[\Ad(\mathscr B)\mathsf W(a_0)=\mathsf S_c\Ad(\bar\R_{21})P\mathsf S_\omega(\eta)=\mathsf S_c\Ad(\R_{21})P(\eta)=a_0\]
        in $\Tor_Z^\phi$, and conjugating by $\mathscr J$ gives $f=\Ad(\mathscr J\mathscr B)(\mathsf W(a_0))$.

        Fix a string $\str=(i_1,\dots,i_l)$ and put $k=\mathsf s_\str$, $Q=Q_Z$. Write $\mathbf g_j$ for the vector of the vertex mutated at step $j$ of $\musq_+\musq_0$. Each step has argument $M(Q\mathbf g_j)$ of $\phi$-degree $1$. By \cref{lem:gaps}, $\mathbf g_j$ is the sum of the initial basis vectors of the gaps between the two swapped symbols in their initial row (since successive differences telescope). The first interchange in row $\str$ swaps the last symbol of $\mathbf m_{i_1}$ with the first of $\mathbf w_{i_l}$ (occurring in $\musq_0$ when $l=1$), across the single gap $k$, so its argument is $M(Qe_k)$. Every other step in $\musq_+\musq_0$ crosses at least one gap $a\ne k$, so $\ell(u):=\sum_{a\ne k}(Q^{-1}u)_a$ vanishes on $Qe_k$ and is strictly positive on every other argument exponent. Moreover, all earlier steps occur in other rows, during which the vector at $k$ remains $e_k$ by \cref{lem:gaps}. Since the positive-sign update would add $[\mathbf g_j\T Qe_k]_+\mathbf g_j$ to it, we must have $\mathbf g_j\T Qe_k\le 0$, i.e.\ $(Q\mathbf g_j)_k\ge 0$. \cref{lem:gap} therefore gives $f\in\mu_k^*(\Tor_{\mu_k\Sigma_Z})$. Together with \cref{prop:matrix-double}(a) and \cref{eq:upperbound}, this proves the theorem.
    \end{proof}

    \subsection{The braid group action}\label{ssec:matrix-braid}
    We now study the restriction of $\musq_\Gam^*$ to the two copies of $\Hq$. To obtain a braid group action on the skew fields $\Frac(\Hq^{\otimes r})$, we must show that this automorphism preserves $\Frac(\Hq\otimes\Hq)$ and acts on each tensor factor by $P\circ\Ad(\RG)$. We verify the braid relation on three tensor factors before restricting to this skew field.

    Let $\mathscr D_\Gam\subseteq\Frac\Tor_Z$ be the division subring generated by $\iota_\Gam^{(2)}(\Hq\otimes\Hq)$, which coincides with the division subring generated by $\iota_\Gam^{(2)}(\Bcart\otimes\Bcart)$ by \cref{prop:field} and is identified with $\Frac(\Hq\otimes\Hq)$ by \cref{lem:torus-ore}. On tuples of tensor weights define
    \begin{equation}\label{eq:gs}
        g_r=3\phi_1^{(r)}+\phi_3^{(r)},\quad r=2,3,
    \end{equation}
    using \cref{eq:phi-forms}. These forms are integral on root lattice weights and induce rational gradings on the exponent lattices via $\mathrm{wt}_D$ in each copy (applying $\Theta_0$ first in the double seed).
    Since $P_\Gam\subseteq\LK$, the lattice $\Lambda'$ of \cref{def:twisted-double} equals $\Lphys+\kmap_1\LK+\kmap_2\LK$, and it is $W_{\mathcal A}$-stable by \cref{lem:Shat,lem:replay}. Set $\mathscr F=\mathscr J\mathscr B\mathsf W(\mathscr J)^{-1}$.
    \begin{proposition}\label{prop:graded-braid}
        \begin{enumerate}[\normalfont(a)]
            \item Every signed argument of $\musq_\Gam$ has positive integer $g_2$-degree, so $\mathscr F^{\pm 1}\in\Tor^{g_2}(\Lambda')$. The isomorphism
            \[\Ad(\mathscr F)\circ\mathsf W:\mathcal K^{g_2\circ W_{\mathcal A}}(\Lambda')\xrightarrow{\sim}\mathcal K^{g_2}(\Lambda')\]
            agrees degree by degree with $P\circ\Ad(\RG)$ on the images of $\Uq\otimes 1$ and $1\otimes\Uq$ under $\iota_\Gam^{(2)}$. Its restriction to $\Frac\Tor_Z$ is $\musq_\Gam^*$.
            \item In the coordinates of $\Tor(\Lambda_*,\Omega_D)^{\otimes 2}$ given by $\Phi_{\Theta_0}$ of \cref{eq:common-product-cover}, acting on the first two or the last two factors of a triple tensor product gives the operators $\Ad(\mathscr F_i)\circ W_i$ ($i=1,2$), where $W_1=\mathsf S_\mu^{12}P_{12}$, $W_2=\mathsf S_\mu^{23}P_{23}$ ($\mu=\omega+c-c\T=\omega+2s$). Both three-strand words have the same monomial part $W_3=W_1W_2W_1=W_2W_1W_2=\mathsf S_\mu^{12}\mathsf S_\mu^{13}\mathsf S_\mu^{23}P_{13}$, every signed argument in either word has positive integer $g_3$-degree, and the two total conjugating products coincide in $\Tor^{g_3}$ (on a common finite cover of $\Lambda_D^{\oplus 3}$):
            \begin{equation}\label{eq:YB-series}
                \mathscr F_1 W_1(\mathscr F_2)(W_1W_2)(\mathscr F_1)=\mathscr F_2 W_2(\mathscr F_1)(W_2W_1)(\mathscr F_2).
            \end{equation}
        \end{enumerate}
    \end{proposition}
    \begin{proof}
        For $r=2,3$, consider a signed argument in tensor factors $a$ and $b$, with $1\le a<b\le r$. By \cref{lem:gaps} and \cref{lem:replay}, its weights in copies $(a,b)$ are $(-e_i,e_{\gamma^m(i)})$ for $\musq_+$ ($m\ge 1$) and $\musq_0$ ($m=0$), and $(e_{\gamma^m(i)},-e_i)$ for $\pi_\Gam(\operatorname{rev}\musq_+)$ ($m\ge 1$). Since $d_{\gamma^m(i)}-d_i=m$ and Cartan shears preserve weights, the three forms $\phi^{(r)}=(\phi_1^{(r)},\phi_2^{(r)},\phi_3^{(r)})$ take the values
        \begin{equation}\label{eq:deg-table}
            \begin{array}{c|ccc}
                & \musq_+ & \musq_0 & \pi_\Gam(\operatorname{rev}\musq_+)\\ \hline
                \phi^{(r)} & (m,0,b-a) & (0,0,b-a) & (m,0,a-b)
            \end{array}
        \end{equation}
        with $m\ge 1$ in the outer columns. Because $b-a\in\{1,2\}$, we get $g_r=3\phi_1^{(r)}+\phi_3^{(r)}\ge 1$ in every entry.

        (a) For an argument $M(y)$ of $\musq_0$, we have $g_2(y)=1$ and $g_2(W_{\mathcal A}y)=-1$ since $\mathsf W$ interchanges the weights $(-e_i,e_i)$. We therefore use the grading $g_2\circ W_{\mathcal A}$ on the source. The lattice automorphism $W_{\mathcal A}$ carries $\ker(g_2\circ W_{\mathcal A})$ onto $\ker g_2$ and preserves degrees between the two gradings, so $\mathsf W$ identifies the coefficient skew fields and the corresponding Laurent series fields of \cref{def:graded-series}. Each dilogarithm argument has positive $g_2$-degree, so $\mathscr F^{\pm 1}\in\Tor^{g_2}(\Lambda')$ and conjugation by $\mathscr F$ is an automorphism of the target field. On $\Frac\Tor_Z$, each factor $\Ad\Psi_q(Y_t)^{\sigma_t}$ acts rationally via \cref{eq:AdPsi}, matching conjugation in $\mathcal K^{g_2}(\Lambda')$. \cref{thm:braidcluster} therefore shows $\Ad(\mathscr F)\circ\mathsf W$ restricts to $\musq_\Gam^*$ on $\Frac\Tor_Z$. Writing $\mu=\omega+2s$, \cref{thm:braidcluster} gives $\mathsf S_\mu\circ P=P\circ\mathsf S_{\omega-2s}=\mathsf W$ on $\Uq\otimes\Uq$. Moving Cartan factors to the right in $\RG_{21}=\JG^{-1}\R_{21}\JG^{21}$ (using $\R_{21}=\bar\R_{21}q^{-\omega}$ and $\JG=q^cJ_*^{-1}$) gives
        \[\RG_{21}=J_*\cdot\Ad(q^{-c})(\bar\R_{21})\cdot\Ad(q^{-\mu})\left((J_*^{21})^{-1}\right)\cdot q^{-\mu}.\]
        The three factors preceding $q^{-\mu}$ map via \cref{prop:twist} to $\mathscr J$, $\mathscr B$, and $\mathsf S_\mu(P(\mathscr J))^{-1}=\mathsf W(\mathscr J)^{-1}$, while $\Ad(q^{-\mu})P$ acts as $\mathsf W$. Since every root factor has a dilogarithm argument of positive $g_2$-degree and $\hbar$-adic valuation at least $2$, \cref{lem:hbar-series}(b) and~(c) identify $\Ad(\mathscr F)\mathsf W(x)$ with $P(\RG x(\RG)^{-1})=\RG_{21}P(x)(\RG_{21})^{-1}$ degree by degree in $\Tor^{g_2}(\Lambda')$.

        (b) Since $\Phi_{\Theta_0}\circ\iota_\Gam^{(2)}=\iota_\Gam^{\otimes 2}$, we can work with pairs of exponent vectors in $\Q^{t_D}\oplus\Q^{t_D}$. In these coordinates the monomial part of the crossing acts by $\Theta_0 W_{\mathcal A}\Theta_0^{-1}$. The shears $\mathsf S_\mu^{ab}$ add weight-determined combinations of $D\kmap(e_i)$ and preserve weights, so they commute with one another and are permuted by copy permutations, yielding $W_1W_2W_1=W_2W_1W_2=W_3$. Moving the monomial maps right places the three factors on pairs $(12,13,23)$ for $121$ and $(23,13,12)$ for $212$, so every argument has $g_3$-degree $\ge 1$ by \cref{eq:deg-table}. Regrouping by \cref{prop:twist} yields the images of $\RG_{21}\RG_{31}\RG_{32}$ and $\RG_{32}\RG_{31}\RG_{21}$ with their common right Cartan factor removed. Since $\RG$ satisfies the Yang-Baxter equation, \cref{lem:hbar-series}(b) and~(c) with $g=g_3$ yield \cref{eq:YB-series}.
    \end{proof}
    \begin{lemma}\label{lem:descend}
        Let $T$ be a quantum torus with an integral grading, $E=\Frac T$, and $D'\subseteq E$ a division subring containing $\F$. If $f=\sum_{j\ge j_0}f_j$ is a graded Laurent series with homogeneous $f_j\in T\cap D'$ for all $j$, and $f\in E$ inside the graded series field of \cref{def:graded-series}, then $f\in D'$.
    \end{lemma}
    \begin{proof}
        Write $fb=a$ with $a,b\in T$, $b\ne 0$. Introduce a central indeterminate $z$ and write $a(z)=\sum a_jz^j$, $b(z)=\sum b_jz^j$, $f(z)=\sum f_jz^j$, so $f(z)b(z)=a(z)$ in $E((z))$. On the finite-dimensional left $D'$-vector space spanned by the coefficients of $a(z),b(z)$, choose a left $D'$-linear functional $\lambda$ with $\lambda(b(1))\ne 0$. Applying $\lambda$ coefficientwise yields $f(z)\lambda(b(z))=\lambda(a(z))$, whence $a(z)b(z)^{-1}=\lambda(a(z))\lambda(b(z))^{-1}$ in $E(z)\hookrightarrow E((z))$. Since both denominators are nonzero at $z=1$, expanding in $E((z-1))$ and taking constant terms gives $ab^{-1}=\lambda(a(1))\lambda(b(1))^{-1}\in D'$.
    \end{proof}
    \begin{theorem}\label{thm:braid-descent}
        The automorphism $\musq_\Gam^*$ of $\Frac\Tor_Z$ restricts to an automorphism of $\mathscr D_\Gam=\Frac(\Hq\otimes\Hq)$, acting on both copies as $P\circ\Ad(\RG)$. Its actions on adjacent tensor factors generate a braid group action on $\Frac(\Hq^{\otimes r})$ for every $r\ge 2$.
    \end{theorem}
    \begin{proof}
        By \cref{thm:braidcluster}, $\musq_\Gam^*=\Ad(\mathscr J)\circ\Ad(\mathscr B)\circ\mathsf W\circ\Ad(\mathscr J)^{-1}$. Rescale $\phi$ to an integral grading of $\Lambda_Z$. Conjugation by $\mathscr J^{\pm 1}$ and $\mathscr B^{\pm 1}$ preserves $\Frac\Tor_Z$ by \cref{eq:AdPsi}, and by \cref{prop:twist} and \cref{lem:cartan-components}, every homogeneous component of $\mathscr J^{\pm 1}$ and $\mathscr B^{\pm 1}$ lies in $\Bcart\otimes\Bcart\subseteq\mathscr D_\Gam$. Thus conjugating any homogeneous generator of $\Bcart\otimes 1$ or $1\otimes\Bcart$ produces a rational series with every coefficient in $\mathscr D_\Gam$, so \cref{lem:descend} places the result in $\mathscr D_\Gam$ (in both directions). Meanwhile, $\mathsf W=P\mathsf S_{\omega-2s}$ swaps the copies and adds Cartan exponents determined by $(\omega-2s)A=2\omega p$ and $(\omega+2s)A=2\omega p\T$, which lie in $\Lzero$ on integral weights, so $\mathsf W^{\pm 1}$ preserves $\Bcart\otimes\Bcart$. This proves $\musq_\Gam^*$ restricts to an automorphism of $\mathscr D_\Gam$, acting as $P\circ\Ad(\RG)$ by \cref{prop:graded-braid}(a).

        For $r\ge 2$, clearing denominators in any two adjacent tensor factors embeds $\Frac(\Hq\otimes\Hq)\otimes\Hq^{\otimes(r-2)}$ into $\Frac(\Hq^{\otimes r})$ as a subring generating the whole skew field. Each adjacent crossing therefore extends uniquely by the identity on the other factors and Ore localization, and disjoint crossings commute.

        For the braid relation on three copies, both $W_i$ preserve $\Bcart^{\otimes 3}$ and satisfy $W_1W_2W_1=W_2W_1W_2$, while the conjugating products satisfy \cref{eq:YB-series} in $\Tor^{g_3}$. To verify compatibility with rational composition, let $V$ be any preceding product of $W_i$'s. For any generator $x$ in the tensor copies of $\Bcart$, the two-copy result and \cref{lem:torus-ore} give $\Ad(\mathscr F_j)(x)=ab^{-1}$ with $a,b\in\Bcart^{\otimes 3}$, $b\ne 0$, i.e.\ $\mathscr F_j x \mathscr F_j^{-1}b=a$ in $\Tor^{g_3}$. Applying $V$ termwise (every transported argument stays of positive $g_3$-degree by \cref{eq:deg-table}) identifies conjugation by $V(\mathscr F_j)$ with the transported rational map on $V(x)$, hence on $\Frac(\Hq^{\otimes 3})$. Combining all three factors via \cref{eq:YB-series} proves the braid relation on $\Frac(\Hq^{\otimes 3})$.
    \end{proof}
    \begin{proof}[Proof of \cref{main:matrix}]
        Part~(a) follows from \cref{prop:matrix-coalgebra,prop:finite-part}. Part~(b) follows from \cref{prop:field,prop:cartan-grading,prop:unnormalized}. Part~(c) follows from \cref{thm:formula}, \cref{prop:matrix-disk}, and \cref{thm:seams}. Part~(d) follows from \cref{prop:graded-braid}(a) and \cref{thm:braid-descent}.
    \end{proof}

    \section{The passage to completions}\label{sec:completions}
    We now return from the Cartan extension $\Uq$ to $U=U_q(\sll_N)$, whose image requires only the canonical finite-index covers $\Ldisk$ and $\Lphys$ of \cref{eq:physical-lattice}. For a nontrivial triple, even a finite monomial cover does not suffice to make all the twisted coproducts rational. We shall instead use the arguments of the quantum dilogarithms in $\musq_\Gam$ to determine which infinite sums to allow.

    \subsection{Extending quantum mutations}\label{ssec:cone-tori}
    For $f=\sum_{u\in L}a_uM(u)$ write $\supp f=\{u:a_u\ne 0\}$. Let $C\subset L\otimes\Rr$ be a pointed rational polyhedral cone (containing no line), generated by nonzero lattice vectors $p_1,\dots,p_r$ (allowing $C=\{0\}$). Set $\Pi=\sum_{i=1}^r\Z_{\ge 0}p_i$,
    \[A_\Pi=\bigoplus_{p\in\Pi}\F M(p),\quad I_\Pi=\bigoplus_{0\ne p\in\Pi}\F M(p),\quad \widehat A_\Pi=\varprojlim_{a\ge 1}A_\Pi/I_\Pi^a .\]
    For $C\ne\{0\}$, choosing an integral grading positive on $p_1,\dots,p_r$ (with minimum $\delta$ and maximum $\delta'$) shows that $I_\Pi^a$ contains all monomials of degree $>(a-1)\delta'$ and none below $a\delta$, so $\widehat A_\Pi$ consists of all formal series supported in $\Pi$ (with $\widehat A_\Pi=\F$ when $C=\{0\}$). Allowing finitely many lattice translates defines
    \begin{equation}\label{eq:cone-ring}
        R_C(L)=\sum_{t\in L}M(t)\widehat A_\Pi .
    \end{equation}
    Because every $u=\sum a_ip_i\in C\cap L$ ($a_i\ge 0$) leaves a remainder $u-\sum\lfloor a_i\rfloor p_i$ in a bounded subset of $L$, finitely many translates of $\Pi$ cover $C\cap L$, so $R_C(L)$ depends only on $C$ (recovering the formal Laurent series ring of Davison and Mandel \cite{DM} over $\F$).

    For an injective homomorphism $w: L\to\Rr$, the \textit{Novikov skew field} $\Nov_w(L)$ \cite{Kielak} consists of all formal series $f$ satisfying
    \begin{equation}\label{eq:novikov}
        \#\{u\in\supp f:w(u)\le b\}<\infty\quad\text{for every }b\in\Rr .
    \end{equation}
    Its valuation $v_w(f)=\min_{u\in\supp f}w(u)$ makes $\Nov_w(L)$ a complete valued skew field (factoring out the unique least term reduces inversion to a geometric series $(1+g)^{-1}$ with $v_w(g)>0$), in which $\Tor(L)$ is dense. If $w$ is positive on $C\setminus\{0\}$ (for instance, a generic small perturbation of a positive grading), then $R_C(L)\subseteq\Nov_w(L)$.
    \begin{theorem}\label{thm:cone-universal}
        The ring $R_C(L)$ is a left and right noetherian domain, hence an Ore domain with skew field of fractions $\mathcal K_C(L)=\Frac R_C(L)$. Suppose $\Omega$ is nondegenerate, and let $B$ be a skew field over $\F$ complete for a valuation $v: B\to\Rr\cup\{\infty\}$ with $v(\F^\times)=0$. Then restriction to $\Tor(L)$ gives a bijection between:
        \begin{enumerate}[\normalfont(a)]
            \item $\F$-algebra homomorphisms $\mathcal K_C(L)\to B$ whose restriction to $\widehat A_\Pi$ is continuous for the $I_\Pi$-adic topology, and
            \item $\F$-algebra homomorphisms $f:\Tor(L)\to B$ satisfying $v(f(M(p_i)))>0$ for $1\le i\le r$.
        \end{enumerate}
        For every injective $w$ positive on $C\setminus\{0\}$, $\mathcal K_C(L)$ embeds densely into $\Nov_w(L)$.
    \end{theorem}
    \begin{proof}
        Embedding into $\Nov_w(L)$ shows $R_C(L)$ is a domain. Since $A_\Pi$ is a quotient of a quantum polynomial algebra via $x_i\mapsto M(p_i)$, it is left and right noetherian. The degree filtration on $\widehat A_\Pi$ has associated graded ring $A_\Pi$, so lifting generators of graded ideals by successive cancellation proves $\widehat A_\Pi$ is left and right noetherian. For a basis $\epsilon_1,\dots,\epsilon_\ell$ of $L$, iteratively adjoining skew Laurent variables $Z_1^{\pm 1},\dots,Z_\ell^{\pm 1}$ acting by $\Ad M(\epsilon_j)$ on $\widehat A_\Pi$ (with $Z_jZ_i=q^{2\Omega(\epsilon_j,\epsilon_i)}Z_iZ_j$) yields a noetherian ring surjecting onto $R_C(L)$ via $Z_j\mapsto M(\epsilon_j)$ by \cref{eq:cone-ring}, proving the Ore assertion.

        Given $f$ as in (b), the additive map $w_f(u)=v(f(M(u)))$ is positive on $p_1,\dots,p_r$, so every series in $R_C(L)$ has only finitely many terms below any $w_f$-bound. Termwise evaluation defines a homomorphism $R_C(L)\to B$, continuous on $\widehat A_\Pi$. To check injectivity, let $u_1,\dots,u_s$ be the minimal $w_f$-value exponents of a nonzero series. Nondegeneracy of $\Omega$ provides $b\in L$ with $\Omega(b,u_j)$ pairwise distinct, so polynomial interpolation in $\Ad M(b)$ isolates the $u_1$-term among the least terms. The interpolated series then has a unique least-valuation term, so its image is nonzero by the valuation inequality; hence the original series has nonzero image as well. Ore localization extends $f$ to $\mathcal K_C(L)$. Conversely, continuity sends $M(p_i)^a\to 0$, forcing (b). Density of $A_\Pi$ in $\widehat A_\Pi$, \cref{eq:cone-ring}, and localization give uniqueness. Finally, $\Tor(L)\subseteq\mathcal K_C(L)$ is dense in $\Nov_w(L)$.
    \end{proof}
    \begin{proposition}\label{prop:physical-lattice}
        Let $w$ be an injective linear form on a finite monomial cover $\widetilde\Lambda\supseteq\Lphys$. Any closed division subring $E\subseteq\Nov_w(\widetilde\Lambda)$ containing $\Frac\Tor(\Lambda_Z)$ equals $\Nov_w(L_E)$ where $L_E=\{u\in\widetilde\Lambda:M(u)\in E\}$. In particular, the smallest closed division subring of $\Nov_w(\widetilde\Lambda)$ containing $\Frac\Tor_Z$, $U_L$, and $U_R$ is $\Nov_w(\Lphys)$, a free left and right module of rank $[\Lphys:\Lambda_Z]$ over $\Nov_w(\Lambda_Z)$.
    \end{proposition}
    \begin{proof}
        For $f\in E$, any term $a_uM(u)$ of $f$, and any bound $\beta\in\Rr$, the interpolation argument of \cref{prop:physical-lattice-alg} (choosing $b\in\Lambda_Z$ so that $M(b)\in E$) applied to the finitely many exponents of $f$ of $w$-value $\le\beta$ produces an element of $E$ differing from $a_uM(u)$ by a series of value $>\beta$. Since $E$ is closed, $M(u)\in E$, so $L_E$ is a lattice containing all supports in $E$, and density of $\Tor(L_E)$ gives $E=\Nov_w(L_E)$. The second statement now follows from \cref{prop:physical-lattice-alg} (with coset representatives of $\Lphys/\Lambda_Z$ giving left and right bases).
    \end{proof}

    We can now extend a single mutation. To compare two sequences giving the same quantum mutation, we shall work in a common skew field of Mal'cev-Neumann series.
    Let $\prec$ be a lexicographic additive total order on $\Lambda$ determined by linear forms $\phi_1,\dots,\phi_r:\Lambda\to\Q$ with trivial common kernel, so $u\prec v$ if and only if $\phi_j(v-u)>0$ at the first index where they differ, and $u$ is \textit{positive} if $0\prec u$. The \textit{Mal'cev-Neumann skew field} $\MN_\prec(\Lambda,\Omega)$ consists of formal sums $\sum_u c_uM(u)$ with well-ordered support \cite{Mal,Neu}. Induction on $r$ via skew Laurent series in the first nonzero form shows $\Tor\subseteq\Frac\Tor\subseteq\MN_\prec$. A family $(x_\alpha)$ is \textit{summable} if the union of its supports is well ordered and every exponent appears in finitely many supports. If every exponent of $x$ is positive, $(x^m)_{m\ge 0}$ is summable, so $\Psi_q(x)^{\pm 1}\in\MN_\prec$.
    \begin{lemma}\label{lem:comparison}
        Let $\prec$ be a lexicographic order and $g$ a rational linear form on $\Lambda$. If $y_1,\dots,y_r\in\Lambda$ satisfy $0\prec y_t$ and $g(y_t)>0$, and $C=\sum_t\Rr_{\ge 0}y_t$, then $R_C(\Lambda)$ is a common subring of $\Tor^g$ and $\MN_\prec(\Lambda,\Omega)$ containing $\Tor$ and $\Psi_q(M(y_t))^{\pm 1}$.
    \end{lemma}
    \begin{proof}
        Putting $\Pi=\sum_t\Z_{\ge 0}y_t$ and $\epsilon=\min_t g(y_t)>0$, $g(\sum n_ty_t)\le k$ bounds $\sum n_t\le k/\epsilon$ (proving membership in $\Tor^g$), while positivity for $\prec$ and Dickson's lemma exclude infinite strictly decreasing chains in $\Pi$ (proving well-orderedness in $\MN_\prec$). Both properties persist under finite unions of translates and addition $(a+\Pi)+(b+\Pi)\subseteq a+b+\Pi$.
    \end{proof}
    \begin{proposition}\label{prop:cone-mutation}
        Let $k$ be a mutable vertex of a seed $\Sigma=(Q,Q^{-1})$, $\sigma\in\{1,-1\}$, $S=E_{k,\sigma}(Q)\T$, $y=\sigma Qe_k$, and $L\supseteq\Z^t$ a finite monomial cover.
        \begin{enumerate}[\normalfont(a)]
            \item For any pointed rational polyhedral cone $C\subset L\otimes\Rr$ with $y\in C$, the map
            \[\widehat\mu_k^*=\Ad\left(\Psi_q(M(y))^\sigma\right)\circ\tau_{k,\sigma}: R_{S^{-1}C}(S^{-1}L)\to R_C(L),\quad \tau_{k,\sigma}(M'(u))=M(Su),\]
            is a ring isomorphism whose extension $\mathcal K_{S^{-1}C}(S^{-1}L)\to\mathcal K_C(L)$ extends $\mu_k^*$, compatible with cone inclusions $C\subseteq C'$. For any injective $w$ positive on $C\setminus\{0\}$, $\widehat\mu_k^*$ extends to an isometry $\Nov_{w\circ S}(S^{-1}L)\to\Nov_w(L)$.
            \item For any lexicographic order $\prec$ with $0\prec y$ and pullback order $u\prec'v\iff Su\prec Sv$, the same formula defines the unique isomorphism $\widehat\mu_k^*:\MN_{\prec'}(S^{-1}L)\to\MN_\prec(L)$ extending $\mu_k^*$, commuting with summable sums, and sending each $M'(u)$ to a series with leading term $M(Su)$.
            \item For any mutation sequence starting at $\Sigma$, the composite of these isomorphisms with target $R_C(L)$ is defined whenever $C$ contains the exponents of all signed arguments of the sequence. If two sequences have the same composite quantum mutation, their composites with target $R_C(L)$ (or $\MN_\prec$) coincide whenever $C$ contains the signed arguments of both sequences (or all are $\prec$-positive).
        \end{enumerate}
    \end{proposition}
    \begin{proof}
        (a) Clearly $\tau_{k,\sigma}$ identifies the source and target cone rings. Since $y\in C$, $\Psi_q(M(y))^{\pm 1}\in\widehat A_{C\cap L}$ have constant term $1$, so conjugation preserves $R_C(L)$ and $v_w$, restricting to $\mu_k^*$ by \cref{lem:sequence}. For a mutation sequence with $\sigma_jQL_{j-1}e_{k_j}\in C$, pulling $C$ back through the first $j-1$ monomial maps yields a cone containing the $j$-th argument exponent, defining the composite.

        (b) and (c) Uniqueness on a finite cover follows from a single argument for both $\prec$ and any injective $w$ positive on $C\setminus\{0\}$: suppose two extensions $\varphi,\varphi'$ agree on $\Z^t$ and send every $M'(u)$ to a series with the same leading (or lowest $w$-value) term $M(v)$ (determined by the composite monomial map $S'$). Choosing $l\ge 1$ with $lu\in\Z^t$, $a=\varphi(M'(u))$ and $b=\varphi'(M'(u))$ satisfy $a^l=b^l$. If $a\ne b$ and $cM(v+z)$ (with $0\prec z$, or $w(z)>0$) is the minimal term of $a-b$, then the minimal term of $a^l-b^l=\sum_{j=0}^{l-1}a^j(a-b)b^{l-1-j}$ is $c\left(\sum_{j=0}^{l-1}q^{(2j-l+1)\Omega(v,z)}\right)M(lv+z)\ne 0$ (the parenthesized $q$-integer being nonzero in $\F$), a contradiction. Summable summation (or continuity in $\Nov_{w\circ S'}$) then forces $\varphi=\varphi'$.
    \end{proof}

    \subsection{\texorpdfstring{The completed coproduct and braiding}{The completed coproduct and braiding}}\label{ssec:orders}
    We apply the preceding construction first to $\musq_+$ and then to the full sequence $\musq_\Gam$. This gives the twisted coproduct and the braiding on $U$. For coassociativity and the braid relation we need a single cone in which we can compare the two iterated coproducts as well as the two braid words.

    Let $\delta_{\mathrm{SS}}=\iota_\Gam^{(2)}\circ\Delta: U\to\Tor(\Lphys)$ and let $r_+=|\musq_+|$. Write $\mathscr J=\Psi_q(Y_1)\cdots\Psi_q(Y_{r_+})$ for the product of the dilogarithms of $\musq_+$. Define for $x\in U$
    \begin{equation}\label{eq:deltahat}
        \widehat\delta_\Gam(x)=\mathscr J\mathsf S_c(\delta_{\mathrm{SS}}(x))\mathscr J^{-1}.
    \end{equation}
    Writing $E_i^{(a)},F_i^{(a)},K_{(a)}^v$ for the images in tensor factor $a\in\{1,2\}$ and $h_i=cAe_i$, $\widetilde h_i=c\T Ae_i$, we obtain from \cref{eq:deltahat}
    \begin{equation}\label{eq:twisted-chevalley}
        \begin{aligned}
            \widehat\delta_\Gam(E_i)&=\Ad_{\mathscr J}\left(E_i^{(1)}K_{(2)}^{-\widetilde h_i}+K_{(1)}^{e_i-h_i}E_i^{(2)}\right),\\
            \widehat\delta_\Gam(F_i)&=\Ad_{\mathscr J}\left(F_i^{(1)}K_{(2)}^{-e_i+\widetilde h_i}+K_{(1)}^{h_i}F_i^{(2)}\right),\quad
            \widehat\delta_\Gam(K_i^{\pm 1})=\Ad_{\mathscr J}\left(K_{(1)}^{\pm e_i}K_{(2)}^{\pm e_i}\right),
        \end{aligned}
    \end{equation}
    whose unconjugated arguments lie in $\Tor(\Lphys)$ by \cref{eq:physical-lattice}.

    Since $\Psi_q(z)=1+qz/(q^2-1)+O(z^2)$ and the $r_+$ steps of $\musq_+$ have distinct prefix pairs (hence distinct exponents $y_t=Q_Z\mathbf g_t=\widehat D(\bfm_i^v,\bfw_j^u)$ by injectivity of $\widehat D$), the degree $1$ term of $\mathscr J$ is $\mathscr J[1]=\frac{q}{q^2-1}\sum_{t=1}^{r_+} M(y_t)$. Set
    \begin{equation}\label{eq:twist-cone}
        Y_\Gam=\supp\mathscr J[1]=\{y_1,\dots,y_{r_+}\},\quad \Pi_\Gam=\sum_{y\in Y_\Gam}\Z_{\ge 0}y,\quad C_\Gam=\sum_{y\in Y_\Gam}\Rr_{\ge 0}y .
    \end{equation}
    Because $\phi(y_t)=1$ for all $t$, $C_\Gam$ is pointed and $\mathscr J^{\pm 1}\in\widehat A_{\Pi_\Gam}\subseteq R_{C_\Gam}(\Lphys)$.

    Define $\Cbr\subset\Lambda_Z\otimes\Rr$ to be the cone spanned by the exponents of all signed arguments of $\musq_\Gam$, namely $\widehat D(\bfm_i^v,\bfw_j^u)$ for $\musq_+\musq_0$ and $W_{\mathcal A}Q_Z\mathbf g_t$ for $\pi_\Gam(\operatorname{rev}\musq_+)$. Put $L_3=\Ldisk^{\oplus 3}$. In $L_3\otimes\Rr$, let $C_{121}$ and $C_{212}$ be the cones spanned by the signed-argument exponents of the two three-strand braid words in \cref{prop:graded-braid}(b), and let $C_3\subset L_3\otimes\Rr$ be the cone spanned by $C_{121}$, $C_{212}$, and the supports under $\iota_\Gam^{\otimes 3}$ of $Y\otimes 1$, $1\otimes Y$, $\mathsf S_c^{12}((\Delta\otimes\id)Y)$, and $\mathsf S_c^{23}((\id\otimes\Delta)Y)$ for $Y=Y_{m,\alpha}$ with $1\le m\le h$ and $\alpha\in\Phi_m^+$.

    For $r=1,2,3$, let $\prec_r$ be the lexicographic order on $(\Q^{t_D})^r$ given by $\phi_1^{(r)},\phi_2^{(r)},\phi_3^{(r)}$ from \cref{eq:phi-forms} followed by the coordinates of $u_1,\dots,u_r$, and define $u\prec_Z u'$ on $\Q^{2t_D}$ by $\Theta_0u\prec_2\Theta_0u'$. Write $\MN_r,\MN_Z$ for the corresponding Mal'cev-Neumann skew fields, where $\prec_r$ restricts to $\prec_t$ on any $t$ consecutive copies.
    \begin{lemma}\label{lem:three-cones}
        The cones $\Cbr$ and $C_3$ are pointed rational polyhedral cones, with generators in $\Lambda_Z$ and $L_3=\Ldisk^{\oplus 3}$ respectively. Every generator is positive for $\prec_Z$ and $g_2$ (respectively, $\prec_3$ and $g_3$). Moreover, there exist injective linear forms $w_r$ on $(\Q^{t_D})^r$ ($r=1,2,3$) such that $u\mapsto w_2(\Theta_0u)$ is positive on $\Cbr\setminus\{0\}$, $w_3$ is positive on $C_3\setminus\{0\}$, and the restriction of $w_r$ to copies $a+1,\dots,a+t$ is a positive multiple of $w_t$.
    \end{lemma}
    \begin{proof}
        Integrality for $\Cbr$ follows from \cref{lem:gaps,lem:replay}. For $C_3$, let $\Uq_\Gam$ be generated by $U$ and $K^v$ ($v\in P_\Gam$). Then $\Delta$ preserves $\Uq_\Gam$ and $\iota_\Gam(\Uq_\Gam)\subseteq\Tor(\Ldisk)$. By \cref{lem:cartan-components}, each $Y_{m,\alpha}$ is a scalar multiple of $F_\alpha K^{-cA\alpha}\otimes\gamma^m(E_\alpha)K^{c\T A\gamma^m(\alpha)}\in\Uq_\Gam\otimes\Uq_\Gam$, and on integral weights $\mathsf S_B$ adds shifts in $P_\Gam$ for $B\in\{c,c\T,\omega\pm(c-c\T)\}$ (since $\omega A=I$). This puts all coproduct generators in $L_3$, while the braid-word generators lie in $L_3$ by \cref{prop:integral} and \cref{lem:replay}.

        For $r=2,3$, \cref{eq:deg-table} shows that every braid generator on $r$ copies has $\phi_2^{(r)}=0$, $\phi_1^{(r)}\ge 0$, and $\phi_3^{(r)}>0$ whenever $\phi_1^{(r)}=0$ (hence positive for $\prec_r$ and $g_r$). Each $Y_{m,\alpha}$ has weights $(-\alpha,\gamma^m(\alpha))$, giving $(\phi_1^{(r)},\phi_2^{(r)})=(m\hgt(\alpha),0)$ with $m\hgt(\alpha)\ge 1$, unchanged by $\Delta$ in either factor (and $\phi_3^{(3)}\ge\hgt(\alpha)>0$ on all four coproduct types).

        To construct $w_r$, write $d(u)=\sum_i d_i\mathrm{wt}_D(u)_i$, $h(u)=\sum_i\mathrm{wt}_D(u)_i$, and for real $z$ and integer $b$ put
        \[\ell_z(u)=d(u)+b h(u)+\sum_{j=1}^{t_D}z^{4j}u_j,\quad w_r(u_1,\dots,u_r)=\sum_{a=1}^r(1+z)^{a-1}\ell_z(u_a).\]
        On every generator of $\Theta_0\Cbr$ or $C_3$, the constant term of $w_r$ is $\phi_1^{(r)}$ (since $\phi_2^{(r)}=0$), and where $\phi_1^{(r)}=0$ we have $\phi_3^{(r)}>0$, with $z$-derivative at $0$ equal to $\sum_a(a-1)d(u_a)+b\phi_3^{(r)}$, which becomes positive for sufficiently large $b$. Picking a sufficiently small positive transcendental $z$ makes $w_r$ strictly positive on all finitely many generators (proving pointedness) and injective on $(\Q^{t_D})^r$ (since the terms of degree $4j,\dots,4j+r-1$ are $z^{4j}\sum_a(1+z)^{a-1}u_{aj}$, while $d(u_a)$ and $h(u_a)$ contribute only to $z$-degrees $\le 2$, and $1,1+z,(1+z)^2$ are linearly independent). Restricting to copies $a+1,\dots,a+t$ yields $(1+z)^a w_t$.
    \end{proof}
    Write $\tau_+$ for the monomial part of $\musq_+$ and $\widehat\mu_\rho^*$ for the extended mutation of \cref{prop:cone-mutation}.
    \begin{theorem}\label{thm:ordered-chevalley-gluing}
        For the Cartan datum of \cref{lem:cartan}:
        \begin{enumerate}[\normalfont(a)]
            \item $\widehat\delta_\Gam: U\to R_{C_\Gam}(\Lphys)$ is an injective homomorphism equal to $\iota_\Gam^{(2)}\circ\Delta^\Gam$.
            \item $\widehat\delta_\Gam=\widehat\mu_{\musq_+}^*\circ\tau_+^{-1}\circ\mathsf S_c\circ\delta_{\mathrm{SS}}$. Every $\widehat\delta_\Gam(x)$ ($x\in U$) pulls back from a Laurent polynomial on a finite cover of $\musq_+(\Sigma_Z)$, and for any mutation sequence $\rho$ and pointed rational polyhedral cone containing $C_\Gam$ and the signed arguments of $\rho$, $(\widehat\mu_\rho^*)^{-1}\widehat\delta_\Gam$ depends only on the composite quantum mutation.
            \item For each $x\in U$, the images of the two iterated twisted coproducts under $\iota_\Gam^{\otimes 3}$ agree in $R_{C_3}(L_3)$, that is,
            \[\iota_\Gam^{\otimes 3}\left((\Delta^\Gam\otimes\id)\Delta^\Gam(x)\right)=\iota_\Gam^{\otimes 3}\left((\id\otimes\Delta^\Gam)\Delta^\Gam(x)\right)\in R_{C_3}(L_3).\]
            \item The automorphism $\musq_\Gam^*$ of $\Frac\Tor_Z$ extends to an isomorphism
            \[\widehat{\musq}_\Gam^*:\mathcal K_{W_{\mathcal A}^{-1}\Cbr}(\Lphys)\xrightarrow{\sim}\mathcal K_{\Cbr}(\Lphys),\quad \widehat{\musq}_\Gam^*=\Ad\left(\mathscr J\mathscr B\mathsf W(\mathscr J)^{-1}\right)\circ\mathsf W,\]
            coinciding with $P\circ\Ad(\RG)$ on $U_L$ and $U_R$.
        \end{enumerate}
    \end{theorem}
    \begin{proof}
        (a) By \cref{eq:twisted-chevalley,eq:twist-cone}, $\widehat\delta_\Gam(U)\subseteq R_{C_\Gam}(\Lphys)$. \cref{lem:comparison} identifies series products in $R_{C_\Gam}(\Lphys)$, $\Tor_Z^\phi$, and $\MN_Z$, so \cref{prop:twist} gives $\widehat\delta_\Gam=\iota_\Gam^{(2)}\circ\Delta^\Gam$, injective by \cref{lem:reduced}.
        (b) By \cref{prop:cone-mutation} and \cref{lem:sequence}, $\widehat\mu_{\musq_+}^*=\Ad(\mathscr J)\circ\tau_+$. Substituting into \cref{eq:deltahat} gives the formula, and \cref{prop:cone-mutation}(c) gives sequence-independence.
        (c) By \cref{lem:coassoc-U3}, the two iterated coproducts agree in $\mathcal U_3$. Apply $\iota_\Gam^{\otimes 3}$ termwise. The four conjugating factors in \cref{eq:three-disk-seed-cocycle} and their inverses have images in $R_{C_3}(L_3)$ by the definition of $C_3$, and the image of $\mathsf S_c^{12}\mathsf S_c^{13}\mathsf S_c^{23}(\Delta^{(2)}x)$ lies in $\Tor(L_3)$ by \cref{lem:three-cones}. \cref{lem:comparison} (for $\prec_3$ and $g_3$) identifies the two expansions in $R_{C_3}(L_3)$.
        (d) By \cref{lem:Shat,lem:replay}, $W_{\mathcal A}$ preserves $\Lambda_Z$ and swaps $\kmap_1,\kmap_2$, hence preserves $\Lphys$. \cref{prop:cone-mutation}(a) and \cref{thm:braidcluster} yield the isomorphism $\widehat{\musq}_\Gam^*$, while \cref{prop:graded-braid}(a) and \cref{lem:comparison} (for $\prec_Z$ and $g_2$) identify its action on $U_L,U_R$ with $P\circ\Ad(\RG)$ inside $R_{\Cbr}(\Lphys)$.
    \end{proof}

    The Laurent polynomials in \cref{thm:ordered-chevalley-gluing}(b) belong to a cover of the mutated seed. Their pullbacks need not be rational on the cover of the initial seed.
    \begin{corollary}\label{cor:not-rational}
        If $\Gamma_1\ne\varnothing$, then $\widehat\delta_\Gam(x)\notin\Frac\Tor(\Lphys)$ inside $\mathcal K_{C_\Gam}(\Lphys)$ for the witness $x$ of \cref{thm:chevalley-obstruction}.
    \end{corollary}
    \begin{proof}
        The map $\Phi_{\Theta_0}$ of \cref{eq:common-product-cover} sends each series to the series obtained by applying $\Theta_0$ to its exponents. The transported cone generators $\Theta_0y_t=(D\bfm_i^v,D\bfw_j^u)$ have $\hgt$-degree $1$ in \cref{ssec:chevalley-obstruction}, so \cref{lem:comparison} embeds $R_{\Theta_0C_\Gam}(\Lambda_*^{\oplus 2})$ into $\Tor^{\hgt}$ and $\mathcal K_{C_\Gam}(\Lphys)$ into $\mathcal K^{\hgt}$. Since $\Phi_{\Theta_0}\circ\iota_\Gam^{(2)}=\iota_\Gam^{\otimes 2}$, the image of $\widehat\delta_\Gam(x)$ is $(\iota_\Gam^{\otimes 2}\circ\Delta^\Gam)(x)$. If $\widehat\delta_\Gam(x)$ were a fraction in $\Tor(\Lphys)$, its image would lie in $\Frac(\Tor(\Lambda_*)^{\otimes 2})$, contradicting \cref{thm:chevalley-obstruction}.
    \end{proof}

    \begin{example}\label{ex:singleton-cocycle}
        For a single arrow $\Gamma_1=\{a\}$, $b=\gamma(a)$, set $u=-cAe_a$, $v=c\T Ae_b$, $f=K^uF_a$, $e=E_bK^v$, and $\beta=(c\T-c)Ae_a-e_a=(c\T-c)Ae_b+e_b$. Then $Y_{1,\alpha_a}=-f\otimes e$. Setting $L=-f_1e_2$, $R=-f_2e_3$, and $Z=-f_1K_2^\beta e_3$ in three tensor factors, one verifies $LR=RL$, $LZ=q^{-2}ZL$, and $RZ=q^{-2}ZR$, so \cref{eq:three-disk-seed-cocycle} reduces to the quantum pentagon identity
        \[\Psi_q(L)\Psi_q(R+Z)=\Psi_q(L)\Psi_q(R)\Psi_q(Z)=\Psi_q(R)\Psi_q(L+Z).\]
        For $N=3$ and $\Gam=\{1\mapsto 2\}$, expanding the middle product via \cref{prop:twist} gives $16+16+16$ monomial dilogarithms.
    \end{example}
    Using $\Phi_{\Theta_0}$ from \cref{eq:common-product-cover}, we apply the crossing of \cref{thm:ordered-chevalley-gluing}(d) to the first two or the last two tensor factors. The resulting maps $\mathcal B_1$ and $\mathcal B_2$ have monomial parts $W_1,W_2$ and conjugating products $\mathscr F_1,\mathscr F_2$ as in \cref{prop:graded-braid}(b).
    \begin{corollary}\label{cor:three-strand}
        With $L_3=\Ldisk^{\oplus 3}$ and $W_3=\mathsf S_\mu^{12}\mathsf S_\mu^{13}\mathsf S_\mu^{23}P_{13}$ ($\mu=\omega+2s$), pulling cones and lattices back at each step gives the same isomorphism for both three-strand braid words:
        \[\mathcal B=\mathcal B_1\mathcal B_2\mathcal B_1=\mathcal B_2\mathcal B_1\mathcal B_2: R_{W_3^{-1}C_3}(W_3^{-1}L_3)\xrightarrow{\sim} R_{C_3}(L_3).\]
        In particular, both words agree on $U^{\otimes 3}$ with values in $R_{C_3}(L_3)$. For any injective $w_3$ positive on $C_3\setminus\{0\}$ and finite cover $\widetilde\Lambda\supseteq L_3$, the smallest closed division subring of $\Nov_{w_3}(\widetilde\Lambda)$ containing $\Frac\Tor_D^{\otimes 3}$ and the three copies of $U$ is $\Nov_{w_3}(L_3)$, which contains both iterated coproducts and $\mathcal B(U^{\otimes 3})$.
    \end{corollary}
    \begin{proof}
        For either word $\nu=ijk\in\{121,212\}$, every factor of $\mathscr F_\nu=\mathscr F_i W_i(\mathscr F_j)(W_iW_j)(\mathscr F_k)$ is a unit of $R_{C_3}(L_3)$ by definition of $C_3$ and \cref{lem:three-cones}, so pulling back $(C_3,L_3)$ step by step defines $\mathcal B_i\mathcal B_j\mathcal B_k=\Ad(\mathscr F_\nu)\circ W_3: R_{W_3^{-1}C_3}(W_3^{-1}L_3)\xrightarrow{\sim} R_{C_3}(L_3)$. By \cref{prop:graded-braid}(b) and \cref{lem:comparison} (for $\prec_3$ and $g_3$), $\mathscr F_{121}=\mathscr F_{212}$ in $R_{C_3}(L_3)$, and $W_3$ maps $U^{\otimes 3}$ into $\Tor(L_3)$ by \cref{lem:three-cones}. The Novikov statement follows by applying the argument of \cref{prop:physical-lattice} to each of the three summands of $L_3=\Ldisk^{\oplus 3}$.
    \end{proof}
    In \cref{cor:three-strand} the domain of each crossing depends on the cone obtained from the previous step. This change of domain is essential even for the empty triple.
    \begin{proposition}\label{prop:fixed-cone}
        For $\Gamma_1=\varnothing$, the map $\mathcal B_1$ on $\Tor(L_3)$ does not extend to a ring endomorphism of $R_{C_3}(L_3)$.
    \end{proposition}
    \begin{proof}
        Choose an exponent $y\in C_3\cap L_3$ from a $\musq_0$-step on copies $1$ and $2$ (weights $(-e_i,e_i,0)$). Since $\Gamma_1=\varnothing$, $\phi=\phi_3^{(3)}$ is strictly positive on $C_3\setminus\{0\}$, with $\phi(y)=1$, $\phi(W_1y)=-1$, and $W_1y\in L_3$. Choose $d'\ge 1$ with $\phi(L_3)\subseteq(d')^{-1}\Z$. The minimum $\phi$-degree defines a valuation on $R_{C_3}(L_3)$. For $a\ge 1$ and $b>ad'$, $1+M(ay)$ has a $b$-th root in $R_{C_3}(L_3)$ by the binomial series, whereas its image under any extension of $\mathcal B_1$ to $R_{C_3}(L_3)$ would be conjugate by a unit to $1+M(aW_1y)$ of valuation $-a$, whose $b$-th root would require valuation $-a/b\notin (d')^{-1}\Z$.
    \end{proof}

    \section{Minimal support cones}\label{sec:least-cones}
    The cones in the previous section were obtained by keeping all the arguments of the quantum dilogarithms. To prove \cref{main:gluing}(d), we show that none of the corresponding extreme rays cancel when we multiply the series and apply them to $U$: the images of a few Cartan elements (together with $E_2$ in an exceptional $A_3$ case) already force the full cones.

    \subsection{Detecting an extreme ray}\label{ssec:two-minimal}
    If infinitely many terms of a series lie along a ray, any cone supporting the series must contain that ray. The same argument does not suffice in a skew field of fractions. There we isolate the terms of lowest degree for a suitable linear form and use the obstruction to rationality proved earlier.

    \begin{lemma}\label{lem:wall}
        Let $D,C\subset L\otimes\Rr$ be pointed rational polyhedral cones admitting a common strictly positive linear form, with $D\not\subseteq C$. There exists a rational linear form $\ell$ strictly positive on $C\setminus\{0\}$, nonnegative on $D$, and vanishing on $D$ precisely along a single extreme ray $\rho$. Moreover, given any finite set of vectors outside $\Rr\rho$, one may choose $\ell$ to be nonzero on all of them.
    \end{lemma}
    \begin{proof}
        Separate a point $p\in D\setminus C$ from $C$ and add a small multiple of the common positive form to get a form strictly positive on $C\setminus\{0\}$ and negative at $p$. Linearly interpolate from the common form to this one until the first extreme ray $\rho$ of $D$ hits $0$. Perturbing the endpoint slightly avoids ties among the extreme rays of $D$, which correspond to finitely many proper hyperplanes; since all remaining inequalities are strict on the rational hyperplane $\rho^\perp$, we may take $\ell$ rational and outside any given finite union of proper subspaces of $\rho^\perp$.
    \end{proof}
    \begin{lemma}\label{lem:ray-criterion}
        Let $D,C\subset L\otimes\Rr$ be pointed rational polyhedral cones.
        \begin{enumerate}[\normalfont(a)]
            \item Suppose $Z\in R_D(L)$ restricts on an extreme ray $\rho=\Rr_{\ge 0}y$ ($y\in L\setminus\{0\}$) to a series with infinitely many nonzero coefficients along $\Z_{\ge 0}y$. If $Z\in R_C(L)$, then $\rho\subseteq C$.
            \item Suppose $D$ and $C$ admit a common strictly positive injective form $w$, $D\not\subseteq C$, and $\ell,\rho$ are as in \cref{lem:wall}. If $Z\in R_D(L)$ has lowest $\ell$-component $Z_b\notin\Frac\Tor(L)$ inside $\Nov_w(L)$, then $Z\notin\mathcal K_C(L)$.
        \end{enumerate}
        In particular, if $y\in L\setminus\{0\}$ has $w(y)>0$ and $d\in\Q\setminus 2\Z$, then inside $\Nov_w(L)$ the series $R_d(M(y))^{\pm 1}$ lies outside $\Frac\Tor(L')$ for every finite-index extension $L'\supseteq L$, and has infinitely many nonzero terms along $\Z_{\ge 0}y$.
    \end{lemma}
    \begin{proof}
        (a) If $Z\in R_C(L)$, some single translate $a+C$ contains infinitely many $my$ ($m\to\infty$). Dividing by $m$ and using closedness of $C$ gives $y=\lim(y-a/m)\in C$.

        (b) The minimum $\ell$-degree $b$ of $Z$ exists because $\ell$ is rational and bounded below on $D$. If $ZB=P$ with $0\ne B,P\in R_C(L)$, strict positivity of $\ell$ on $C\setminus\{0\}$ makes every $\ell$-component of $B,P$ a finite Laurent polynomial. Taking the minimal $\ell$-degree $a$ of $B$ and equating $\ell$-degree $a+b$ in $\Nov_w(L)$ gives $Z_bB_a=P_{a+b}$, making $Z_b=P_{a+b}B_a^{-1}\in\Frac\Tor(L)$, a contradiction.

        For the final statement, nonrationality of $R_d(M(y))^{\pm 1}$ over every finite-index extension $L'\supseteq L$ follows from the one-variable argument of \cref{lem:odd-torus-germ} after clearing a Laurent denominator and restricting to a coset modulo $\Z y$. In particular, $R_d(M(y))^{\pm 1}$ cannot be a polynomial, so infinitely many powers of $M(y)$ occur with nonzero coefficient.
    \end{proof}

    \subsection{The cone of the twisted coproduct}\label{ssec:support-twist}
    To determine the smallest cone for $\widehat\delta_\Gam(U)$, it suffices to compute the twisted coproduct of a single Cartan element. We first determine the support of $\mathscr J$ and then choose the Cartan element so that every extreme ray of $C_\Gam$ occurs in the resulting series.

    Recall $Y_\Gam,\Pi_\Gam,C_\Gam$ from \cref{ssec:orders}. For $d=(d_i)_i$ as in \cref{eq:phi-forms}, put $\mathbf k=2N\omega d\in\Z^n$. This choice gives $\mathbf k\T A(e_{\gamma^m(i)}-e_i)=2Nm$ whenever $\gamma^m(i)$ is defined.
    \begin{theorem}\label{thm:least-cone}
        One has $\supp\mathscr J=\Pi_\Gam$. An injective form $w$ on $\Lphys$ satisfies the Novikov bound in \cref{eq:novikov} for $\mathscr J$ if and only if $w(y)>0$ for all $y\in Y_\Gam$. For every pointed rational polyhedral cone $C\subset\Lphys\otimes\Rr$, the following are equivalent:
        \begin{enumerate}[\normalfont(a)]
            \item $\widehat\delta_\Gam(U)\subseteq R_C(\Lphys)$,
            \item $\widehat\delta_\Gam(K^{\mathbf k})\in R_C(\Lphys)$,
            \item $C_\Gam\subseteq C$.
        \end{enumerate}
    \end{theorem}
    \begin{proof}
        Write $\Psi_q(z)=\sum_{j\ge0}p_j(q)z^j$. By \cref{eq:dilog}, $p_0(q)=1$ and $(q^{2j}-1)p_j(q)=q p_{j-1}(q)$ for $j\ge1$. For each $u\in\Pi_\Gam$, the coefficient of $M(u)$ in $\mathscr J=\prod_{t=1}^{r_+}\Psi_q(M(y_t))$ is a sum of powers of $q$ times $\prod_t p_{k_t}(q)$ over $u=\sum_t k_ty_t$. The sum is finite since $\phi(y_t)=1$. At real $q>1$ all its terms are positive, so $\supp\mathscr J=\Pi_\Gam$. If $Y_\Gam$ is empty then $\mathscr J=1$. Otherwise, if all $w(y_t)>0$, the bound $w(\sum_t k_ty_t)\le b$ implies $\sum_t k_t\le b/\min_t w(y_t)$. If $w(y)\le0$ for some $y\in Y_\Gam$, all its nonnegative multiples have $w$-value at most zero, contradicting \cref{eq:novikov}.

        For the cone equivalences, $\text{(c)}\Rightarrow\text{(a)}\Rightarrow\text{(b)}$ follows from \cref{thm:ordered-chevalley-gluing}(a). Assume (b) and $C_\Gam\ne\{0\}$, and set $H=K_{(1)}^{\mathbf k}K_{(2)}^{\mathbf k}$, so $H^{-1}\widehat\delta_\Gam(K^{\mathbf k})=(H^{-1}\mathscr J H)\mathscr J^{-1}$. On any extreme ray $\rho$ of $C_\Gam$, exactly one generator $y=\widehat D(\bfm_i^v,\bfw_j^u)$ ($j=\gamma^m(i)$, $m\ge 1$) lies on $\rho$, because every generator has $\phi=1$. Since $HM(y)H^{-1}=q^{\mathbf k\T A(e_j-e_i)}M(y)=q^{2Nm}M(y)$ and restriction to the face $\rho$ is multiplicative on $\widehat A_{\Pi_\Gam}$, setting $t=M(y)$ gives
        \[\left(H^{-1}\widehat\delta_\Gam(K^{\mathbf k})\right)\big|_\rho=\frac{\Psi_q(q^{-2Nm}t)}{\Psi_q(t)}=\prod_{\ell=1}^{Nm}(1+q^{1-2\ell}t)^{-1}.\]
        At real $q>1$, the coefficient of $t^l$ has sign $(-1)^l$ and is nonzero for all $l\ge 0$. \cref{lem:ray-criterion}(a) therefore yields $\rho\subseteq C$ for every extreme ray $\rho$, proving $C_\Gam\subseteq C$.
    \end{proof}
    We can also describe the coproduct using $\Zgl$. Once we remove the Cartan conjugation, the exponents of the arguments of the quantum dilogarithms are integral combinations of the mutable columns of $\Zgl$.

    Write $X(x,y)=X(x)\otimes X(y)$ in $\Tor(L,-\eps)^{\otimes 2}$.
    \begin{corollary}\label{cor:direct-coproduct}
        For each step $(i,v;j,u)$ of $\musq_+$ along the string segment $i=i_0,\dots,i_m=j$, put
        \begin{equation}\label{eq:direct-argument}
            \xi_{i,v;j,u}=\left(\ell_i^v+\sum_{r=0}^{m-1}\kmap(e_{i_r}), v_j^u-\sum_{r=1}^m\kmap(e_{i_r})\right)\in L\oplus L .
        \end{equation}
        Then $\xi_{i,v;j,u}=\mathcal S_c^{-1}(\bfm_i^v,\bfw_j^u)$ lies in the integral span of the mutable columns of $\Zgl$. Letting $C^{\mathrm{gl}}$ be the cone spanned by the $\xi_{i,v;j,u}$ and $J^{\mathrm{gl}}=\prod\Psi_q(X(\xi_{i,v;j,u}))$ along $\musq_+$, the map
        \[\delta^{\mathrm{gl}}=\Ad(J^{\mathrm{gl}})\circ(\iota\otimes\iota)\circ\Delta: U\to R_{C^{\mathrm{gl}}}\left(L\oplus L,(-\eps)\oplus(-\eps)\right)\]
        is an injective homomorphism equal to $(\iota\otimes\iota)\circ\Ad(q^c)\circ\Delta^\Gam$. For any pointed rational polyhedral cone $C\subset(L\oplus L)\otimes\Rr$, $\delta^{\mathrm{gl}}(U)\subseteq R_C\iff\delta^{\mathrm{gl}}(K^{\mathbf k})\in R_C\iff C^{\mathrm{gl}}\subseteq C$ (with $J^{\mathrm{gl}}=1$ for $\Gamma_1=\varnothing$).
    \end{corollary}
    \begin{proof}
        Substituting \cref{eq:dressed} into $\mathcal S_c\xi_{i,v;j,u}=(\bfm_i^v,\bfw_j^u)$ reduces directly to \cref{cor:segment}. By \cref{prop:direct-return}(a), $\xi_{i,v;j,u}$ is the column mutated at that step on $\mathcal Z_n'(\Gam)$ (where reversing $\musq_+$ stays in the integral span of the mutable columns of $\Zgl$ since all mutable arrow weights are integral). Under $\mathcal S_c$ followed by \cref{eq:jointrealization}, $X(\xi_{i,v;j,u})\mapsto M(\widehat D(\bfm_i^v,\bfw_j^u))$ (since $\chi(\bfm_i^v)+\chi(\bfw_j^u)=0$), sending $J^{\mathrm{gl}}\mapsto\mathscr J$. Undoing $\mathcal S_c=\Ad(q^{-c})$ gives $J^{\mathrm{gl}}=(\iota\otimes\iota)(q^c\JG^{-1})$ and $\delta^{\mathrm{gl}}=(\iota\otimes\iota)\circ\Ad(q^c)\circ\Delta^\Gam$. Finally, $\widehat D\circ\mathcal S_c: L\oplus L\hookrightarrow\Lphys$ sends $C^{\mathrm{gl}}$ onto $C_\Gam$, transferring \cref{thm:least-cone}.
    \end{proof}
    \begin{example}\label{ex:sl3}
        For $N=3$ and $\Gam=\{1\mapsto 2\}$, $\Sigma_D$ and $\Sigma_Z$ have extended exchange matrices of sizes $10\times 7$ and $20\times 15$, and $\musq_+$ consists of $16$ mutations for $(\mathbf m;1,v),(\mathbf w;2,u)$ ($-2\le v,u\le 1$) starting at $\mathsf s_\str$. The slice $\phi=1$ of $C_\Gam$ is the convex hull of the $16$ points $\widehat D(\bfm_1^v,\bfw_2^u)$. Since consecutive differences are the six linearly independent interior classes $\Lambda_{2,v},V_{2,u}$ (\cref{lem:basis}) and $\widehat D$ is injective, this slice is the product of two tetrahedra, so $C_\Gam$ has dimension $7$, $16$ extreme rays, and $\mathbf k=(2,4)$. Computing $\kmap_1,\kmap_2$ from $c=\frac1{12}\left(\begin{smallmatrix}-1&3\\-1&-1\end{smallmatrix}\right)$ via \cref{eq:cartandeg} and \cref{lem:double} gives $\Lphys/\Lambda_Z\cong(\Z/2)^2\oplus(\Z/8)^2$ of order $256$. For $N=4$ and $1\mapsto 3$, the extended exchange matrices have sizes $18\times 13$ and $36\times 28$, with $|\musq_+|=36$.
    \end{example}

    \subsection{Minimality in fraction fields and for the braiding}\label{ssec:minimal-threefold}
    We now establish minimality in the skew fields of fractions $\mathcal K_C$ and for the braiding on two and three tensor factors.

    \begin{theorem}\label{thm:pair-least}
        Let $L=\Lphys$ and let $C\subset L\otimes\Rr$ be a pointed rational polyhedral cone. Under the common Novikov field comparison of \cref{ssec:two-minimal},
        \begin{align}
            \widehat\delta_\Gam(U)\subseteq\mathcal K_C(L) &\iff C_\Gam\subseteq C,\label{eq:cop}\\
            \widehat{\musq}_\Gam^*(U_L\cup U_R)\subseteq\mathcal K_C(L) &\iff \Cbr\subseteq C.\label{eq:br}
        \end{align}
        In \cref{eq:br} it suffices to test the $n$ elements $K_{(2)}^{e_j}$. The same equivalences hold with $R_C$ in place of $\mathcal K_C$ (with no auxiliary form $w$ required), and also over any fixed finite monomial cover of $L$.
    \end{theorem}
    \begin{proof}
        For \cref{eq:br}, put $D=\Cbr$. By \cref{thm:ordered-chevalley-gluing}(d) and \cref{prop:twist}, $\widehat{\musq}_\Gam^*=\Ad(F)\circ\mathsf W$ where $F=\prod_s\Psi_q(M(y_s))^{\sigma_s}\in R_D(L)^\times$ ($\sigma_s=+1$ on $\musq_+\musq_0$ and $-1$ on the return block), proving sufficiency. Fix an extreme ray $\rho$ of $D$. Each generator $y_s$ has first weight $-\sigma_s e_i$, so positive proportionality forces equal signs, equal first weights, and proportionality factor $1$. Injectivity of $\widehat D$, distinct prefixes, absence of $\gamma$-cycles, and invertibility of $\mathsf W$ ensure a unique generator $y$ lies on $\rho$. Put $t=M(y)$ and let $\sigma$ be its sign, so $F|_\rho=\Psi_q(t)^\sigma$. Pick a Dynkin neighbour $j$ of $i$ ($n\ge 2$) and set $H=K_{(1)}^{e_j}=\mathsf W(K_{(2)}^{e_j})$. Since $HtH^{-1}=q^{-\sigma a_{ji}}t=q^\sigma t$, the series $Z=H^{-1}\widehat{\musq}_\Gam^*(K_{(2)}^{e_j})=H^{-1}FHF^{-1}\in R_D(L)$ restricts on $\rho$ to
        \[Z|_\rho=\left(\frac{\Psi_q(q^{-\sigma}t)}{\Psi_q(t)}\right)^\sigma=R_{-\sigma}(t)^\sigma .\]
        For $\mathcal K_C(L)$, assume $D\not\subseteq C$ and choose $\ell,\rho$ via \cref{lem:wall}, so that $Z$ has lowest $\ell$-component $Z_0=Z|_\rho=R_{-\sigma}(t)^\sigma$. Since $-\sigma$ is odd, \cref{lem:ray-criterion} proves necessity for both $R_C$ and $\mathcal K_C$.

        For \cref{eq:cop}, set $D=C_\Gam\ne\{0\}$. By \cref{thm:least-cone}, only necessity for $\mathcal K_C$ remains. Suppose $D\not\subseteq C$, and pick $\ell,\rho$ by \cref{lem:wall}. The unique argument on $\rho$ is $t=M(y)$ of weights $(-e_a,e_b)$ ($b=\gamma^m(a)$, $m\ge 1$), so $\mathscr J$ has lowest $\ell$-component $\Psi_q(t)$. For $H_j=K_{(1)}^{e_j}K_{(2)}^{e_j}$, $H_j^{-1}\widehat\delta_\Gam(K_j)$ has lowest $\ell$-component $R_{a_{ja}-a_{jb}}(t)$, so \cref{lem:ray-criterion}(b) finishes the proof whenever columns $a,b$ of $A$ differ mod $2$.

        The only remaining case is $\{a,b\}=\{1,3\}$ in type $A_3$ (covering both a direct arrow and a path through $2$). Write $i_0=a,\dots,i_m=b$, $p_-=\sum_{r=0}^{m-1}e_{i_r}$, $p_+=\sum_{r=1}^m e_{i_r}$, and put $X=\mathsf S_c\delta_{\mathrm{SS}}(E_2)$. Since no difference of distinct exponents of $X$ is parallel to $y$ (such differences have weight $0$ or $\pm(e_2,-e_2)$), \cref{lem:wall} lets us choose $\ell$ so $X$ has a unique lowest monomial $c_0M(u)$. Undoing $\mathcal S_c$, \cref{eq:direct-argument} gives the exponent of $t$ as $(\ell_a^v+\kmap(p_-),v_b^s-\kmap(p_+))$, while the unsheared exponents of $X$ are $(v_2^r,0)$ or $(\kmap(e_2),v_2^r)$. The commutation integer $d$ in $tM(u)=q^dM(u)t$ is therefore $-2\eps(\ell_a^v,v_2^r)+p_-^{\mathsf T}Ae_2$ or $a_{2a}-2\eps(v_b^s,v_2^r)-p_+^{\mathsf T}Ae_2$. Since $\eps(\ell_a^v,v_2^r)\in\Z$, $-2\eps(v_b^s,v_2^r)\equiv a_{b2}\pmod 2$ (by \cref{lem:prefix}(a), since $|b-2|=1$), and $p_+-p_-=e_b-e_a$, both expressions are congruent mod $2$ to $p_-^{\mathsf T}Ae_2$, which is odd because $p_-$ contains one endpoint and possibly the middle vertex $2$. Hence $\widehat\delta_\Gam(E_2)=\mathscr J X\mathscr J^{-1}$ has lowest $\ell$-component $c_0M(u)R_d(t)$, and \cref{lem:ray-criterion}(b) completes the proof.
    \end{proof}
    \begin{theorem}\label{thm:minimal-threefold}
        Write $L_3=\Ldisk^{\oplus 3}$ and $H_{a,j}=\iota_\Gam(K_j)$ in copy $a\in\{1,2,3\}$. Then $C_3=C_{121}=C_{212}$, and for every pointed rational polyhedral cone $C\subset L_3\otimes\Rr$, the following are equivalent:
        \begin{enumerate}[\normalfont(a)]
            \item $C_3\subseteq C$,
            \item $\mathcal B(U^{\otimes 3})\subseteq R_C(L_3)$,
            \item $\mathcal B(H_{a,j})\in R_C(L_3)$ for $a=2,3$ and $1\le j\le n$.
        \end{enumerate}
        The same equivalences hold with $\mathcal K_C(L_3)$ in place of $R_C(L_3)$ under the common Novikov field comparison, and also over any fixed finite monomial cover of $L_3$.
    \end{theorem}
    \begin{proof}
        Put $p_i^v=D\bfm_i^v$, $r_i^u=D\bfw_i^u$, $k(t)=D\kmap(t)$, and $\beta_i^\pm=(c\T-c)Ae_i\pm e_i$. From \cref{eq:K,eq:dressed},
        \begin{equation}\label{eq:threefold-endpoints}
            k(\beta_i^-)=r_i^\first+p_i^\last,\quad k(\beta_i^+)=r_i^\last+p_i^\first .
        \end{equation}
        Let $D_0\subseteq C_{121}+C_{212}$ be the cone generated by $(p_i^v,r_j^u,0)$ and $(0,p_i^v,r_j^u)$ for all $j=\gamma^m(i)$, $m\ge 0$ (which come from the leftmost factors of $121$ and $212$). For $f_i=F_i^c$ and $g_j=E_j^c$, \cref{eq:shifted-coproduct} gives $\mathsf S_c\Delta(f_i)=f_i\otimes K^{\beta_i^-}+1\otimes f_i$ and $\mathsf S_c\Delta(g_j)=g_j\otimes 1+K^{\beta_j^+}\otimes g_j$. Thus every exponent arising from $f_i\otimes g_j$ ($j=\gamma^m(i),m\ge 1$) in the coproduct generators of $C_3$ is either a generator of $D_0$ or decomposes via \cref{eq:threefold-endpoints} as
        \[(p_i^v,k(\beta_i^-),r_j^u)=(p_i^v,r_i^\first,0)+(0,p_i^\last,r_j^u),\quad (p_i^v,k(\beta_j^+),r_j^u)=(p_i^v,r_j^\last,0)+(0,p_j^\first,r_j^u)\in D_0 .\]
        For any positive root $\alpha$ supported on $\Dom\gamma^m$, expanding $Y_{m,\alpha}\propto F_\alpha K^{-cA\alpha}\otimes\gamma^m(E_\alpha)K^{c\T A\gamma^m(\alpha)}$ into words in $f_i$ tensored with words in $g_j$ and pairing matching indices $i\mapsto\gamma^m(i)$ adds their exponent contributions into $D_0$, so every surviving exponent lies in $D_0$. Hence $C_3=C_{121}+C_{212}$.

        For $\nu\in\{121,212\}$, $\mathscr F_\nu$ places its three factors on pairs $(12,13,23)$ or $(23,13,12)$, each dilogarithm argument $\Psi_q(M(y))^\sigma$ on pair $a<b$ having weight $-\sigma e_h$ in copy $a$, a signed simple root in copy $b$, and weight $0$ in the remaining copy. Just as in \cref{thm:pair-least}, positive proportionality within one word forces the same pair, sign, and factor $1$, so each word contributes at most one argument per ray. Since $C_3=C_{121}+C_{212}$, every extreme ray $\rho$ of $C_3$ carries an argument $t=M(y)$ of sign $\sigma$ from at least one word $\nu$, giving $\mathscr F_\nu|_\rho=\Psi_q(t)^\sigma$.

        Choose a Dynkin neighbour $j$ of $h$ and set $H=H_{a,j}$. Since $W_3$ permutes Cartan elements by $P_{13}$, $W_3(H_{4-a,j})=H$ (where $4-a\in\{2,3\}$ since $a\in\{1,2\}$) and $HtH^{-1}=q^\sigma t$. Therefore $Z:=H^{-1}\mathcal B(H_{4-a,j})=H^{-1}\mathscr F_\nu H\mathscr F_\nu^{-1}\in R_{C_3}(L_3)$ restricts on $\rho$ to $R_{-\sigma}(t)^\sigma$. For $\mathcal K_C(L_3)$, assume $C_3\not\subseteq C$ and choose $\ell,\rho$ via \cref{lem:wall}, so that $Z$ has lowest $\ell$-component $Z_0=Z|_\rho=R_{-\sigma}(t)^\sigma$. \cref{lem:ray-criterion} proves $\text{(c)}\Rightarrow\text{(a)}$ for both $R_C(L_3)$ and $\mathcal K_C(L_3)$, while $\text{(a)}\Rightarrow\text{(b)}\Rightarrow\text{(c)}$ follows from \cref{cor:three-strand}. Finally, since $\mathscr F_\nu^{\pm 1}\in R_{C_\nu}(L_3)$ gives (b) for $C=C_\nu$, $\text{(b)}\Rightarrow\text{(a)}$ yields $C_3\subseteq C_\nu\subseteq C_3$, proving $C_{121}=C_{212}=C_3$.
    \end{proof}
    \begin{proof}[Proof of \cref{main:gluing}]
        Part~(a) follows from \cref{prop:physical-lattice-alg} and \cref{thm:ordered-chevalley-gluing}(a) and~(b). Part~(b) is \cref{thm:ordered-chevalley-gluing}(c). Part~(c) follows from \cref{thm:ordered-chevalley-gluing}(d) and \cref{cor:three-strand}. Part~(d) follows from \cref{thm:least-cone,thm:pair-least,thm:minimal-threefold}.
    \end{proof}

    Returning to the example $1\mapsto 2$ in type $A_2$ from the introduction, each of the sixteen mutations of $\musq_+$ contributes an extreme ray of $C_\Gam$ (\cref{ex:sl3}), and the twisted coproduct of $K_1$ alone already requires all sixteen rays. Indeed, putting $H=K_{(1)}^{e_1}K_{(2)}^{e_1}$, the unique argument $M(y)$ on any extreme ray $\rho$ has weights $(-e_1,e_2)$, so $HM(y)H^{-1}=q^{-3}M(y)$ and restricting to $\rho$ as in the proof of \cref{thm:least-cone} gives
    \[\left.(H^{-1}\widehat\delta_\Gam(K_1))\right|_\rho=\frac{\Psi_q(q^3M(y))}{\Psi_q(M(y))}.\]
    This is the same quotient that obstructed rationality in the introduction. Since its expansion has infinitely many nonzero terms on each ray, \cref{lem:ray-criterion}(a) forces every cone supporting $\widehat\delta_\Gam(K_1)$ to contain $C_\Gam$.

    \begingroup
    \setlength{\intextsep}{6pt}
    \begin{table}[!htp]
        \caption{Index of notation}\label{tab:notation}
        \centering\footnotesize\renewcommand{\arraystretch}{0.86}
        \begin{tabular*}{\linewidth}{@{\extracolsep{\fill}}lll@{}}
            \toprule
            Symbol & Meaning & Reference \\ \midrule
            $U,\Uq,\LK$ & $U_q(\sll_N)$, its Cartan extension and the lattice $d_0^{-1}\Z^n$ & \cref{sec:intro} \\
            $\Gam,A,\omega$ & Belavin-Drinfeld triple, Cartan matrix and $A^{-1}$ & \cref{sec:intro} \\
            $\Tor(\Lambda,\Omega),M(u)$ & Based quantum torus and its monomial of exponent $u$ & \cref{def:torus} \\
            $\Tor^g,\mathcal K^g$ & Graded completion and Laurent series skew field & \cref{def:graded-series} \\
            $\Psi_q,\mu_k^*$ & Quantum dilogarithm and mutation pullback & \cref{ssec:basic-defs} \\
            $\pi,\xi_k$ & Standard representation and its coroot eigenvalues & \cref{ssec:twist-conventions} \\
            $\str,c_0,\Gamma_1^{(m)}$ & A $\gamma$-string, the number of strings and $\Dom\gamma^m$ & \cref{ssec:twist-conventions} \\
            $\fl,\Omega_\fl,\hat\gamma$ & Cartan subspace, its Casimir and the extension of $\gamma$ & \cref{ssec:twist-conventions} \\
            $s,c,\JG,\Delta^\Gam,\RG$ & Cartan data, twist, twisted coproduct and $R$-matrix & \cref{def:admissible} \\
            $p,H$ & Integral matrix $\tfrac12 A-AsA$ and basis matrix of $\fl$ & \cref{lem:cartan} \\
            $\mathcal D_n,\mathcal V,\eps$ & Quiver of a once-punctured disk, vertices and arrow form & \cref{ssec:SS} \\
            $l_i,b_i,v_i^u,\ell_i^v,k_i,k_i'$ & Boundary vectors, path prefixes and full path sums & \cref{def:prefixes} \\
            $\mathbb D_n,X(x),\Dfr$ & Quantum torus of $\mathcal D_n$, basis monomial and Drinfeld double & \cref{ssec:SS} \\
            $R_c,L$ & Lattice of central relations and quotient $\Z^{\mathcal V}/R_c$ & \cref{ssec:SS} \\
            $\kmap,\iota$ & Cartan exponent map and embedding after Cartan reduction & \cref{lem:reduced} \\
            $R_d,J_*,\hgt$ & Dilogarithm ratio, $\JG^{-1}q^c$ and negative left height & \cref{ssec:chevalley-obstruction} \\
            $\Dgl,\Zgl$ & Quivers obtained from $\mathcal D_n$ and $\mathcal Z_n$ by amalgamation & \cref{def:glued} \\
            $\bfw_i^u,\bfm_i^v$ & Prefixes $v_i^u+\kmap(c\T Ae_i)$ and $\ell_i^v-\kmap(cAe_i)$ & \cref{eq:dressed} \\
            $I,\mathcal Y,\chi$ & Interior vertices, basis of $L_\Q$ and linear form & \cref{lem:basis} \\
            $\Sigma_D,\Lambda_D,\Tor_D,Q_D,\Omega_D$ & Disk seed, lattice, torus, matrix and $\Omega_D=Q_D^{-1}$ & \cref{ssec:disk-seed} \\
            $D,\iota_\Gam,\Tor'_D$ & Disk exponent map, twisted embedding and covering torus & \cref{def:twisted-disk} \\
            $\Sigma_Z,\Lambda_Z,\Tor_Z,Q_Z,\Omega_Z$ & Double seed, lattice, torus, matrix and $\Omega_Z=Q_Z^{-1}$ & \cref{ssec:double-seed} \\
            $\iota_\Gam^{(2)},\Lambda'$ & Twisted double embedding and exponent lattice of $\Tor'_Z$ & \cref{def:twisted-double} \\
            $\mathsf s_\str,\Theta,\widehat D$ & String vertex, change of basis and double exponent map & \cref{ssec:double-seed} \\
            $\kmap_1,\kmap_2,\wtL,\wtR,\phi$ & Cartan maps, tensor weights and second-weight height & \cref{ssec:double-seed} \\
            $\mathcal S_B,\widehat S_B$ & Cartan conjugation on $L_\Q\oplus L_\Q$ and $\Q^{2t_D}$ & \cref{ssec:double-seed} \\
            $\mathcal W,W_{\mathcal A},W_{\mathcal X}$ & Map $P\mathcal S_{\omega-2s}$ and its two matrices & \cref{ssec:double-seed} \\
            $P_\Gam,\Ldisk,\Lphys$ & Cartan lattice and extensions of $\Lambda_D$ and $\Lambda_Z$ & \cref{eq:physical-lattice} \\
            $U_L,U_R$ & Images of the two tensor factors of $U\otimes U$ & \cref{ssec:double-seed} \\
            $\Theta_0,\Phi_{\Theta_0},\Lambda_*$ & Matrix $\Theta^{-\mathsf T}$, induced monomial map and common lattice & \cref{eq:common-product-cover} \\
            $\kappa,L^\pm,G,H^-$ & Normalizing element, FRT operators and $\kappa^{-1}L^\pm$ & \cref{ssec:formula} \\
            $\Gc,\Hc$ & Matrices $\iota_\Gam(G)$ and $\iota_\Gam(H^-)$ & \cref{thm:formula} \\
            $U_m,L_m,\mathsf g_k,\mathsf g_k'$ & Unitriangular factors and middle diagonal exponents & \cref{ssec:formula} \\
            $\Hq,\Lop,\Ufin$ & Two $L$-operator algebras and the finite coproduct algebra & \cref{sec:intro} \\
            $E_i^c,F_i^c,Z_i,\Bcart,\mathscr F_c$ & Generators, algebra and skew field of fractions & \cref{sec:intro} \\
            $\Lzero,\Linv$ & Lattices $2\omega\Z^n$ and $\LK\cap\fl$ & \cref{sec:intro} \\
            $\mathfrak L_\str,\musq_+,\musq_0$ & Row of a string and the first two mutation sequences & \cref{ssec:rows} \\
            $\pi_\Gam,\musq_\Gam$ & Vertex permutation and full mutation sequence & \cref{ssec:return} \\
            $\mathcal Z_n'(\Gam)$ & Quiver obtained by reversing $\musq_+$ on $\Zgl$ & \cref{prop:direct-return} \\
            $\mathscr J,\musq_\Gam^*,\mathsf W$ & Image of $J_*$, braid transformation and its monomial map & \cref{sec:adjoint} \\
            $P_\pi,L_\pi,R_*,T_*$ & Permutation, relabelled columns and change of frozen variables & \cref{sec:adjoint} \\
            $\mathscr D_\Gam,\mathscr F,g_r$ & Tensor product skew field, conjugating series and grading & \cref{ssec:matrix-braid} \\
            $\phi_j^{(r)},\mathrm{wt}_D$ & Linear forms on weights and disk weight map & \cref{eq:phi-forms} \\
            $R_C(L),\mathcal K_C(L),\Nov_w(L)$ & Cone series ring, its skew field of fractions and Novikov field & \cref{ssec:cone-tori} \\
            $\delta_{\mathrm{SS}},\mathsf S_c,\widehat\delta_\Gam$ & $\iota_\Gam^{(2)}\circ\Delta$, $\Ad(q^{-c})$ and completed twisted coproduct & \cref{ssec:orders} \\
            $\beta,\mathcal B_1,\mathcal B_2$ & Twisted braiding and its actions on adjacent factors & \cref{sec:intro} \\
            $C_\Gam,\Cbr$ & Cones of the arguments of $\musq_+$ and $\musq_\Gam$ & \cref{ssec:orders} \\
            $L_3,C_{121},C_{212},C_3$ & Lattice $\Ldisk^{\oplus 3}$, cones for $121$ and $212$, and common cone & \cref{ssec:orders} \\
            $Y_\Gam,\Pi_\Gam,\mathbf k$ & Twist exponents, generated monoid and Cartan exponent & \cref{ssec:support-twist} \\
            $J^{\mathrm{gl}},\delta^{\mathrm{gl}},C^{\mathrm{gl}}$ & Twist product, coproduct and cone on the amalgamated quiver & \cref{cor:direct-coproduct} \\
            $\Dext,\mathscr Z$ & Extended Drinfeld double $\Uq\otimes\mathscr Z$ and its central torus & \cref{app:lift} \\
            $\rho,\Xi,\widetilde J,\Dt$ & String projection, central lattice, lifted twist and coproduct & \cref{app:lift} \\
            $s_r,\Sh_r,L^\sharp,C^\sharp$ & Shear, monomial map, graph lattice and graph cone & \cref{app:lift} \\
            $\Hdouble,\Dfin,H_{\mathrm{orig}}$ & Lifted Hopf algebras and maximal Hopf subalgebra in $\Dfr$ & \cref{app:double-matrix} \\
            \bottomrule
        \end{tabular*}
    \end{table}
    \endgroup
    \clearpage

    \appendix
    \crefalias{section}{appendix}
    \section{The unreduced Drinfeld double}\label{app:double}
    Schrader and Shapiro \cite{SS} work with the Drinfeld double $\Dfr$, in which the two sets of Cartan generators are independent. We lift the twist to $\Dfr$ and prove analogues of \cref{main:rational,main:gluing}. For the analogue of \cref{main:matrix} we first pass to a Cartan extension, then determine which Hopf subalgebra descends to $\Dfr$.

    \subsection{Lifting the twist}\label{app:lift}
    Keep $E_i,F_i,K_i$ for $U$ and use bold letters $\mathbf E_i,\mathbf F_i,\mathbf K_i,\mathbf K_i'$ for the unreduced Drinfeld double $\Dfr$ of \cite{SS}, where $[\mathbf E_i,\mathbf F_j]=\delta_{ij}(q-q^{-1})(\mathbf K_i-\mathbf K_i')$, $\mathbf Z_i=\mathbf K_i\mathbf K_i'$ are central group-like, and $U=\Dfr/(\mathbf Z_i-1)_i$. Write $a(i)$ for the initial vertex of the $\gamma$-string containing $i$, and define
    \[\rho e_i=e_{a(i)},\quad \nu_j=\rho\omega\xi_j\T,\quad \Xi=\Z^n+\Z\nu_N,\quad \mathscr Z=\F[\Xi]\]
    with basis $z^\eta$ ($z_i=z^{e_i}$). Since $\nu_i-\nu_{i+1}=\rho e_i$, all $\nu_j\in\Xi\subseteq N^{-1}\Z^n$. Set
    \begin{equation}\label{eq:double-coords}
        \Dext=\Uq\otimes\mathscr Z,\quad \mathbf E_i=E_i,\quad \mathbf F_i=z_iF_i,\quad \mathbf K_i=z_iK_i,\quad \mathbf K_i'=z_iK_i^{-1}.
    \end{equation}
    The assignment in \cref{eq:double-coords} respects the relations of $\Dfr$. For example, $[E_i,z_jF_j]=\delta_{ij}(q-q^{-1})z_i(K_i-K_i^{-1})$. It sends the PBW monomial $\mathbf F^\alpha\mathbf K^v(\mathbf K')^w\mathbf E^\beta$ to $F^\alpha K^{v-w}E^\beta z^{v+w+|\alpha|_Q}$, where $|\alpha|_Q$ is the sum of the positive roots in $\alpha$ with multiplicity. The two Cartan exponents determine $v$ and $w$ uniquely. Thus the map is injective, and solving for these two integral vectors gives the following description of the image.
    \begin{equation}\label{eq:double-pbw}
        F^\alpha K^v E^\beta z^\eta\in\Dfr \iff v\in\Z^n\text{ and }\eta-|\alpha|_Q-v\in 2\Z^n .
    \end{equation}

    Let $\Delta_0$ be the product coproduct on $\Dext$ (all $z^\eta$ group-like) and $\Delta_0^\Gam$ its twist by $\JG$. Formally putting $K_i=q^{H_i}$, $z_i=q^{u_i}$, and $H_i^\vee=\sum_j\omega_{ij}H_j$, set
    \[S=q^{\sum_i u_i\otimes H_i^\vee},\quad S_\gamma=q^{\sum_i u_{a(i)}\otimes H_i^\vee},\quad Z=q^{\sum_{i,j}\omega_{ij}u_i\otimes u_j}.\]
    Over $\F$, $\Ad(S_\gamma)$ multiplies a tensor of second weight $\beta$ by $z^{\rho\beta}\otimes 1$, while $\Ad(S)$ multiplies it by $z^\beta\otimes 1$.
    \begin{proposition}\label{prop:double-lift}
        For every rational admissible $s$, $\widetilde J=S\JG S_\gamma^{-1}$ is a normalized twist of $\Dfr$ in the formal completion, with twisted coproduct $\Dt$ and universal $R$-matrix $\widetilde\R$ satisfying
        \begin{align}
            \Delta_{\Dfr}&=\Ad(S)\Delta_0,& \R_{\Dfr}&=ZS_{21}\R S^{-1},\label{eq:double-std}\\
            \Dt&=\Ad(S_\gamma)\Delta_0^\Gam,& \widetilde\R&=Z(S_\gamma)_{21}\RG S_\gamma^{-1}.\label{eq:double-lift}
        \end{align}
        Specializing $z^\eta=1$ recovers $\JG,\Delta^\Gam,\RG$, and for $\Gamma_1=\varnothing,s=0$ we have $\widetilde J=1$.
    \end{proposition}
    \begin{proof}
        Conjugation by $S$ multiplies $K_i\otimes E_i$ by $z_i\otimes 1$ and $1\otimes F_i$ by $z_i^{-1}\otimes 1$. Hence $\Ad(S)\Delta_0$ sends $\mathbf E_i$ to $\mathbf E_i\otimes 1+\mathbf K_i\otimes\mathbf E_i$ and $\mathbf F_i$ to $\mathbf F_i\otimes\mathbf K_i'+1\otimes\mathbf F_i$. Both Cartan generators are group-like. In the formula for $\R_{\Dfr}$ in \cite{SS}, substituting \cref{eq:double-coords} multiplies the negative root vector of weight $-\alpha$ by $z^\alpha$. This is the action of $\Ad(S_{21})$ on the root factors in \cref{eq:R}. The Cartan factor is $ZS_{21}q^{-\omega}S^{-1}$, giving \cref{eq:double-std}.

        Twisting $\Delta_{\Dfr}$ by $S$ recovers $\Delta_0$, and we next twist by $\JG$. For each string $\str$, the sum $\sum_{i\in\str}H_i^\vee$ remains primitive for $\Delta_0^\Gam$, because each root factor of $J_*$ has weights $(-\alpha,\gamma^m\alpha)$ with $\rho\gamma^m\alpha=\rho\alpha$ and hence commutes with its coproduct. Since these string sums and the $u_i$ are pairwise commuting primitive elements, $S_\gamma^{-1}$ is an abelian twist for $\Delta_0^\Gam$. Composing the three normalized twists yields $\widetilde J=S\JG S_\gamma^{-1}$, and substituting this product into $(\widetilde J^{21})^{-1}\R_{\Dfr}\widetilde J$ gives \cref{eq:double-lift}.
    \end{proof}

    We now adjoin the same central monomials to the quantum tori of $\Sigma_D$ and $\Sigma_Z$. We can use the same mutation sequences as before, provided we keep track of the central factor in each term.
    Fix the parameter of \cref{lem:cartan}. Write $I_1=\iota_\Gam$, $I_2=\iota_\Gam^{(2)}$ and $I_r=\iota_\Gam^{\otimes r}$ for $r\ge 3$. Put $\Xi_r=\Xi^{\oplus r}$ and $\mathscr Z_r=\F[\Xi_r]$. We extend $I_r$ to $\Dext^{\otimes r}$ by $I_r(\bigotimes_b x_b z^{\eta_b})=I_r(\bigotimes_b x_b)\prod_b z_{(b)}^{\eta_b}$. Let $\operatorname{wt}_b(u)$ be the weight in copy $b$. The following shear $s_r$ preserves $\Omega\oplus 0$ and induces the monomial map $\Sh_r$ on the corresponding tori.
    \begin{equation}\label{eq:double-shear}
        (\ell_r u)_a=\sum_{b>a}\rho\operatorname{wt}_b(u),\quad s_r(u,\eta)=(u,\eta+\ell_r u),\quad \Sh_r\left(M(u)z^\eta\right)=M(u)z^{\eta+\ell_r u}.
    \end{equation}
    For a reduced lattice $L$ and cone $C$ put
    \begin{equation}\label{eq:double-graph}
        L^\sharp=s_r(L\oplus\Xi_r),\quad C^\sharp=s_r(C\times\{0\}).
    \end{equation}
    We have $\Sh_1=\id$, and $\Sh_2$ implements $\Ad(S_\gamma)$. Here we allow general compatible pairs in the sense of \cite{BZ}, since adjoining central frozen variables makes the skew form degenerate. We recover a nondegenerate form in \cref{prop:double-paired}. For $\Sigma_D$ take $r=1$, and for $\Sigma_Z$ take $r=2$. In each case form $\Sigma^\sharp$ by applying $\Sh_r$ to the original variables and adjoining one frozen variable for each basis element of $\Xi_r$. The additional rows of the extended exchange matrix are zero and the new variables are central. We write $\Tor^\sharp$ for the resulting torus.
    \begin{lemma}\label{lem:double-transport}
        For every mutation sequence, the resulting torus of $\Sigma^\sharp$ is the image under $\Sh_r$ of the corresponding torus of $\Sigma$ tensored with $\mathscr Z_r$. In particular,
        \[\Up(\Sigma^\sharp)=\Sh_r(\Up(\Sigma)\otimes\mathscr Z_r).\]
        Each signed argument exponent $y$ becomes $s_r(y,0)$. Write $\Delta^{[r]}$ for the iterated coproduct with $r$ tensor factors and $\tau_i$ for the swap of central variables in copies $i,i+1$. Let $\beta_i$ and $\widetilde\beta_i$ denote the actions of $P\circ\Ad(\RG)$ and $P\circ\Ad(\widetilde\R)$ on those copies. In the coordinates given by $I_r$ we have
        \begin{equation}\label{eq:double-iter}
            I_r\Dt^{[r]}(xz^\eta)=\Sh_r\left(I_r\left((\Delta^\Gam)^{[r]}x\right)\prod_{a=1}^r z_{(a)}^\eta\right),\quad \widetilde\beta_i=\Sh_r(\beta_i\otimes\tau_i)\Sh_r^{-1}.
        \end{equation}
    \end{lemma}
    \begin{proof}
        Mutation leaves the additional zero rows unchanged, and because $s_r$ preserves the skew form, $\Sh_r$ carries each exchange relation of $\Sigma$ to that of $\Sigma^\sharp$; induction gives the claims for tori and signed arguments. After applying $\Sh_r^{-1}$, every element of the initial torus has a unique finite expansion in the central monomials $z^\eta$ and belongs to every mutated torus precisely when each coefficient does, yielding $\Up(\Sigma^\sharp)=\Sh_r(\Up(\Sigma)\otimes\mathscr Z_r)$.

        For two factors, the coproduct formula follows from \cref{eq:double-lift}. In the braiding formula $Z$ disappears under conjugation, and the tensor swap carries $(S_\gamma)_{21}$ to $S_\gamma$, proving both identities in \cref{eq:double-iter} for $r=2$.

        When a tensor factor splits under $\Delta^\Gam$, the string weights of its two outputs sum to the original string weight, leaving the contributions to $\ell_r$ in all earlier copies unchanged. The group-like central monomial in the split factor is copied to both outputs, and $\Ad(S_\gamma)$ adds the string weight of the second output to the central exponent of the first. This gives exactly $\ell_{r+1}$ in \cref{eq:double-shear}, proving the coproduct formula by induction.

        For a crossing in positions $i,i+1$, every signed argument has total string weight zero and the monomial part swaps the two weights. Thus the crossing preserves their sum. The contributions of these positions to all earlier copies are unchanged, and all later positions contribute equally to the central exponents in positions $i,i+1$. Only the contribution from $i+1$ to $i$ remains, which is the two-factor calculation above.
    \end{proof}

    \subsection{Obstructions to rationality}\label{app:double-obstructions}
    Let $\Gamma_1\ne\varnothing$ and let $s$ be any rational admissible parameter. Grade tensor products by the negative height of the first weight as in \cref{ssec:chevalley-obstruction}. Write $\pi_0:\Dfr\to U$ for the quotient map and extend it to $\Dext\to\Uq$ by setting $z^\eta=1$ for $\eta\in\Xi$.
    \begin{doubletheorem}\label{main:double-rational}
        For the lift in \cref{eq:double-lift} the following statements hold. Part~(c) holds for every lift specializing to $\Delta^\Gam$ under $\pi_0\otimes\pi_0$, and part~(a) also holds for any such lift whose coproducts are series bounded below in the grading above, with homogeneous components lying in $\Dext^{\otimes 2}$ for a fixed Cartan extension and specializing coefficientwise.
        \begin{enumerate}[\normalfont(a)]
            \item For any $\F$-algebra embeddings $\iota_j:\Dfr\hookrightarrow\Tor_j$ into finite-rank quantum tori with parameters in $q^\Q$, there exists $x\in\{\mathbf K_i,\mathbf E_i\mid 1\le i\le n\}$ such that $(\iota_1\otimes\iota_2)\Dt(x)$ lies outside $\Frac(\Tor_1\otimes\Tor_2)$ and outside the fraction field of any finite monomial cover of $\Tor_1\otimes\Tor_2$.
            \item If $|\Gamma_1|=1$, the division ring generated by $\Dfr\otimes 1$, $1\otimes\Dfr$, and $\Dt(\Dfr)$ admits no $\F$-algebra embedding into the fraction field of a finite-rank quantum torus over $\F$ with parameters in $q^\Q$.
            \item For each $a\in\Gamma_1$, the algebra generated by $(\mathbf K_a\otimes 1)^{\pm 1}$ and $\Dt(\mathbf K_a)^{\pm 1}$ admits no embedding into a quantum torus over a field.
        \end{enumerate}
    \end{doubletheorem}
    \begin{proof}
        (a) We first check that specialization of independent central Laurent variables of degree zero preserves rationality. Suppose $fB=D$, where $B,D$ are Laurent polynomials and $B\ne0$. Expand in the central variables $x_j-\lambda_j$ at nonzero scalars $\lambda_j$, coefficientwise in the grading. Choose a nonzero coefficient $B_\eta$ of least total degree. Comparing the coefficient of $(x-\lambda)^\eta$ gives $f(\lambda)B_\eta=D_\eta$, even when $B(\lambda)=0$.

        Suppose that the images of all the indicated coproducts are rational. As in \cref{ssec:chevalley-obstruction}, pass to a finite monomial cover and a finite scalar extension to realize the Cartan powers in $\Dext$, including the central monomials $z^\eta$ of \cref{eq:double-coords}. Each $\iota_j(\mathbf Z_i)$ is a scalar times a monomial. We may work in the common centralizer of these monomials, since each coproduct image $f$ commutes with them. Indeed, decompose $B,D$ by cosets of the exponent lattice of the centralizer. In any coset with $B_\eta\ne0$ we have $fB_\eta=D_\eta$. Right multiplication by the inverse of a monomial in that coset puts both Laurent polynomials in the centralizer.

        By injectivity of $\iota_1$ and $\iota_2$, the exponents of the images of the $\mathbf Z_i$ in the two copies are linearly independent, so their saturated span forms a central direct summand of degree zero in the centralizer lattice. Choosing a basis via Smith normal form and passing to a finite scalar extension, we can specialize the corresponding variables to nonzero scalars so that $z^\eta$ maps to $1$ for all $\eta\in\Xi$ in both copies while preserving rationality by the preceding argument.

        In each copy, the exponent of $\mathbf K_i$ projects nontrivially to the complementary lattice---otherwise $\mathbf K_i$ would commute with $\mathbf E_i$ before specialization, contradicting $\mathbf K_i\mathbf E_i\mathbf K_i^{-1}=q^2\mathbf E_i$. Hence $K_i\ne K_i^{-1}$ after specialization, and the relation $[E_i,F_i]=(q-q^{-1})(K_i-K_i^{-1})\ne0$ forces both $E_i$ and $F_i$ to remain nonzero. Because the proof of \cref{thm:chevalley-obstruction} uses injectivity only to ensure this nonvanishing, it yields a contradiction over the extended field as well.

        (b) Write $\Gamma_1=\{a\}$ and $b=\gamma(a)$. Put $\widetilde Y=\Ad(S_\gamma)Y=(z_a\otimes 1)Y$, $W=R_1(\widetilde Y)$ and $T=\mathbf K_j\otimes 1$ for a neighbour $j$ of $a$. The factor $z_a\otimes 1$ is central, so $T,\widetilde Y,W$ satisfy \cref{eq:half-wall}. Moreover,
        \[B_i=(\mathbf K_i\otimes\mathbf K_i)^{-1}\Dt(\mathbf K_i)=R_{d_i}(\widetilde Y),\quad d_i=a_{ia}-a_{ib}.\]
        If some $d_i$ is odd, \cref{eq:recover-mixed-Y} recovers $\widetilde Y$ from $B_i$ and its conjugate by $T^2$. The recurrence for $R_d$ then recovers $W$, so \cref{lem:half-shift-return} applies with $s=1$.

        In the two exceptional $A_3$ cases, $B_a=1+q\widetilde Y$ gives $\widetilde Y$ directly. Take $\mathbf P=(\mathbf K_1\mathbf K_2^2\mathbf K_3)\otimes 1$. Its additional central factors cancel in conjugation. The calculation with $\mathbf P$ in the proof of \cref{thm:no-mixed-seed} therefore recovers $W^2$, and \cref{lem:half-shift-return} applies with $s=2$.

        (c) Put $T=\mathbf K_a\otimes 1$ and $D=\Dt(\mathbf K_a)$. In any quantum torus the multiplicative commutator of two units is a scalar. An embedding would therefore imply that $T$ commutes with $TDT^{-1}D^{-1}$. Applying $\pi_0\otimes\pi_0$ contradicts \cref{prop:joint-laurent}.
    \end{proof}

    \subsection{\texorpdfstring{The maximal Hopf subalgebra in $\Dfr$}{The maximal Hopf subalgebra in the Drinfeld double}}\label{app:double-matrix}
    We first construct the analogue of $\Hq$ in the Cartan extension $\Dext$. Its intersection with $\Dfr$ need not be a Hopf algebra. To find the largest Hopf subalgebra contained in this intersection, we have to examine the iterated coproduct.

    Extend $\pi$ by $\pi(z^\eta)=1$, put $\widetilde L^+=(\pi\otimes\id)\widetilde\R$, $\widetilde L^-=(\pi\otimes\id)(\widetilde\R_{21}^{-1})$, $\widetilde G=\kappa^{-1}\widetilde L^+$, $\widetilde H^-=\kappa^{-1}\widetilde L^-$, and let $\Hdouble,\Dmat$ be the $\mathscr Z$-algebras generated by the entries of $\widetilde G,\widetilde H^-,\kappa^{\pm N}$ and $\widetilde L^\pm$, respectively. Put $\Dfin=\{x\in\Dext:\Dt(x)\in\Dext\otimes\Dext\}$ and $\mathscr F_c(\Xi)=\Frac(\mathscr F_c\otimes\mathscr Z)$.
    \begin{doubletheorem}\label{main:double-matrix}
        With the Cartan datum of \cref{lem:cartan}:
        \begin{enumerate}[\normalfont(a)]
            \item $\widetilde L^\pm_{ij}=z^{\nu_i}L^\pm_{ij}$ and $\widetilde X_{ij}=z^{\nu_i}X_{ij}$ ($X=G,H^-$). Both $\Hdouble=\Hq\otimes\mathscr Z=\Dfin\cap(\Bcart\otimes\mathscr Z)$ and $\Dfin=\bigoplus_{v\in\Linv/(\Linv\cap\Lzero)}K^v\Hdouble$ are Hopf algebras for the lifted operations, with $\Dt(\widetilde X_{ij})=\sum_k\widetilde X_{kj}\otimes\widetilde X_{ik}$, $\epsilon(\widetilde X)=I_N$, and $z^\eta,\kappa^{\pm N}$ group-like.
            \item $\Frac\Hdouble=\mathscr F_c(\Xi)$ and $\Dext\cap\mathscr F_c(\Xi)=\Bcart\otimes\mathscr Z=\{x\in\Dext:I_1(x)\in\Frac\Tor_D^\sharp\}$, so $\Hdouble$ is the largest Hopf subalgebra of $\Dext$ whose image under $I_1$ lies in $\Frac\Tor_D^\sharp$. Moreover, $K^v z^\eta\in\mathscr F_c(\Xi)\iff Av\in 2\Z^n$, and with $m=\operatorname{ord}(t\bmod\Lzero)\mid N$, $\Dmat=\bigoplus_{j=0}^{m-1}\kappa^j\Hdouble$ and $I_1(\Dmat)\cap\Tor_D^\sharp=I_1(\Hdouble)$.
            \item $I_1:\Hdouble\hookrightarrow\Up(\Sigma_D^\sharp)$ and $I_2\Dt:\Hdouble\hookrightarrow\Up(\Sigma_Z^\sharp)$ are injective. To factor $I_1(\widetilde G)$ and $I_1(\widetilde H^-)$, multiply the corresponding products in \cref{thm:formula} on the left by $\diag(z^{\nu_i})$.
            \item The quantum quasi-automorphism $\mu^\sharp=\Sh_2(\musq_\Gam^*\otimes\tau_1)\Sh_2^{-1}$ induces $P\circ\Ad(\widetilde\R)$ on $\Frac((\Hdouble)^{\otimes 2})$, and adjacent crossings give a braid group action on $\Frac((\Hdouble)^{\otimes r})$ for all $r\ge 2$.
        \end{enumerate}
    \end{doubletheorem}
    \begin{proof}
        (a) Applying $\pi$ to the first tensor factor in \cref{eq:double-lift} sends $Z$ and $S_\gamma^{-1}$ to the identity and $(S_\gamma)_{21}$ to $\diag(z^{\nu_i})$, and the same diagonal factor occurs for $\widetilde\R_{21}^{-1}$. This proves the row formulas for $\widetilde L^\pm$ and $\widetilde X$; since the multipliers $z^{\nu_i}$ are units in $\mathscr Z$, we obtain $\Hdouble=\Hq\otimes\mathscr Z$ and $\Dmat=\Lop\otimes\mathscr Z$.

        The matrix $\RG$ commutes with the coproduct of each string sum of the $H_i^\vee$. Thus $X_{ij}$ has string weight $\nu_j-\nu_i$. In the term $X_{kj}\otimes X_{ik}$ of $\Delta^\Gam(X_{ij})$, conjugation by $S_\gamma$ contributes $z^{\nu_k-\nu_i}$ to the first factor. Multiplying by $\Delta_0(z^{\nu_i})$ gives
        \[\Dt(\widetilde X_{ij})=\sum_k z^{\nu_k}X_{kj}\otimes z^{\nu_i}X_{ik}=\sum_k\widetilde X_{kj}\otimes\widetilde X_{ik}.\]
        The counit and the group-like formulas follow directly from \cref{eq:double-lift}.

        Both $\Ad(S_\gamma)$ and its inverse preserve finite sums. Before this conjugation, distinct central degrees $\eta$ give distinct pairs $(\eta,\eta)$, so $\Dfin=\Ufin\otimes\mathscr Z$. For $x$ of string weight $b$, the lifted antipode is $\widetilde S(xz^\eta)=z^{-\eta-b}S^\Gam(x)$. Hence $\Dfin$ and $\Hdouble$ are stable under the antipode. The remaining assertions of (a) follow from \cref{main:matrix}(a) by taking coefficients in $\mathscr Z$.

        (b) For division rings $D_0\subseteq D_1$ and central variables indexed by $\Xi$, we have $D_1[\Xi]\cap\Frac(D_0[\Xi])=D_0[\Xi]$. Indeed, write $fB=A$ with $A,B\in D_0[\Xi]$ and $B\ne0$. Comparing leading terms in a lexicographic order puts the leading coefficient of $f$ in $D_0$, and subtracting the leading term and repeating shows that $f\in D_0[\Xi]$. Applying this identity to the quantum group and the disk torus reduces both intersections in (b) to \cref{main:matrix}(b). Any Hopf subalgebra with rational disk image therefore lies in $\Dfin\cap(\Bcart\otimes\mathscr Z)=\Hdouble$. The claims about $K^vz^\eta$ and $\Dmat$ follow coefficientwise from the same theorem.

        (c) The normalized matrices acquire the diagonal factor $\diag(z^{\nu_i})$ computed in (a). The chart formula in \cref{lem:double-transport} now transfers both embeddings of \cref{main:matrix}(c).

        (d) The generators of $\Hdouble$ have integral string weights (since $\nu_j-\nu_i\in\Z^n$), so $\Sh_r$ and $\Sh_r^{-1}$ preserve its tensor powers. Conjugating the braid action of \cref{main:matrix}(d), together with the swaps of the central variables, by $\Sh_r$ gives the stated action by \cref{eq:double-iter}.
    \end{proof}
    \begin{proposition}\label{prop:double-core}
        The largest Hopf subalgebra contained in $\Dfr$ with rational image in $\Frac\Tor_D^\sharp$ is
        \[H_{\mathrm{orig}}=\{x\in\Hdouble:(\Dt\otimes\id)\Dt(x)\in\Dfr^{\otimes 3}\}.\]
        The restrictions of $I_1$ and $I_2\Dt$ embed $H_{\mathrm{orig}}$ into $\Up(\Sigma_D^\sharp)$ and $\Up(\Sigma_Z^\sharp)$, respectively. Membership can be tested by applying \cref{eq:double-pbw} in each of the three tensor factors.
    \end{proposition}
    \begin{proof}
        Put $V_0=\Dfr\cap\Hdouble$. For $x\in\Hdouble$ we have $\Dt^{[3]}(x)\in\Dfr^{\otimes3}$ precisely when $\Dt^{[3]}(x)\in V_0^{\otimes3}$. The smallest subcoalgebra containing $x$ is spanned by the elements $(f\otimes\id\otimes g)\Dt^{[3]}(x)$, where $f,g$ range over the linear dual of $\Hdouble$. Indeed, by coassociativity this finite-dimensional span is stable under taking coefficients on either side, and the counit shows that it contains $x$. Thus $H_{\mathrm{orig}}$ is the sum of all subcoalgebras contained in $V_0$. It is a unital algebra since $\Dt^{[3]}$ is multiplicative.

        We first verify $\Dext\cap\Frac\Dfr=\Dfr$. By \cref{eq:double-pbw}, $\Dext$ is a direct sum of right $\Dfr$-modules indexed by the cosets of the subgroup generated by $(e_i,e_i)$ and $(-e_i,e_i)$ in $\LK\oplus\Xi$. The zero coset gives $\Dfr$. If $yB\in\Dfr$ for $y\in\Dext$ and $0\ne B\in\Dfr$, right multiplication by $B$ preserves each summand and annihilates no nonzero component, so $y\in\Dfr$.

        Let $C\subseteq V_0$ be a finite-dimensional subcoalgebra. Choose a basis $c_j$ and write $\Dt(c_j)=\sum_i c_i\otimes a_{ij}$. The matrix $(a_{ij})$ has entries in $C$ and inverse $(\widetilde S(a_{ij}))$ over $\Hdouble$, so it is invertible over $\Frac\Dext$; Gaussian elimination over the smaller division ring $\Frac\Dfr$ gives the same inverse, placing its entries in $\Hdouble\cap\Frac\Dfr=V_0$. Since $c_j=\sum_i\epsilon(c_i)a_{ij}$, we have $\widetilde S(C)\subseteq V_0$. The antipode reverses the coproduct, so $\widetilde S(C)$ is itself a subcoalgebra and hence lies in $H_{\mathrm{orig}}$.

        Every Hopf subalgebra of $\Dfr$ with rational disk image lies in $V_0$ by \cref{main:double-matrix}(b), proving maximality. The two embeddings are the restrictions of those in \cref{main:double-matrix}(c).
    \end{proof}
    \begin{proposition}\label{prop:double-strict}
        If $n\ge 4$ and $\Gamma_1\cup\Gamma_2\subseteq\{1,\dots,n-2\}$ (for instance $1\mapsto 2$ in type $A_4$), then $H_{\mathrm{orig}}\subsetneq\Dfr\cap\Hdouble$.
    \end{proposition}
    \begin{proof}
        Put $a=e_n$. The root $n$ forms a singleton $\gamma$-string, so $pa=a$ by \cref{eq:pformula}. Also $a\in\fl$, since the indices in $\Gamma_1\cup\Gamma_2$ are at most $n-2$. Hence $\Omega_\fl Aa=a$ and
        \[v:=c\T Aa=-cAa=-sAa=\omega pa-\tfrac12a=\omega a-\tfrac12a.\]
        Put $w=E_nK^v=E_n^c$ and $Z_n=K^{2\omega a}$. Conjugating the two summands of $\Delta(w)$ by $q^{-c}$ gives
        \[w\otimes K^{v-c\T Aa}+K^{a+v-cAa}\otimes w=w\otimes 1+Z_n\otimes w.\]
        For $i\le n-2$ we have $v\T Ae_i=0$ and $a\T AcAe_i=a\T Ac\T Ae_i=0$. Thus $w$ and $Z_n$ commute with the shifted root generators at these indices. All the root factors of $J_*$ use only these indices, as in the proof of \cref{prop:twist}. Consequently $\Delta^\Gam(w)=w\otimes 1+Z_n\otimes w$. Since $w\in\Bcart$, \cref{main:matrix}(a) gives $w\in\Hq$. By \cref{eq:double-lift}, $\Dt(w)=w\otimes 1+z_nZ_n\otimes w$.

        Take $m=2N$ and $x=z^{mv}w^m$. We have $mv\in\Z^n$, so \cref{eq:double-pbw} gives $x\in\Dfr\cap\Hdouble$. Since $Z_nw=q^2wZ_n$, the component of $\Dt(x)$ of weight $a$ in the second factor is
        \[(1+q^2+\cdots+q^{2(m-1)})z^{mv}w^{m-1}z_nZ_n\otimes z^{mv}w.\]
        The second factor has Cartan exponent $v$ with $v_1=1/N$. Hence this nonzero component lies outside $\Dfr\otimes\Dfr$ by \cref{eq:double-pbw}, and $x\notin H_{\mathrm{orig}}$.
    \end{proof}

    \subsection{\texorpdfstring{The support cones for $\Dfr$}{The support cones for the Drinfeld double}}\label{app:double-cones}
    Put $L_2=\Lphys$ and $L_3=\Ldisk^{\oplus 3}$. Use \cref{eq:double-graph} for the lattices $L_r^\sharp$ and cones $C^\sharp$, and write $\mathfrak D_L,\mathfrak D_R$ for the images under $I_2$ of the two copies of $\Dfr$. The monomial maps for a crossing and for the three-strand braid are
    \[W_2^\sharp=s_2(W_{\mathcal A}\oplus\tau_1)s_2^{-1},\quad W_3^\sharp=s_3(W_3\oplus\tau_{13})s_3^{-1},\]
    where $\tau_{13}$ interchanges the first and third copies of $\Xi$.
    \begin{doubletheorem}\label{main:double-cones}
        With the Cartan datum of \cref{lem:cartan}:
        \begin{enumerate}[\normalfont(a)]
            \item The subalgebras $\mathfrak D_L,\mathfrak D_R$ and $\Frac\Tor_Z^\sharp$ generate $\Frac\Tor(L_2^\sharp)$ as a skew field. The lifted coproduct gives an injection
            \[\delta^\sharp=I_2\Dt=\Ad(\Sh_2(\mathscr J))\circ\Ad(S_\gamma q^{-c}S^{-1})\circ I_2\Delta_{\Dfr}:\Dfr\hookrightarrow R_{C_\Gam^\sharp}(L_2^\sharp).\]
            Its values pull back from Laurent polynomials on a finite cover of $\musq_+(\Sigma_Z^\sharp)$. The two iterated coproducts agree in $R_{C_3^\sharp}(L_3^\sharp)$.
            \item The map $\mu^\sharp$ extends to an isomorphism $\mathcal K_{(W_2^\sharp)^{-1}\Cbr^\sharp}(L_2^\sharp)\xrightarrow{\sim}\mathcal K_{\Cbr^\sharp}(L_2^\sharp)$ acting as $P\circ\Ad(\widetilde\R)$ on $\mathfrak D_L,\mathfrak D_R$. The two three-strand braid words induce the same isomorphism
            \[\mathcal B^\sharp: R_{(W_3^\sharp)^{-1}C_3^\sharp}((W_3^\sharp)^{-1}L_3^\sharp)\xrightarrow{\sim} R_{C_3^\sharp}(L_3^\sharp).\]
            \item We have $C_{121}^\sharp=C_{212}^\sharp=C_3^\sharp$. For any pointed rational polyhedral cone $E$ in the corresponding exponent space,
            \begin{align*}
                \delta^\sharp(\Dfr)\subseteq R_E(L_2^\sharp)&\iff C_\Gam^\sharp\subseteq E,\\
                \mu^\sharp(\mathfrak D_L\cup\mathfrak D_R)\subseteq R_E(L_2^\sharp)&\iff\Cbr^\sharp\subseteq E,\\
                \mathcal B^\sharp(I_3(\Dfr^{\otimes 3}))\subseteq R_E(L_3^\sharp)&\iff C_3^\sharp\subseteq E.
            \end{align*}
            The same equivalences hold for $\mathcal K_E$ under the common Novikov comparison of \cref{main:gluing}(d).
            \item A unital $\F$-algebra map $f:\Tor(L_2^\sharp)\to B$ into a complete valued skew field $(B,v)$ ($v(\F^\times)=0$) extends continuously (and uniquely) to $\mathcal K_{C_\Gam^\sharp}(L_2^\sharp)$ if and only if $f|_{\mathscr Z_2}$ is injective and $v(f(M(u)))>0$ for all nonzero $u\in C_\Gam^\sharp\cap L_2^\sharp$. The same holds for the other graph cones, and mutations extend whenever the target cone contains their signed arguments.
        \end{enumerate}
    \end{doubletheorem}
    \begin{proof}
        (a) Applying $\Sh_r^{-1}$ to the support of a series in $R_{C^\sharp}(L^\sharp)$ puts it in finitely many translates of $C\times\{0\}$. Each translate has a single central degree. Conversely, any finite sum of series in $R_C(L)$ times central monomials has such support. Thus
        \begin{equation}\label{eq:double-rings}
            \Sh_r^{-1}R_{C^\sharp}(L^\sharp)=R_C(L)\otimes\mathscr Z_r .
        \end{equation}
        In the coordinates given by $\Sh_2^{-1}$, the generators in \cref{eq:double-coords} differ from their reduced counterparts by central monomials. These monomials and their inverses belong to $\mathscr Z_2$. Hence \cref{prop:physical-lattice-alg} gives the claim about the skew field. The identity
        \[\widetilde J^{-1}=(S_\gamma J_* S_\gamma^{-1})(S_\gamma q^{-c}S^{-1})\]
        gives the displayed formula for $\delta^\sharp$. The Laurent and coassociativity statements now follow from \cref{lem:double-transport,thm:ordered-chevalley-gluing}.

        (b) Before applying $\Sh_2$, the crossing is the reduced crossing together with the swap of the two central factors. Both three-strand words interchange the first and third central factors. Transporting the isomorphisms of \cref{thm:ordered-chevalley-gluing}(d) and \cref{cor:three-strand} by \cref{eq:double-iter,eq:double-rings} gives the stated domains and actions.

        (c) The equality of cones follows by applying $s_3$ to the equality in \cref{main:gluing}(d). To prove minimality, let $E'\subseteq(L\oplus M')\otimes\Rr$ be a pointed rational polyhedral cone and put $E'_0=\{x:(x,0)\in E'\}$. For a series $g$ supported in $L\oplus 0$, we claim that
        \begin{equation}\label{eq:double-slice}
            g\in R_{E'}(L\oplus M')\iff g\in R_{E'_0}(L),\quad g\in\mathcal K_{E'}(L\oplus M')\iff g\in\mathcal K_{E'_0}(L).
        \end{equation}
        Fix a degree $\eta$ in $M'$. Choose integral generators of $E'$ and write a lattice point of $E'$ as a nonnegative integral combination of these generators plus a remainder in a bounded set, by taking integer parts of the coefficients. There are only finitely many possible lattice remainders. For each remainder, Dickson's lemma gives finitely many coordinatewise minimal coefficient vectors of degree $\eta$ after adding the remainder. Subtracting a minimal vector below a given vector leaves a nonnegative combination of degree zero. Thus the slice of degree $\eta$ is contained in finitely many translates of $E'_0$. The same holds for translates of $E'$, which proves the assertion for $R$.

        For the fraction fields, write $gB=D$ with $B,D\in R_{E'}$ and $B\ne0$. Choose a degree $\eta$ with $B_\eta\ne0$. Since $g$ has degree zero, $gB_\eta=D_\eta$. Right multiplication of both coefficients by a monomial of degree $-\eta$ gives a nonzero denominator and a numerator in $R_{E'_0}$. The converse follows from the inclusion of the degree-zero ring.

        Now apply $\Sh_r^{-1}$ and take $E'=s_r^{-1}E$. By \cref{eq:double-coords,eq:double-iter}, the image of each generator is its reduced image times a central monomial. Multiplication by such a unit preserves membership in either ring. Removing it gives a series supported in $L_r\oplus0$, to which \cref{eq:double-slice} applies. The three criteria therefore follow from \cref{main:gluing}(d), since $C\subseteq E'_0$ is equivalent to $C^\sharp\subseteq E$.

        (d) Work in the coordinates of \cref{eq:double-rings}. A unital homomorphism from a division ring is injective, so its restriction to $\mathscr Z_r$ must be injective. For $0\ne u\in C\cap L$, the powers of $M(u)$ tend to zero. Continuity therefore forces $v(f(M(u)))>0$.

        Conversely, positivity on the integral generators of the cone gives convergence of termwise evaluation as in \cref{thm:cone-universal}. Only finitely many central degrees occur in each series, so their contributions to the valuation are bounded below. To prove injectivity, take a nonzero series $\sum_x M(x)a_x$ with $a_x\in\mathscr Z_r$ and choose $x_0$ with $a_{x_0}\ne0$. By central injectivity, $b=v(f(M(x_0)a_{x_0}))$ is finite. Only finitely many other exponents contribute terms of value at most $b$.

        By nondegeneracy on $L$, we may choose a monomial whose conjugation eigenvalue at $x_0$ differs from its eigenvalues at all these other exponents. Interpolating with a polynomial in this conjugation over $\F$ fixes the $x_0$-term and eliminates the other selected terms while keeping the remaining terms of value greater than $b$, so the resulting sum has nonzero image. Because this conjugation polynomial preserves the kernel, the original series also has nonzero image. Ore localization then gives the extension, and density gives uniqueness. The assertion about mutations follows by transporting \cref{prop:cone-mutation} through $\Sh_r$.
    \end{proof}
    The injectivity condition on $\mathscr Z_2$ in \cref{main:double-cones}(d) is needed only because the skew form $\Omega\oplus 0$ is degenerate on the central variables; it disappears once we adjoin dual frozen variables.
    \begin{proposition}\label{prop:double-paired}
        Adjoining an invertible frozen variable dual to each element of a basis of $\Xi_r$ yields nondegenerate compatible pairs for which \cref{main:double-matrix,main:double-cones} still hold with enlarged tori and lattices, and positivity alone suffices in \cref{main:double-cones}(d).
    \end{proposition}
    \begin{proof}
        On $L\oplus\Xi_r\oplus\Xi_r^\vee$ take the orthogonal sum of $\Omega$ with the pairing $(\eta,b),(\eta',b')\mapsto\langle\eta,b'\rangle-\langle\eta',b\rangle$. This form is nondegenerate. Before the change of variables the extra rows of the extended exchange matrix vanish, so compatibility follows from that of the reduced seed.

        Define $B_r:\Xi_r^\vee\to L_\Q$ by $\Omega(u,B_rb)=-\langle\ell_ru,b\rangle$. The weight formulas in \cref{eq:weights-Z,eq:double-shear} show that the image of $B_r$ lies in the Cartan span. Thus $\ell_r B_r=0$ and $\Omega(B_rb,B_rb')=0$. It follows that
        \[s_r^+(u,\eta,b)=(u+B_rb,\eta+\ell_ru,b)\]
        preserves the enlarged form. Indeed, the two mixed terms from $\Omega$ cancel those from the symplectic pairing by the defining equation for $B_r$.

        Transport the lattice and the cone by $s_r^+$ from $L\oplus\Xi_r\oplus\Xi_r^\vee$ and $C\times0\times0$. On the sublattice $b=0$ this is the original shear. In the inverse coordinates the new variables do not enter the exchange relations, so the argument of \cref{lem:double-transport} still applies. Taking coefficients in a fixed dual degree as in \cref{eq:double-slice} gives the same fraction field intersections and minimality criteria. For an adjacent crossing, the contribution $\ell_{\mathrm{ext}}$ from the other positions vanishes on its signed arguments $y$. The corresponding correction $B_{\mathrm{ext}}b$ therefore satisfies $\Omega(y,B_{\mathrm{ext}}b)=0$, so its monomial commutes with the conjugating factors. The two braid words act by the same permutation on the additional pairs of variables. Finally, nondegeneracy allows us to apply \cref{thm:cone-universal} directly.
    \end{proof}
    We finish by comparing these coordinates with those of Schrader and Shapiro when $\Gamma_1=\varnothing$ and $s=0$. Giving $\Z^n$ the zero skew form, the map on $V=\Z^{\mathcal V}$ defined by
    \[V\to L\oplus\Z^n,\quad x\longmapsto\bigl([x],(x_{b_i})_{i=1}^n\bigr)\]
    preserves the skew form because $\eps$ descends to $L$. Its first component is surjective with kernel $R_c$, on which the second component sends $\hat k_i$ to $2e_i$, so the map is injective with image of index $2^n$. Each proper prefix of the $V_i$-path omits $b_i$, whereas each proper prefix of the opposite path and both full paths contain it. Thus the four images in \cref{eq:SSembedding} become $E_i,z_iF_i,z_iK_i,z_iK_i^{-1}$, in agreement with \cref{eq:double-coords,eq:double-std}.
    \begin{example}
        For $1\mapsto 2$ in type $A_2$, $\rho(\beta_1,\beta_2)=(\beta_1+\beta_2,0)$ and $(\nu_1,\nu_2,\nu_3)=(e_1,0,-e_1)$, so the row multipliers in \cref{main:double-matrix}(a) are $z_1,1,z_1^{-1}$. Every argument of $\musq_+$ acquires $z_1\otimes 1$, giving $\Dt(\mathbf K_1)=(\mathbf K_1\otimes\mathbf K_1)\Psi_q(q^3\widetilde Y)/\Psi_q(\widetilde Y)$ with $\widetilde Y=(z_1\otimes 1)Y$, and the minimal coproduct cone $C_\Gam^\sharp$ is the graph over $C_\Gam$ of $u\mapsto((\wtR(u)_1+\wtR(u)_2)e_1,0)$, with no independent central ray.
    \end{example}

    \section{\texorpdfstring{The arrows of $\mathcal D_n$}{The arrows of Dn}}\label{app:incidence}
    For ease of reference we list the arrows of $\mathcal D_n$ in the notation of \cref{ssec:SS}. These are the arrows used to compute the pairings of the path prefixes in \cref{ssec:shifted-prefixes}.

    The quiver $\mathcal D_n$ of \cite{SS} is obtained by gluing two triangles, each subdivided into $(n+1)^2$ small triangles, along two of their sides (omitting the three corners), giving $n^2+3n=N^2+N-2$ vertices (\cref{fig:disk} for $n=3$). Unlabelled arrows have weight $1$, and boundary arrows have weight $\frac12$.
    \begin{center}\small
        \begin{tabular}{@{}ll@{}}
            \toprule
            indices & arrows \\ \midrule
            $-i\le r<i$ & $V_{i,r}\to V_{i,r+1}$ \\
            $-i<r<0, i>1$ & $V_{i,r}\to V_{i-1,r}$ \\
            $-i<r<0, 1<i<n$ & $V_{i,r}\to V_{i+1,r-1},\quad V_{i+1,1-r}\to V_{i,-r}$ \\
            $0<r\le i, i<n$ & $V_{i,r}\to V_{i+1,r}$ \\
            $i<n$ & $V_{i,0}\to V_{i+1,-1},\quad V_{i+1,1}\to V_{i,0}$ \\
            $1\le i\le n$ & $\Lambda_{i,0}\to V_{n,-n+i-1},\quad V_{n,n-i+1}\to\Lambda_{i,0}$ \\
            $i<n$ & $\Lambda_{i,0}\to V_{n,n-i},\quad V_{n,-n+i}\to\Lambda_{i,0}$ \\
            $i<n$ & $V_{i,-i}\to V_{i+1,-i-1}\ (\text{weight }\tfrac12),\quad V_{i+1,i+1}\to V_{i,i}\ (\text{weight }\tfrac12)$ \\
            \bottomrule
        \end{tabular}
    \end{center}
    Each arrow $u\to v$ of weight $w$ contributes $+w$ to $\eps(u,v)$ and $-w$ to $\eps(v,u)$. The frozen vertices are $V_{i,-i}$ (class $l_i$) and $V_{i,i}$ (class $b_i$) for $1\le i\le n$.

\end{document}